\documentclass[11pt,reqno]{amsart}
\usepackage[T1]{fontenc}

\rmfamily{\fontsize{12pt}{\baselineskip}\selectfont}
\usepackage{amsmath,amssymb,mathtools}
\usepackage[shortlabels]{enumitem}
\usepackage{hyperref}
\newtheorem{theorem}{Theorem}[section]
\newtheorem{proposition}{Proposition}[section]
\newtheorem{lemma}{Lemma}[section]

\newcommand{\R}{\mathbb R}
\newcommand{\HH}{\mathcal H}
\numberwithin{equation}{section}
\allowdisplaybreaks[2]
\title[Energy coefficients and areas of blowdown links for the Allen-Cahn equation]{Finite Morse index solutions of the Allen--Cahn equation III: Energy coefficients and areas of blowdown links}

\author[C. Gui]{Changfeng Gui}
\address{Department of Mathematics, University of Macau, Taipa,
	Macau SAR 519000, China.}
\email{changfenggui@um.edu.mo}

\author[J. Jin]{Jiaming Jin}
\address{School of Mathematics and Computer Sciences,
	Nanchang University, Nanchang 330031, China.}
\email{jinjiaming@ncu.edu.cn}

\author[Y. Liu]{Yong Liu}
\address{School of Mathematics and Statistics, Beijing Technology and Business University, Beijing,
	China.}
\email{yliumath@btbu.edu.cn}

\author[K. Wang]{Kelei Wang}
\address{School of Mathematics and Statistics, Wuhan University, Wuhan, China.}
\email{wangkelei@whu.edu.cn}

\author[J. Wei]{Juncheng Wei}
\address{Department of Mathematics, The Chinese University of Hong Kong, Shatin, New Territories,
	Hong Kong.}
\email{wei@math.cuhk.edu.hk}

\author[M. Zhao]{Mingfeng Zhao}
\address{School of Mathematics, Southwestern University of Finance
	and Economics, Chengdu 611130, China.}
\email{mingfengzhao@swufe.edu.cn}


\begin{document}
\begin{abstract}
In this paper, we study the energy growth of bounded entire solutions
of the Allen--Cahn equation with finite Morse index $I$. In dimensions
two and three, we determine the limiting energy coefficient in terms of
the number of ends. In particular, if $N=3$ and $I>0$, then the number
of ends is at most $2I$, even when the curvatures of the potential at
the two wells are different. If $4\leq N\leq7$, every nonconstant
solution is a one-dimensional transition. For $N\geq8$, we obtain
explicit estimates for the area of the link of any blowdown.
\end{abstract}
\maketitle

\section{Introduction}\label{sec:1}

In this paper, we consider bounded entire solutions of the Allen--Cahn
equation
\begin{align*}
 \Delta u=W'(u)\qquad\textnormal{in }\R^N.
\end{align*}
Under the assumptions on $W$ in \eqref{eqn:1-1}, we proved in our
previous work~\cite[Theorem~1.1]{Energy} that if $u$ has finite Morse
index, then there exists a constant $C_u>0$ such that
\begin{align*}
 E_u(B_R(x))\leq C_uR^{N-1}\qquad\textnormal{for all } x\in\R^N\textnormal{ and }R>0.
\end{align*}
A natural question is how the constant in this estimate depends on
the solution. More precisely, we want to determine the smallest
constant for which the estimate holds on every ball and to find its
relation to the number of ends of $u$ and the multiplicity of its
blowdowns.

Throughout this paper, $m=N-1$ and $\omega_m=|B^m_1|$ is the volume
of the unit ball in $\R^m$. We assume that
\begin{equation}\label{eqn:1-1}
\begin{gathered}
 W\in C^\infty([-1,1]),\qquad W(\pm1)=0,\qquad W(s)>0\quad\textnormal{for all }-1<s<1,\\
 \{s\in[-1,1]:W'(s)=0\}=\{-1,0,1\},\qquad W''(0)<0,\qquad
 \lambda_p:=\sqrt{W''(p)}>0\quad\textnormal{for }p=\pm1,\\
 u\in C^2(\R^N),\qquad
 \Delta u=W'(u)\textnormal{ on }\R^N,\quad |u|\leq1 .
\end{gathered}
\end{equation}
Here $\lambda_\pm$ denote the two values of $\lambda_p$ corresponding
to $p=\pm1$. Whenever we consider $W$ on $\R$, we use the smooth
nonnegative extension in \cite[Lemma~A.2]{Energy}. It agrees with $W$
on $[-1,1]$, satisfies $sW'(s)>0$ for $|s|>1$ and is uniformly convex
on both exterior rays. Since $W''(\pm1)>0$, there exist constants
$\kappa>0$ and $0<\alpha<1$ such that
\begin{align*}
 W''(s)\geq\kappa\qquad\textnormal{for all }|s|\geq\alpha.
\end{align*}
Since $|u|\leq1$, the equation, the energy and the second variation
remain unchanged under this extension.

For any $-1\leq s\leq1$, let's define $q(s):=\sqrt{2W(s)}$.
The energy of a one-dimensional transition, the energy density of $u$
and the energy of $u$ in a region $B$ are defined, respectively, by
\begin{align*}
    \sigma=\int_{-1}^1 q(s)\,ds,\qquad e_u=\frac12|\nabla u|^2+W(u),
     \qquad E_u(B)=\int_B e_u .
\end{align*}
As in \cite[Section~3.1]{Multiplicity}, the increasing profile $g$ is
defined by
\begin{align*}
 g^{-1}(s)=\int_0^s\frac{dt}{q(t)}\qquad\textnormal{for all } -1<s<1 .
\end{align*}
Since $q(p(1-a))=\lambda_p a+O(a^2)$ as $a\downarrow0$, the integral
diverges at both endpoints. Hence $g$ is defined on $\R$,
$g(0)=0$ and $g(\pm\infty)=\pm1$. With this normalization,
by \cite[Section~3.1]{Multiplicity} we have
\begin{align*}
    g'=q(g),\qquad g''=W'(g),\qquad
     \int_{\R}(g')^2=\sigma,\qquad
     1-pg(pt)=A_p^{(0)}e^{-\lambda_p t}+O(e^{-2\lambda_p t})
     \quad\textnormal{as }t\longrightarrow\infty,
\end{align*}
where $A_p^{(0)}>0$.

By a one-dimensional transition we mean $u(x)=g(e\cdot x-b)$ with
$e\in\mathbb S^{N-1}$ and $b\in\R$. Replacing $e$ by $-e$ includes
both orientations.

The Morse index $I$ of $u$ is the largest dimension of a space of
compactly supported test functions on which the quadratic form
\begin{align*}
 Q_u(\varphi):=\int_{\R^N}\big(|\nabla\varphi|^2+W''(u)\varphi^2\big)
\end{align*}
is negative definite. Since $W''(u)$ is smooth and bounded,
$I<\infty$ if and only if $u$ is stable outside some ball
\cite[p.~1, after~(1.2)]{Energy}.

To see how the energy estimate depends on $W$, for any $c>0$,
let's define $W_c:=cW$ and $u_c(x):=u(\sqrt c\,x)$. By a change of
variables, we have
\begin{align*}
    \sigma_c=\sqrt c\,\sigma,\quad
     R^{1-N}E_{u_c,W_c}(B_R(x))
     =\sqrt c\,(\sqrt c R)^{1-N}E_{u,W}(B_{\sqrt c R}(\sqrt c x)).
\end{align*}
On the other hand, if $\varphi_c(x)=\varphi(\sqrt c\,x)$, then
\begin{align*}
 Q_{u_c,W_c}(\varphi_c)=c^{1-N/2}Q_{u,W}(\varphi).
\end{align*}
Hence $u_c$ and $u$ have the same Morse index, whereas the energy
coefficient and $\sigma$ are both multiplied by $\sqrt c$.
It is therefore natural to consider the ratio of the energy
coefficient to $\sigma$.

In dimensions two and three, we say that $u$ has $j$ ends if there
are exactly $j$ unbounded connected components of
$\{u=0\}\setminus\overline{B_R(0)}$ for all sufficiently large $R$.
We prove below that this number is independent of $R$.

The following is our main result.

\begin{theorem}\label{thm:1-1}
Let $u$ be a solution of \eqref{eqn:1-1} with $N\geq2$ and finite
Morse index $I$. Then the limit
\begin{align*}
 \ell:=\lim_{R\longrightarrow\infty} R^{1-N}E_u(B_R(0))
\end{align*}
exists, and we have
\begin{align*}
 E_u(B_r(x))\leq\ell r^{N-1}
 \qquad\textnormal{for all }x\in\R^N\textnormal{ and }r>0.
\end{align*}
If $u$ is nonconstant, the following statements hold.
\begin{enumerate}[(a)]
\item If $N=2$, then $u$ has $2k$ ends for some integer $k$ and
\begin{align*}
 \ell=2k\sigma,\qquad 1\leq k\leq I+1.
\end{align*}
\item If $N=3$, then $u$ has $k$ ends for some $k\in\mathbb N$ and
\begin{align*}
 \ell=k\pi\sigma,\qquad k=1\quad\textnormal{if } I=0,\qquad
 2\leq k\leq2I\quad\textnormal{if } I>0.
\end{align*}
\item If $4\leq N\leq7$, then $\ell=\sigma\omega_{N-1}$.
\item If $N\geq8$, then we have
\begin{align*}
 \ell\leq60\sigma|\mathbb S^{N-1}|(N-2)^2 .
\end{align*}
Moreover, by the estimates in the proof of \textbf{Theorem~\ref{thm:4-1}}, we have
\begin{align*}
 \ell\leq20000\,\sigma/\sigma_* \quad\textnormal{for all } N\geq8,
 \qquad
 \ell\leq3620\,\sigma/\sigma_* \quad\textnormal{if } N=8,
\end{align*}
where $\sigma_*=2\sqrt2/3$.
\end{enumerate}

For any blowdown $V$ about a fixed center with normalization $\sigma$,
the link is defined by $L:=\operatorname{spt}\|V\|\cap\mathbb S^{N-1}$.
If $\theta$ denotes the integer multiplicity of $V$ on $L$, then
\begin{equation}\label{eqn:1-2}
 \HH^{N-2}(L)\leq\int_L\theta\,d\HH^{N-2}=(N-1)\ell/\sigma .
\end{equation}
\end{theorem}

For an even potential $W$, Mantoulidis~\cite[Definition~1.1, (H4), and Theorem~1.5]{Mantoulidis}
proved that if $u$ is a $2k$-ended solution in $\R^2$, then $I\geq k-1$.
In \textbf{Proposition~\ref{prop:2-1}}, we prove the same inequality under
\eqref{eqn:1-1} by considering the signs of a directional derivative
of $u$ on a sufficiently large circle.

For $N=3$ and $W_*(s):=(1-s^2)^2/4$, Liu, Wang, Wei and
Wu~\cite[Theorem~1.1, (1.1)--(1.3)]{IndexThree} proved that if
$0<I<\infty$, then $u$ has quadratic energy growth and finitely many
ends, and the number $k$ of ends satisfies $k\leq2I$. In particular,
if $I=1$, then $u$ is axially symmetric and has exactly two ends.
The same results hold for $W=cW_*$ with $c>0$. In fact, the function
$v(y)=u(y/\sqrt c)$ satisfies $\Delta v=W_*'(v)$, and $u$ and $v$
have the same Morse index and the same number of ends.

For a general potential $W$, the two numbers $\lambda_+$ and $\lambda_-$
may be different. If the well between two consecutive ends is $s_i$,
we write $\lambda_i=\sqrt{W''(s_i)}$ for the decay rate in this gap.
A numerical subscript refers to the gap, so $\lambda_1=\lambda_-$
when $s_1=-1$.
In \textbf{Proposition~\ref{prop:2-4}}, we prove that the heights of the ends satisfy
\begin{align*}
 h_i(y)=c_i\log |y|+b_i+o(1)\qquad\textnormal{as } |y|\longrightarrow\infty,
 \qquad \lambda_i(c_{i+1}-c_i)>2\quad\textnormal{for }i<k.
\end{align*}
In particular, the interaction between consecutive ends decays faster
than $|y|^{-2}$. By this estimate, we construct $k$ linearly independent
solutions of a first-order system in \textbf{Subsection~\ref{subsec:2-4}}.
The identity in \textbf{Lemma~\ref{lem:2-6}} implies that $k\leq2I$ when
$I>0$, without any assumption on the sign of $q''$.

In \textbf{Subsection~\ref{subsec:2-2}}, we choose the $z$-axis perpendicular
to the common plane of the ends and study the nodal domains of $u_z$.
For each sign, the integer $h_\pm$ in \textbf{Proposition~\ref{prop:2-2}}
counts the independent homology classes represented by end circles in
$\{\pm u_z>0\}$. By \textbf{Lemma~\ref{lem:2-2}}, the two outermost circles
bound disks in their respective domains. If $I\in\{1,2\}$ and $u$ has a plane
of reflection, then $u$ has exactly two ends by
\textbf{Proposition~\ref{prop:2-5}}. Moreover, if the plane of reflection is
perpendicular to the plane of the ends and $I\leq3$, then $u$ is
axially symmetric and has at most three ends.

By \eqref{eqn:1-2}, we can estimate $\ell$ in higher dimensions once
we know upper bounds for the multiplicity and the area of the link.
In the proof of \textbf{Theorem~\ref{thm:4-1}}, we consider $N=50$ separately.
In this case, $q_{50}=\lfloor(1+\sqrt{48})/2\rfloor=3$, whereas the
multiplicity estimate allows four layers if $\lambda_+\neq\lambda_-$.

We will use the following lemma in the proof of \textbf{Theorem~\ref{thm:1-1}}.

\begin{lemma}\label{lem:1-1}
Let $N\geq2$ and let $u$ be a solution of \eqref{eqn:1-1} with finite Morse index.
For each $x\in\R^N$, the function $M_x(r):=r^{-m}E_u(B_r(x))$ is
nondecreasing for $r>0$. Moreover,
\begin{align*}
 \lim_{R\longrightarrow\infty}M_x(R)=\ell=\sup_{y\in\R^N,\,r>0}M_y(r)<\infty.
\end{align*}
Every sequence $R_j\longrightarrow\infty$ has a subsequence defining a
blowdown $V$. The same subsequence has the same limit at any fixed
center. The limit is a stationary integral cone satisfying
$\sigma\|V\|(B_s)=s^m\ell$ for $s>0$ and \eqref{eqn:1-2}.
Its regular part is stable away from the origin. If $u$ is a
one-dimensional transition, then $\ell=\sigma\omega_m$.
\end{lemma}

\begin{proof}
If $u\equiv1$ or $u\equiv-1$, then $e_u\equiv0$. At every center and
every scale, the rescaled energy density vanishes. Hence $M_x\equiv0$,
$\ell=0$ and $V_j=V=0$. This is a stationary integral cone with empty link.
By \cite[Appendix~A.1, (A.2)]{Energy}, $u\equiv0$ has infinite Morse
index. Hence we only need to consider a nonconstant solution $u$.
By interior elliptic regularity, \cite[Lemma~A.2(2)]{Energy}
and Modica's estimate \cite[Theorem~II]{Modica}, we have
\begin{align*}
 u\in C^\infty,\qquad |u|<1,\qquad \frac12|\nabla u|^2\leq W(u).
\end{align*}
For any $x\in\R^N$, the translate $u(x+\cdot)$ has the same index.
By \cite[Theorem~1.1 and Appendix~A.2, (A.4)]{Energy}, we obtain
\begin{align*}
 M_x'(r)&=r^{-m}\int_{\partial B_r(x)}|\partial_\nu u|^2
       +r^{-m-1}\int_{B_r(x)}\big(W(u)-\tfrac12|\nabla u|^2\big)\geq0,\\
 \lim_{R\longrightarrow\infty}M_x(R)
 &=\sup_{y\in\R^N,\,r>0}M_{x+y}(r)
 =\sup_{z\in\R^N,\,r>0}M_z(r)=\ell<\infty .
\end{align*}
In particular, $0<M_0(1)\leq\ell$ since $W(u)>0$.

For any sequence $R_j\longrightarrow\infty$,
let's define $v_j(X):=u(x+R_jX)$, $\varepsilon_j:=1/R_j$ and
$T_j:=(\nabla v_j)^\perp$. At a critical point of $v_j$, we choose a
fixed hyperplane for $T_j$. A blowdown of $u$ is a weak limit of the varifolds $V_j$.
For any continuous compactly supported function $\zeta(X,T)$ of a point
and an unoriented hyperplane, the action of $V_j$ is defined by
\begin{align*}
    V_j(\zeta)=\frac1{\sigma}\int\zeta(X,T_j)e_j\,dX,\qquad
     e_j=\frac{\varepsilon_j}2|\nabla v_j|^2+W(v_j)/\varepsilon_j .
\end{align*}
By the change of variables $y=x+R_jX$, for any $s>0$ we obtain
\begin{align*}
    e_j(X)=R_j e_u(x+R_jX),\qquad
     \|V_j\|(B_s)=\frac{R_j^{1-N}}{\sigma}E_u(B_{sR_j}(x))
     =\frac{s^m}{\sigma}M_x(sR_j)\longrightarrow \frac{s^m\ell}{\sigma}.
\end{align*}
The hypotheses of \cite[Appendix~A.3]{Energy} hold for $u(x+\cdot)$.
Indeed, \eqref{eqn:1-1} imposes the same two wells and the same
nondegeneracy conditions as in that paper, and
\begin{align*}
 \varepsilon_j^2\Delta v_j=W'(v_j),\qquad |v_j|\leq1,\qquad
 \int_{B_s}e_j\,dX\leq s^m\ell .
\end{align*}
By \cite[Appendix~A.3, pp.~114--115]{Energy}, along a subsequence
the varifolds with weight $\varepsilon_j|\nabla v_j|^2/\sigma$
converge to a stationary integral cone $V$. For any $s>0$ we have
\begin{align*}
 \sigma\|V\|(B_s)&=s^m\ell,\\
 \int_{B_s}\left|e_j-\varepsilon_j|\nabla v_j|^2\right|\,dX
 &=\int_{B_s}\left|\frac{W(v_j)}{\varepsilon_j}
               -\frac{\varepsilon_j}2|\nabla v_j|^2\right|\,dX\longrightarrow0.
\end{align*}
The tangent planes agree where $\nabla v_j\neq0$, and the gradient
weight vanishes elsewhere. Hence $V_j\rightharpoonup V$ as well.

We claim that the same sequence of radii yields the same blowdown at
any fixed center. In fact, let $V_j^x,V_j^0$ denote the varifolds
corresponding to the centers $x$ and $0$, respectively. If $\zeta$ vanishes for $X\notin B_s$,
then for all sufficiently large $j$ we have
\begin{align*}
    |V_j^x(\zeta)-V_j^0(\zeta)|
     \leq \|V_j^0\|(B_{s+1})
           \sup_{X,T}|\zeta(X-x/R_j,T)-\zeta(X,T)|\longrightarrow0 .
\end{align*}
Here we have used the uniform continuity of $\zeta$ and the boundedness
of $\|V_j^0\|(B_{s+1})$.

Suppose $u$ is invariant under $X\mapsto x_0+A(X-x_0)$, where
$A$ is orthogonal. For rescalings centered at $x_0$, $e_j(AX)=e_j(X)$.
Hence for every $\zeta\in C_c(\R^N)$ we have
\begin{align*}
 \int\zeta(AX)\,d\|V\|(X)
 &=\lim_{j\longrightarrow\infty}\frac1{\sigma}\int\zeta(AX)e_j(X)\,dX
 =\int\zeta(X)\,d\|V\|(X).
\end{align*}
In particular, $A(\operatorname{spt}\|V\|)=\operatorname{spt}\|V\|$.

Let $u$ be stable outside $B_{R_0}$. If $0<a<b$ and $R_ja>|x|+R_0$,
then $x+R_j(B_b\setminus\overline B_a)$ lies outside $B_{R_0}$.
By \cite[Appendix~A.3]{Energy} and \cite[Theorem~2.1]{TW} on
$\R^N\setminus\{0\}$, the regular part of the support is a smooth
embedded stable minimal hypersurface there. Its singular set $S_V$
away from the origin is empty for $m\leq6$ and satisfies
$\dim_{\HH}S_V\leq m-7$ for $m\geq7$. Hence $\HH^{m-1}(S_V\cap L)=0$.
Since $m\geq1$, by the dimension bound and integrality, we have
\begin{align*}
 \HH^m(S_V\cup\{0\})=0,\qquad
 \|V\|\ll\HH^m\quad\Longrightarrow\quad
 \|V\|(S_V\cup\{0\})=0 .
\end{align*}
For regular $\xi\in L$ and $s>0$, dilation invariance implies
\begin{align*}
 \Theta^m(\|V\|,s\xi)
 =\lim_{\rho\downarrow0}\frac{s^m\|V\|(B_{\rho/s}(\xi))}{\omega_m\rho^m}
 =\Theta^m(\|V\|,\xi)=:\theta(\xi).
\end{align*}
By the constancy theorem this density is a positive integer on each
regular component. We extend $\theta$ by zero on the singular part of the link. Integrating in polar coordinates with the cone
metric $ds^2+s^2g_L$, we obtain
\begin{align*}
    \frac{\ell}{\sigma}=\|V\|(B_1)
     =\int_L\theta(\xi)\int_0^1s^{m-1}\,ds\,d\HH^{m-1}(\xi)
     =\frac1m\int_L\theta\,d\HH^{m-1}.
\end{align*}
If $m=1$, the last integral is a finite sum since $L$ is compact
and discrete. By the above equality and $\theta\geq1$ almost
everywhere, we conclude that \eqref{eqn:1-2} holds.

For a one-dimensional transition $u(x)=g(e\cdot x-b)$, $|e|=1$,
by \cite[Section~4.1, (4.1)]{Multiplicity} with the same profile and
$m=N-1$, we have
\begin{align*}
 M_0(R)=\omega_m\int_{-R}^R(g'(t-b))^2(1-t^2/R^2)^{m/2}\,dt
 \longrightarrow \omega_m\sigma .
\end{align*}
\end{proof}

The rest of this paper is organized as follows. In \textbf{Section~\ref{sec:2}},
we study the relation between the Morse index and the number of ends in
dimensions two and three. In \textbf{Section~\ref{sec:3}}, we prove that the
multiplicity is one for $4\leq N\leq10$. In \textbf{Section~\ref{sec:4}}, we
estimate the area of the link by integrating a differential inequality
for a two-point function and applying the area formula to a normal
tube of variable width. We complete the proof of \textbf{Theorem~\ref{thm:1-1}}
in \textbf{Section~\ref{sec:5}}.

\section{The Morse index and the number of ends in dimensions two and three}\label{sec:2}

In this section, we study the relation between the number of ends of
a solution $u$ of \eqref{eqn:1-1} and its Morse index. Since every
directional derivative of $u$ satisfies the linearized equation,
it is natural to consider the nodal domains of these derivatives.
We will use the following lemma in both dimensions.

\begin{lemma}\label{lem:2-1}
Let $V$ be a smooth bounded real-valued function on $\R^N$ and suppose
that $-\Delta+V$ has finite Morse index $I$. If $v$ is a nonzero
real-valued solution of $(-\Delta+V)v=0$ satisfying
\begin{align*}
 \int_{B_R}v^2\leq CR^2\qquad\textnormal{for all } R\geq1,
\end{align*}
then $\{v\neq0\}$ has at most $I+1$ connected components.
If both $V$ and $v$ are invariant under rotations about an axis
in $\R^3$, we may replace $I$ by the index $I_0$ on the subspace of
rotation-invariant tests.
\end{lemma}

\begin{proof}
We prove both statements at once. In the rotation-invariant case,
we work in the invariant subspace throughout the proof and write
$I$ for $I_0$. Every nodal domain is invariant, since the orbit of
any of its points is connected. After translating the axis through
the origin, radial cutoffs and convolution with radial mollifiers
preserve this invariance. The growth condition is unchanged, since
for a fixed point $x_0$ on the axis and $R\geq1$ we have
\begin{align*}
 \int_{B_R(x_0)}v^2\leq\int_{B_{R+|x_0|}(0)}v^2
 \leq C(1+|x_0|)^2R^2 .
\end{align*}

Let's define $Q(f,h):=\int(\nabla f\cdot\nabla h+Vfh)$ and
$L:=-\Delta+V$. By the definition of $I$, there exists a space
$E=\operatorname{span}\{e_1,\ldots,e_I\}\subset C_c^\infty(\R^N)$
such that $Q|_E<0$. We claim that $Q$ is nonnegative on $E^{\perp_Q}$.

In fact, since $G=(Q(e_i,e_j))$ is negative definite, for any
$\zeta\in H^1_c(\R^N)$, the two functions $\zeta_E$ and $\zeta_0$
are uniquely determined by
\begin{align*}
    G a=(Q(\zeta,e_i))_{i=1}^I,\qquad
     \zeta_E=\sum_i a_i e_i,\qquad
     \zeta_0=\zeta-\zeta_E\in E^{\perp_Q}.
\end{align*}
If $Q(\zeta_0,\zeta_0)<0$, then
\begin{align*}
 Q(e+t\zeta_0,e+t\zeta_0)=Q(e,e)+t^2 Q(\zeta_0,\zeta_0)<0
 \quad\textnormal{for }(e,t)\in (E\times\R)\setminus\{(0,0)\}.
\end{align*}
This contradicts maximality. Indeed, approximating $\zeta_0$ in
$H^1$ by smooth compactly supported functions preserves negative
definiteness since the matrices of $Q$ converge to
$\operatorname{diag}(G,Q(\zeta_0,\zeta_0))$. For $I=0$ we simply take
$\zeta_0=\zeta$.

Suppose, by contradiction, that $v$ has at least $I+2$ nodal domains.
We choose $I+1$ of them and denote them by $\Omega_1,\ldots,\Omega_{I+1}$.
For each $j$, let's define $v_j:=v\mathbf1_{\Omega_j}$ and
$v_{j,\delta}:=\mathbf1_{\Omega_j}\operatorname{sgn}(v)(|v|-\delta)_+$.
Since $v=0$ on $\partial\Omega_j$, the truncation vanishes in a
neighborhood of each boundary point. Hence
\begin{align*}
 \nabla v_{j,\delta}
 &=\mathbf1_{\Omega_j\cap\{|v|>\delta\}}\nabla v\quad\textnormal{a.e.},\\
 |v_{j,\delta}|^2+|\nabla v_{j,\delta}|^2
 &\leq |v|^2+|\nabla v|^2\in L^1_{\rm loc}.
\end{align*}
By dominated convergence, $v_{j,\delta}\longrightarrow v_j$ in
$H^1_{\rm loc}$ and $\nabla v_j=\mathbf1_{\Omega_j}\nabla v$ almost everywhere.
There are $I$ homogeneous equations in $I+1$ unknowns. Hence we can
choose $c\neq0$ and a function $w$ such that
\begin{align*}
    \sum_{j=1}^{I+1}c_j Q(v_j,e_i)=0\quad\textnormal{for all }1\leq i\leq I,\qquad
     w=\sum_{j=1}^{I+1}c_jv_j\not\equiv0 .
\end{align*}
Here $Q(v_j,e_i)$ involves only the restriction of $v_j$ to
$\operatorname{supp}e_i$. Since the $\Omega_j$ are pairwise disjoint,
$w\neq0$. On the other hand, $w$ vanishes on the nodal domain which
we did not choose.

We claim that $Lw=0$ in $\R^N$. To prove this, let $\gamma$ be a
smooth function satisfying $0\leq\gamma\leq1$, equal to one on
$(-\infty,0]$ and zero on $[1,\infty)$. For $R>2$, let's define
\begin{align*}
    \chi_R(x)=\gamma\left(\frac{\log(|x|/R)}{\log R}\right),\quad \chi_R(0)=1,
     \qquad |\nabla\chi_R|\leq
     \frac{\|\gamma'\|_\infty}{|x|\log R}\mathbf1_{\{R<|x|<R^2\}} .
\end{align*}
If $R$ is sufficiently large, then $B_R$ contains every
$\operatorname{supp}e_i$, so $Q(\chi_Rw,e_i)=Q(w,e_i)=0$.
Since $V$ is bounded and $v\in H^1_{\rm loc}$, the map
$\psi\mapsto Q(v,\psi)$ is continuous on $H^1_0(B_{2R^2})$.
By density, $\chi_R^2v_j$ is an admissible test for $Lv=0$. Hence
\begin{align*}
    0&=\int\chi_R^2(|\nabla v_j|^2+Vv_j^2)
           +2\int\chi_Rv_j\nabla\chi_R\cdot\nabla v_j,\\
     Q(\chi_Rv_j,\chi_Rv_j)
     &=Q(v,\chi_R^2v_j)+\int v_j^2|\nabla\chi_R|^2
     =\int v_j^2|\nabla\chi_R|^2 .
\end{align*}
We record the cutoff estimate in a form that we will use again.
For any $F$ with $A_F(s):=\int_{B_s}|F|^2\leq C_Fs^2$ for $s\geq1$,
integration by parts yields
\begin{align*}
 \int|\nabla\chi_R|^2|F|^2
 &\leq\frac{\|\gamma'\|_\infty^2}{(\log R)^2}
          \int_R^{R^2}s^{-2}\,dA_F(s),\\
 \int_R^{R^2}s^{-2}\,dA_F(s)
 &=\left[s^{-2}A_F(s)\right]_R^{R^2}
       +2\int_R^{R^2}s^{-3}A_F(s)\,ds
 \leq C_F(1+2\log R).
\end{align*}
Since the nodal domains are disjoint and $|w|\leq\max_j|c_j|\,|v|$,
we obtain
\begin{align*}
 Q(\chi_Rw,\chi_Rw)
 =\sum_j c_j^2\int v_j^2|\nabla\chi_R|^2
 =\int w^2|\nabla\chi_R|^2\leq C/\log R .
\end{align*}
For any
$\zeta=\zeta_E+\zeta_0\in C_c^\infty$, since $\chi_Rw\in E^{\perp_Q}$,
by the Cauchy--Schwarz inequality on $E^{\perp_Q}$ we obtain
\begin{align*}
    |Q(\chi_Rw,\zeta)|^2=|Q(\chi_Rw,\zeta_0)|^2
     \leq Q(\chi_Rw,\chi_Rw)Q(\zeta_0,\zeta_0)\longrightarrow0 .
\end{align*}
For all sufficiently large $R$, the left hand side is $|Q(w,\zeta)|^2$.
In the invariant case, for any test $\zeta$ and rotations $R_\theta$
about the axis, a change of variables yields
\begin{align*}
 Q(w,\zeta)=Q\left(w,\frac{1}{2\pi}\int_0^{2\pi}\zeta\circ R_\theta\,d\theta\right)=0 .
\end{align*}
Hence in both cases $Lw=0$ in the weak sense. Moreover,
$\Delta w=Vw\in L^2_{\rm loc}$ implies that $w\in H^2_{\rm loc}$.
By unique continuation~\cite[pp.~235--236]{Aronszajn}, $w\equiv0$,
which is a contradiction.
\end{proof}

\subsection{The number of ends in dimension two}\label{subsec:2-1}

In this subsection, we consider the intersections of the zero set of
$u$ with a large circle. We will show that if there are $2k$ such
intersections, then some directional derivative of $u$ has at least
$k$ nodal domains.

\begin{proposition}\label{prop:2-1}
Let $u$ be a nonconstant solution of \eqref{eqn:1-1} in $\R^2$ with
finite Morse index $I$. Then $u$ has $2k$ ends for some integer
$1\leq k\leq I+1$. Moreover, we have
\begin{align*}
    \lim_{R\longrightarrow\infty}R^{-1}E_u(B_R(0))=2k\sigma,\qquad
     E_u(B_r(x))\leq2\sigma(I+1)r\quad\textnormal{for all }x\in\R^2\textnormal{ and }r>0.
\end{align*}
\end{proposition}
\begin{proof}
By \textbf{Lemma~\ref{lem:1-1}} and its proof, $u$ is smooth,
$|u|<1$ and $0<\ell=\sup_{r>0} r^{-1}E_u(B_r(0))<\infty$.
The potential in \eqref{eqn:1-1} is positive between its two
nondegenerate wells. These are the double-well and linear growth
hypotheses of \cite[Theorems~1.1--1.2]{WangPlane}. In the notation
of that paper the two limiting measures satisfy $\mu_1=2\mu_2$,
so the limiting energy measure is
\begin{align*}
 \mu=\frac12\mu_1+\mu_2=\sigma\sum_{a=1}^J n_a\HH^1\lfloor\R_+v_a,
 \qquad n_a\in\mathbb N .
\end{align*}
Here the distinct directions $v_a$ are in cyclic order. Since $I<\infty$,
by \cite[Lemmas~3.1--3.2]{WangPlane} the exterior zero set is regular
and consists of $n_a$ graphs in the sector of each $v_a$.
We only use the convergence of their slopes to zero, so no equality
between the two decay rates is required.
Writing $J_0$ for rotation by $\pi/2$, we have on each graph
\begin{align*}
    X(s)&=sv_a+F(s)J_0v_a,\qquad F(s)=o(s),\quad F'(s)=o(1),\\
     \tau&=\frac{v_a+F'J_0v_a}{\sqrt{1+(F')^2}}\longrightarrow v_a,\qquad
     \frac{d}{ds}|X(s)|=\frac{s+FF'}{\sqrt{s^2+F^2}}\longrightarrow1 .
\end{align*}
Since the last derivative tends to one, every sufficiently large
circle intersects each graph transversely at exactly one point.
The signs of the angular derivative at consecutive intersections are
opposite. In particular, the number of intersections is even.
Since $\mu(\partial B_1)=0$ and $\ell>0$, we obtain
\begin{align*}
    \sum_a n_a=2k,\qquad \ell=\mu(B_1)=\sigma\sum_a n_a=2k\sigma .
\end{align*}

It remains to prove $k\leq I+1$. If $k=1$, the conclusion is
immediate. Suppose that $k\geq2$. We choose a direction
$|e|=1$ with $e\cdot J_0v_a\neq0$ for every $a$ and consider $v=\partial_eu$
(cf.\ \cite[Proposition~3.10 and Theorem~1.5]{Mantoulidis} for even $W$).
By differentiating the equation, we have $(-\Delta+W''(u))v=0$.
The potential $W''(u)$ is smooth and bounded. The quadratic form of
this operator is $Q_u$, so its index is $I$.
By Modica's estimate, $|v|\leq\|q\|_\infty$.

We number the crossings cyclically and denote the limiting direction
of graph $j$ by $v_{a(j)}$. At $X_j$, the vector $\nabla u$ is normal to
the graph, and the velocity along the circle with respect to the angle
is $J_0X_j$. We obtain
\begin{align*}
    \nabla u=b_jJ_0\tau_j,\qquad
     \partial_\theta u=b_j X_j\cdot\tau_j,\qquad
     v=b_j(e\cdot J_0\tau_j).
\end{align*}
As $X_j\cdot\tau_j>0$, the $b_j$ alternate in sign. We choose the circle
so large that $e\cdot J_0\tau_j$ has the same sign $d_j$ as
$e\cdot J_0v_{a(j)}$ on each exterior graph. With cyclic indices, we have
\begin{align*}
    s_j:=\operatorname{sgn}v(X_j)=\epsilon(-1)^jd_j,\qquad
     s_js_{j+1}=-d_jd_{j+1},\qquad \epsilon\in\{1,-1\}.
\end{align*}
Since $\xi\mapsto e\cdot J_0\xi$ vanishes at exactly two points of
$\mathbb S^1$, the signs $d_j$ change at most twice. Hence
\begin{align*}
    2h:=\#\{j:s_j\neq s_{j+1}\}=2k-\#\{j:d_j\neq d_{j+1}\}\geq 2k-2 .
\end{align*}

To count the nodal domains of $v$, we mark one curve in each block of
consecutive equal signs. The $2h$ marks alternate in sign. Grouping them by nodal domain, we obtain $b$ groups.

We claim that two distinct groups cannot occur in the cyclic order
$A,B,A,B$. Suppose otherwise.
We join the two marks of $A$ by a piecewise smooth path in their
domain and do the same for $B$.
We extend both paths along the marked curves to a larger circle that
encloses the original paths. The extended paths are disjoint and meet
the new circle only at their four endpoints. The order of the marks
is unchanged, since their angular coordinates vary continuously with
the radius and the graphs are disjoint.

The paths may be chosen polygonal in the interior of their domains
and shortened to simple arcs by erasing loops. By the Jordan curve
theorem, a simple arc between the two marks of $A$ separates the
open disk into two components. The two marks of $B$ lie on different
boundary arcs, so any path between them in the disk must meet the
first arc. This is a contradiction.

We claim that $b\geq h+1$. We prove this by induction on $h$. The
conclusion holds if $h=1$ or $b=2h$. Otherwise, we choose two marks
belonging to the same group. Since they have the same sign, the two
arcs joining them have even lengths $2p$ and $2(h-p)$ for some
$1\leq p<h$. Identifying the endpoints of each arc, we obtain two
cycles of alternating signs. Each cycle has the cyclic order of a subset
of the original marks, since the identified endpoints belong to the
same group. An interlacing in either cycle would therefore be an
interlacing in the original partition. By the preceding claim, only the group
of the two chosen marks occurs in both cycles. If $b_1,b_2$ are the
numbers of groups in these cycles, then by induction we have
\begin{align*}
    b=b_1+b_2-1\geq(p+1)+(h-p+1)-1=h+1.
\end{align*}
In particular, $v$ has at least $h+1$ nodal domains. Since
$\displaystyle \int_{B_R}v^2\leq\pi R^2\|q\|_\infty^2$, by \textbf{Lemma~\ref{lem:2-1}}
and \textbf{Lemma~\ref{lem:1-1}}, we conclude that
\[
 k\leq h+1\leq b\leq I+1,\qquad
 E_u(B_r(x))\leq\ell r=2k\sigma r\leq2\sigma(I+1)r .\qedhere
\]
\end{proof}

\subsection{The number of ends in dimension three}\label{subsec:2-2}

In this subsection, let $u$ be a nonconstant solution of
\eqref{eqn:1-1} in $\R^3$ with $I<\infty$. We will show that the
number $k$ of ends of $u$ is finite and that $\ell=k\pi\sigma$.
We also prove that $k=1$ if and only if $u$ is stable.

By \textbf{Lemma~\ref{lem:1-1}}, we have $E_u(B_R(x))\leq\ell R^2$.
Since $\ell>0$ and $m=2$, every blowdown is a nonzero stationary
integral cone, smooth away from the origin. Its link is an embedded
union of closed geodesics in $\mathbb S^2$. Indeed, the curvature
of a generator of the cone is zero and the remaining principal
curvature at radius one is the geodesic curvature of the link.
Since any two great circles
intersect, the link consists of a single great circle. Hence every
blowdown is supported on a plane.

By \textbf{Lemma~\ref{lem:1-1}}, every sequence of radii has a convergent subsequence
of rescalings, with the same limit at any fixed center.
We claim that all these planes coincide and that, outside a ball,
the zero set of $u$ consists of $k$ graphs over this common plane.
Since we will also use this fact in \textbf{Proposition~\ref{prop:3-1}}, we
prove it for $3\leq N\leq10$ under the assumption that every blowdown
of the nonconstant finite-index solution $u$ is supported on a hyperplane.

With $m=N-1$, let's define $\Sigma:=\{u=0\}$ and
$\mathcal A_R:=\{R/8\leq|X|\leq8R\}$. By the constancy theorem on
a limiting plane $P$ and the energy identity in \textbf{Lemma~\ref{lem:1-1}},
we have
\begin{align*}
    V=k|P|,\qquad
     \ell=\sigma\|V\|(B_1)=k\sigma\HH^m(P\cap B_1)=k\sigma\omega_m .
\end{align*}
In particular, the integer $k=\ell/(\sigma\omega_m)$ is independent of
the sequence. If $k=1$, then $\displaystyle \ell=\omega_m\int_\R(g')^2$. Since the
extension in \textbf{Section~\ref{sec:1}} satisfies $W''\geq\kappa$ near and beyond
the wells, we conclude from \cite[(11.1), Theorem~11.1]{WangFlat} that
$u$ is a planar transition.

Along any subsequence with limit $k|P|$, let's define $\Sigma_j:=R_j^{-1}\Sigma$,
$v_j(X):=u(R_jX)$ and $\varepsilon_j:=R_j^{-1}$. By
\cite[Theorem~1(2)--(3)]{HT} and equipartition, we have
\begin{align*}
    \sup_{X\in\Sigma_j\cap\mathcal A_1}\operatorname{dist}(X,P)\longrightarrow0,\qquad
     \varepsilon_j|\nabla v_j|^2\,dX\rightharpoonup k\sigma\HH^m\lfloor P .
\end{align*}
We cover $P\cap\mathcal A_1$ by finitely many cylinders whose enlargements
avoid the origin. If $U$ is any one of the enlarged cylinders,
we choose $0<a<b$ such that $U\subset B_b\setminus\overline B_a$.
For $R_j a>R_0$ and $\varphi\in C_c^1(U)$, by the change of variables
in \textbf{Lemma~\ref{lem:1-1}}, we have
\begin{align*}
 \int_U\left(\varepsilon_j|\nabla\varphi|^2+
       \varepsilon_j^{-1} W''(v_j)\varphi^2\right)
 &= R_j^{-m} Q_u(\varphi(\cdot/R_j))\geq0,\\
 \int_U\left(\frac{\varepsilon_j}{2}|\nabla v_j|^2+
        \frac{W(v_j)}{\varepsilon_j}\right)
 &\leq R_j^{-m}E_u(B_{bR_j})\leq b^m\ell .
\end{align*}
Here $u$ is stable outside $B_{R_0}$. By \textbf{Lemma~\ref{lem:3-1}}, we have $k$ local graphs with
$|A_{\Sigma_j}|\leq C$ and $|H_{\Sigma_j}|\leq C\varepsilon_j$.
Scaling back to $\Sigma$ yields
\begin{align*}
    |A_\Sigma(R_jX)|=R_j^{-1}|A_{\Sigma_j}(X)|\leq C/R_j,\qquad
     |H_\Sigma(R_jX)|=R_j^{-1}|H_{\Sigma_j}(X)|\leq C/R_j^2 .
\end{align*}
Since the above argument applies to a subsequence of any sequence of
radii going to infinity, there exists some $C_0>0$ such that for all
sufficiently large $R$, we have
\begin{align*}
    \sup_{X\in\Sigma\cap\mathcal A_R}
     (|X|\,|A_\Sigma|+|X|^2|H_\Sigma|)&\leq C_0,\\
     \inf_{P_R\ni0}\ \sup_{X\in\Sigma\cap\mathcal A_R}
     R^{-1}\operatorname{dist}(X,P_R)&=o(1).
\end{align*}
Here $P_R$ ranges over hyperplanes through the origin. For large $R$,
we may choose $P_R$ so that
\begin{align*}
 \Sigma\cap(B_{8R}\setminus B_{R/8})
 \subset\{X:\operatorname{dist}(X,P_R)\leq\epsilon_0 R\},
\end{align*}
where $\epsilon_0=\epsilon_0(N,C_0)$ is the constant in
\cite[Proposition~3.2]{Florit}. We choose $R_0$ large enough that
this holds for every $R\geq8R_0$ and the curvature bounds hold for
$|X|>R_0/2$. The local graphs show that the exterior zero set is
nonempty and embedded. It is relatively closed by continuity of $u$.
These are precisely the assumptions in \cite[Definition~3.1, (22)]{Florit}.
By \cite[Proposition~3.2]{Florit}, we obtain the following description.
Outside a compact set, $\Sigma$ consists of ordered graphs $z=h_i(y)$
over a common plane $P_\infty$. For $r=|y|$, their heights satisfy
\begin{align*}
    |h_i|+r|Dh_i|\leq C_\alpha r^\alpha\quad\textnormal{for all }0<\alpha<1,\qquad
     |D^2h_i|\leq C|A_\Sigma|\leq C/r .
\end{align*}
The second inequality follows from the small slope and the graph
formula $A_{ab}=\partial_{ab} h_i/\sqrt{1+|Dh_i|^2}$ in base coordinates,
up to sign. For every unit $Y\in P_\infty$ we have
\begin{align*}
    |R_j^{-1}h_i(R_jY)|\leq C_\alpha R_j^{\alpha-1}\longrightarrow0,\qquad
     \Sigma_j\ni(Y,R_j^{-1}h_i(R_jY))\longrightarrow(Y,0)\in P .
\end{align*}
Since $Y$ is arbitrary, we must have $P=P_\infty$. Moreover, by
counting the local graphs near any such $Y$, we know that there are
exactly $k$ graphs. Each graph has one end. In fact, for any
$0<\alpha<1$ and all sufficiently large $r$, we have
\begin{align*}
    \frac12\partial_r|(rY,h_i(rY))|^2
     =r+h_i\partial_rh_i=r+O(r^{2\alpha-1})>0 .
\end{align*}

For each sufficiently large $R$, the part of graph $i$ outside
$\overline B_R$ is therefore parametrized by $Y\in\mathbb S^{m-1}$
and $r>r_i(Y,R)$, where $r_i$ is the unique solution of
$r_i^2+h_i(r_iY)^2=R^2$ in the exterior region. Since $m\geq2$
and $r_i$ is continuous, this part is connected and unbounded.
Outside the bounded cylinder in \cite[Proposition~3.2]{Florit},
every zero lies on one of these graphs. Taking $\alpha=1/2$ in
the height estimate, we have
\begin{align*}
 r^2\leq |X|^2=r^2+h_i(y)^2\leq r^2+Cr .
\end{align*}
Hence $|y|/|X|\longrightarrow1$ and $|z|/|X|\longrightarrow0$ as
$|X|\longrightarrow\infty$ on $\Sigma$.
In particular, for some $R_*>0$ and every $T>0$,
\begin{align*}
 \Sigma\cap\{|y|\leq T\}\subset
 \overline B_{\max\{R_*,2T\}},\qquad
 |y|\geq |X|/2\quad\textnormal{on }\Sigma\setminus B_{R_*}.
\end{align*}
We return to $N=3$. Since
$\omega_2=\pi$, we have $\ell=k\pi\sigma$.

If $u$ has a nonzero period $e$, then $u$ is stable. Indeed,
\begin{align*}
 |je|\longrightarrow\infty,\qquad u(\cdot+je)=u
 \quad\Longrightarrow\quad Q_u\geq0
\end{align*}
by \cite[Lemma~A.1(2)]{Energy}. In particular, if $k=1$, then $u$
is a planar transition and every vector in $P_\infty$ is a period.
Conversely, if $I=0$, then by \cite[Corollary~1.1]{Energy}, $u$ is a
planar transition, so $k=1$.

For $X_j=(y_j,h_i(y_j))$ with $R_j:=|y_j|\longrightarrow\infty$,
let $P_j=X_j/R_j$. After passing to a subsequence, $P_j$ converges
to a unit vector of $P_\infty$. By the microscopic limit at a zero
in the proof of \textbf{Lemma~\ref{lem:3-1}}, since $Dh_i(y_j)\to0$, we have
\begin{align*}
    u(X_j+(b,z))=v_j(P_j+\varepsilon_j(b,z))
        \longrightarrow g(\pm z)\qquad\textnormal{in }C^2_{\rm loc}(\R^3).
\end{align*}
Since this holds for any sequence of points on the $i$th graph going
to infinity, we have $|u_z|\geq g'(0)/2$ there for all sufficiently
large $|y|$. By connectedness, $u_z$ has a constant sign $s_i$ on this
part of the graph. The limit is therefore unique. More precisely, for
any fixed $L>0$, in the coordinates $(b,z)\in B_L^3$ we have
\begin{equation}\label{eqn:2-1}
 \sup_{|y|\geq R}\,
 \big\|u(y+\cdot,h_i(y)+\cdot)-g(s_i z)\big\|_{C^1(B_L^3)}
 \longrightarrow0 \qquad\textnormal{as }R\longrightarrow\infty.
\end{equation}
We record a decay estimate for all the dimensions considered
above. Let $K_0$ be a closed ball outside which $u$ is stable.
In \cite[Lemma~2.2 and (2.14)]{Energy} we choose the level
$c'=0\in(-1,1)$, so that $\{u=c'\}=\Sigma$. For $X\notin\Sigma$,
let's define
\begin{align*}
 D(X)=\operatorname{dist}(X,K_0\cup\Sigma),\qquad
 p=\operatorname{sgn}u(X),\qquad a=\frac{\min(\lambda_-,\lambda_+)}{4\sqrt N}.
\end{align*}
If $D(X)>0$, then $u$ is stable and $pu>0$ in $B_{D(X)}(X)$.
Since $0<a<\lambda_p$, by the cited estimate we have
\begin{align*}
 1-pu(X)+|\nabla u(X)|\leq1-pu(X)+\sqrt{2e_u(X)}
 \leq Ce^{-aD(X)} .
\end{align*}
For $D(X)=0$ this follows from $|u|\leq1$ and Modica's estimate.

We return to dimension three and consider the derivative of $u$
in the direction normal to the plane of the ends.

\begin{proposition}\label{prop:2-2}
Let $u$ be a nonconstant solution of \eqref{eqn:1-1} in $\R^3$
with finite Morse index $I$. Let $z$ be the coordinate normal to the plane
of the ends. Let's define $v:=\partial_z u$ and $D_\pm:=\{\pm v>0\}$. On each of the $k$
ordered zero graphs, we orient the circle cut out by $|y|=R_0$ in the
direction of increasing polar angle, with $R_0$ sufficiently large.
Let $h_\pm$ denote the rank of the span in $H_1(D_\pm;\R)$ of the
circles contained in $D_\pm$. Then
\begin{align*}
    k\leq I+1+h_++h_- .
\end{align*}
In particular, $k\leq I+1$ when every end circle bounds a real
two-chain in its own sign set. More generally, $k\leq 2I$ whenever
$I>0$ and $h_++h_-\leq I-1$.
\end{proposition}
\begin{proof}
The circle on graph $j$ is defined by $C_j(R):=\{(y,h_j(y)):|y|=R\}$. By \eqref{eqn:2-1}
and the alternation of simple vertical crossings, we have
\begin{align*}
    \min_{C_j(R)}|u_z|\longrightarrow g'(0)>0,\qquad s_{j+1}=-s_j,\qquad
     [C_j(R)]=[C_j(R_0)]\ \textnormal{in }H_1(D_{s_j};\R),
\end{align*}
where the last equality follows from the annulus between the two
circles on the graph. Let $k_\pm$ count the circles of each sign and
$b_\pm$ count the components of $D_\pm$ that contain these circles.
We assume $k\geq2$, since the claim is immediate for $k=1$.

We mark each $C_j(R_0)$ at polar angle zero. In each positive component
we join the marks by a tree of paths. Together these trees form a
forest with $k_+-b_+$ edges. For an edge from $i$ to $l$ with $i<l$,
and for $c\in\R^{k_-}$, let's define
\begin{align*}
    L_{il}(c)=\sum_{\substack{i<j<l\\s_j=-1}}c_j,\qquad
     T(c)=\sum_{s_j=-1}c_j[C_j(R_0)]\in H_1(D_-;\R).
\end{align*}
We claim that $\ker T\subset\ker L_{il}$ for each edge.
If $T(c)=0$, then the weighted sum of the negative circles
bounds a finite chain in $D_-$. We choose
$R$ larger than every horizontal radius on the chain and on the paths.
Adding the weighted graph annuli, we obtain a chain in
$D_-\cap\{|y|\leq R\}$ with boundary $\displaystyle \sum_{s_j=-1}c_j C_j(R)$.
We extend the path along the two graphs at polar angle zero to radius $R$
and close it by an arc whose interior lies in $|y|>R$. Since the
resulting loop $\gamma_{il}$ misses the chain, we have
\begin{align*}
 0=\sum_{s_j=-1}c_j\operatorname{lk}(\gamma_{il},C_j(R)).
\end{align*}

To compute each linking number, let $e=(1,0)$ and $z_m=h_m(Re)$.
Keeping the exterior arc fixed, we replace the path from graph $i$
to graph $l$ by the three segments
\begin{align*}
 (Re,z_i)\ \longrightarrow\ (Re/2,z_i)
 \longrightarrow\ (Re/2,z_l)\ \longrightarrow\ (Re,z_l).
\end{align*}
The straight-line homotopy fixes the endpoints and keeps every
interior point in $|y|<R$. Hence it misses every $C_j(R)$ with $s_j=-1$.
For such $j$, the circle $C_j(R)$ bounds the upward oriented graph
\begin{align*}
 z=\chi(r)h_j(R\omega),\qquad y=r\omega,\qquad 0\leq r\leq R ,
\end{align*}
where $\chi$ is smooth, zero near $0$ and one on $[R/2,R]$.
Along both horizontal segments the graph has height $z_j$.
Only the vertical segment can meet it, and the crossing is upward.
Since $z_i<z_l$, we obtain
\begin{align*}
 \operatorname{lk}(\gamma_{il},C_j(R))
 =\mathbf1_{\{z_i<z_j<z_l\}}=\mathbf1_{\{i<j<l\}},\qquad
 L_{il}(c)=0 .
\end{align*}
By the above computation, each $L_{il}$ defines a linear functional
on $\operatorname{im}T$. It remains to show that these functionals
are linearly independent.

We number the positive marks in order. If an edge joins marks $a<b$,
then its coefficient vector on the $k_+-1$ intervening negative
coordinates is $w=\mathbf1_{[a,b)}$. Taking $w_0=w_{k_+}=0$, we have
\begin{align*}
    (w_j-w_{j-1})_{j=1}^{k_+}=e_a-e_b .
\end{align*}
In any linear relation among these edge vectors, the coordinate of
a leaf forces the coefficient of its only edge to vanish. Removing
leaves successively proves independence. Consequently,
$k_+-b_+\leq\dim\operatorname{im}T=h_-$. Interchanging the signs,
we obtain $k_--b_-\leq h_+$. Since
\begin{align*}
 (-\Delta+W''(u))v=0,\qquad
 \int_{B_R}v^2\leq2E_u(B_R)\leq2\ell R^2,
\end{align*}
by \textbf{Lemma~\ref{lem:2-1}}, $v$ has at most $I+1$ nodal domains.
Hence
\[
 k=k_++k_-\leq b_++b_-+h_++h_-\leq I+1+h_++h_- .\qedhere
\]
\end{proof}

In estimating $h_++h_-$ in \textbf{Proposition~\ref{prop:2-2}}, we only need
to consider the interior circles. In fact, the following lemma holds
even when the rates of convergence to the two wells are different.

\begin{lemma}\label{lem:2-2}
Under the assumptions of \textbf{Proposition~\ref{prop:2-2}},
each outermost circle bounds a disk in its own sign set for $u_z$.
More precisely, if $p$ is the well above the highest graph $h_k$, then
$\nabla\log(1-pu)\longrightarrow-\lambda_p e_z$ as $z-h(y)\longrightarrow+\infty$,
where $h=h_k$ outside a disk and $h$ is any extension across the
disk with bounded slope. By reflection, the corresponding conclusion
holds at the lower end with the decay rate of its well.
\end{lemma}
\begin{proof}
By considering $u(y,-z)$, it suffices to prove the result for the
uppermost graph. Let's define $w:=1-pu$ and choose $\epsilon,c>0$ such that
\begin{align*}
    \Delta w=F(w),\qquad F(s)=-pW'(p(1-s)),\qquad
     F'(0)=\lambda_p^2,\quad F'\geq c\ \textnormal{on }[0,\epsilon].
\end{align*}
By the bound on $|X|$ for zeros with $|y|\leq T$ established
above, $\Sigma\cap\{|y|\leq T\}$ is compact for every fixed $T$.
We extend $h_k$ smoothly to a function $b_0$ across
$|y|<T$ for large $T$. With a smooth cutoff
$\mathbf1_{B_T}\leq\chi\leq\mathbf1_{B_{2T}}$, let's define
\begin{align*}
    H=\max_{\Sigma\cap\{|y|\leq T\}}(z-b_0(y))_+,\qquad
     b=b_0+H\chi,\qquad K_b=\|Db\|_\infty .
\end{align*}
By construction, $\Sigma\subset\{z\leq b(y)\}$. Since the region
above the graph is connected, $pu>0$ throughout this region.
For $|y|\geq2T$ sufficiently large, $b(y)=h_k(y)$ and
\begin{align*}
    p u_z(y,h_k(y))=\lim_{t\downarrow0}\frac{p u(y,h_k(y)+t)}{t}
      \geq0 .
\end{align*}
By \eqref{eqn:2-1}, this derivative is nonzero. Hence $s_k=p$.
For $X$ in this region, $X'=(y',z')\in\Sigma$ and a fixed
$X_*\in\Sigma$, we have
\begin{align*}
    z-b(y)&\leq |z-z'|+K_b|y-y'|\leq\sqrt{1+K_b^2}\,|X-X'|,\\
     D(X)&\geq\operatorname{dist}(X,\Sigma)-\max_{Y\in K_0}|Y-X_*| .
\end{align*}
By the well estimate following \eqref{eqn:2-1}, we have
$w\leq Ce^{-c'(z-b(y))}$ for some $c'>0$. For a sufficiently large
$L$, let's define $h_0:=b+L$ and $\Omega:=\{z>h_0(y)\}$. We then have
\begin{align*}
    0<w\leq\epsilon\ \textnormal{on }\overline\Omega,\qquad
     w(y,h_0(y))\xrightarrow[|y|\longrightarrow\infty]{\eqref{eqn:2-1}}1-pg(pL)>0,
     \qquad \inf_{\partial\Omega}w>0 .
\end{align*}

We claim that if $K>0$ is fixed and $s$ is sufficiently large, then
$w(X+(a,s))\leq w(X)$ for all $X\in\Omega$ and $|a|\leq Ks$.
In fact, we can choose $R$ such that $|Dh_0|\leq(2K)^{-1}$ outside
$B_R$. Integrating along the segment from $y$ to $y+a$, we obtain
\begin{align*}
    |h_0(y+a)-h_0(y)|\leq |a|/(2K)+2R\|Dh_0\|_\infty\leq s/2+C_K .
\end{align*}
In particular, for all sufficiently large $s$, translation by $(a,s)$
maps $\Omega$ into itself. By the exponential decay of $w$, we have
\begin{align*}
 \sup_{\partial\Omega}w(\cdot+(a,s))
 \leq Ce^{-c'(L+s/2-C_K)}<\inf_{\partial\Omega}w.
\end{align*}
For $v:=w-w(\cdot+(a,s))$ and $B(X):=\sum_{i=1}^3\cosh(\sqrt c\,X_i)$,
we have $v\geq0$ on $\partial\Omega$ and
\begin{align*}
    c_{a,s}&:=\int_0^1 F'(w-tv)\,dt\geq c,\qquad \Delta v=c_{a,s}v,\\
    (-\Delta+c_{a,s})(v+\eta B)&=\eta(c_{a,s}-c)B\geq0 .
\end{align*}
For each $\eta>0$, $v+\eta B\geq-\epsilon+\eta\cosh(\sqrt{c/3}\,|X|)>0$
for large $|X|$. By the maximum principle on $\Omega\cap B_R$ for
large $R$, $v+\eta B\geq0$. Letting $\eta\downarrow0$, we obtain $v\geq0$.

Let $X_j=(y_j,z_j)$ satisfy $z_j-h_0(y_j)\longrightarrow\infty$.
For any fixed $R>0$, we have
\begin{align*}
 \sup_{B_R}w(X_j+\cdot)
 &\leq C\exp\big(-c'[z_j-b(y_j)-(1+K_b)R]\big)\longrightarrow0 .
\end{align*}
For $G_j(X):=w(X_j+X)/w(X_j)$, it follows that
\begin{align*}
 \Delta G_j=a_j G_j,\qquad
 a_j(X)=\int_0^1 F'(tw(X_j+X))\,dt\longrightarrow F'(0)=\lambda_p^2
\end{align*}
uniformly on $B_R$. Since $G_j>0$, $G_j(0)=1$ and $a_j$ is uniformly
bounded, Harnack's inequality and interior $W^{2,q}$ estimates with
$q>3$ yield, along a subsequence,
\begin{align*}
    \frac{w(X_j+\cdot)}{w(X_j)}\longrightarrow G\quad\textnormal{in }C^1_{\rm loc},
     \qquad G>0,\quad G(0)=1.
\end{align*}
For $\varphi\in C_c^\infty(\R^3)$, we have
\begin{align*}
 \int G\Delta\varphi=\lim_j\int G_j\Delta\varphi
     =\lim_j\int a_jG_j\varphi=\lambda_p^2\int G\varphi .
\end{align*}
By interior elliptic regularity, $G$ is smooth and $\Delta G=\lambda_p^2G$.
For $b'\in\R^2$, let's define $e=(b',1)$. Applying the translation
inequality with $a=sb'$ and $K>|b'|$ and passing to the limit, we have
\begin{align*}
 G(X+se)\leq G(X)\qquad\textnormal{for all }X\in\R^3,\quad s\geq s_e .
\end{align*}
We show that $\partial_e G\leq0$. By the interior gradient estimate
and Harnack's inequality,
\begin{align*}
 |\partial_e G(X)|\leq C_e\sup_{B_1(X)}G\leq C'_eG(X).
\end{align*}
Choose $Y_j$ such that $\partial_e\log G(Y_j)\longrightarrow
M_e:=\sup_{\R^3}\partial_e\log G$. Since the normalized translates
solve the same constant coefficient equation, by Harnack's inequality
and interior estimates, along a subsequence we have
$G(Y_j+\cdot)/G(Y_j)\longrightarrow Z>0$ in $C^3_{\rm loc}$.
Differentiating the limit equation, we obtain
\begin{align*}
 \Delta Z=\lambda_p^2 Z,\qquad Z(0)=1,\qquad Z(se)\leq1\quad(s\geq s_e),\\
 H:=M_e Z-\partial_e Z\geq0,\qquad H(0)=0,\qquad \Delta H=\lambda_p^2H .
\end{align*}
By Harnack's inequality, $H\equiv0$. Hence
\begin{align*}
 \frac{d}{ds}Z(se)=M_eZ(se),\qquad e^{M_es}=Z(se)\leq1\quad(s\geq s_e).
\end{align*}
It follows that $M_e\leq0$. Since $b'\cdot\nabla_yG+G_z\leq0$ for
every $b'\in\R^2$, we have $\nabla_yG=0$ and $G_z\leq0$.
By $G''=\lambda_p^2G$, we have $G(z)=A e^{\lambda_p z}+B e^{-\lambda_p z}$.
Since $G>0$ and $G_z\leq0$ on $\R$, we have $A=0$. By $G(0)=1$, we
conclude that $B=1$, that is, $G=e^{-\lambda_p z}$ for every
subsequential limit. Since $h_0-h$ is bounded, $\nabla\log w\longrightarrow-\lambda_p e_z$
as claimed.

Choose $A>0$ so that $pu_z>0$ for $z\geq h_0(y)+A$.
Let $0\leq\zeta\leq1$ be smooth, equal to zero on $[0,1/2]$
and one near $1$. For $R\geq4T$, consider the graph over $\overline B_R$
defined by
\begin{align*}
 z_R(y)=h_0(y)+A-(L+A)\zeta(|y|/R).
\end{align*}
If $|y|\leq R/2$, then $z_R=h_0+A$. If $R/2\leq |y|\leq R$, then
\begin{align*}
 z_R-h_k=(L+A)(1-\zeta(|y|/R))\in[0,L+A].
\end{align*}
Since $s_k=p$, by \eqref{eqn:2-1}, for all sufficiently large $R$,
\begin{align*}
 \inf_{|y|\geq R/2,\,0\leq t\leq L+A} pu_z(y,h_k(y)+t)
 \geq\tfrac12\min_{0\leq t\leq L+A}g'(pt)>0 .
\end{align*}
Hence the graph lies in $\{pu_z>0\}$. Its projection onto $\overline B_R$
is a diffeomorphism, and $z_R=h_k$ on $\partial B_R$. This proves
that the graph is an embedded disk with boundary $C_k(R)$.
Reflection in $z$ yields the lower disk.
\end{proof}

If $u$ is axially symmetric, we can use the same counting argument
as in dimension two in a half-plane containing the axis of symmetry.

\begin{proposition}\label{prop:2-3}
In dimension three, suppose that $u$ is invariant under rotations about
a line and has positive finite index $I$. If $k$ is its number of ends,
then $k\leq 2I$. In fact, for $k\geq3$,
\begin{align*}
    I\geq \lfloor k/2\rfloor+2 .
\end{align*}
\end{proposition}
\begin{proof}
The wells have index zero, and $u\equiv0$ has infinite index by
\cite[Appendix~A.1]{Energy}. Hence $u$ is nonconstant.
By the symmetry calculation in the proof of \textbf{Lemma~\ref{lem:1-1}}
with center on the axis, every rotation $S$ about the parallel
axis through the origin satisfies $SP_\infty=P_\infty$.
For a unit normal $\nu$ to this plane, $S\nu\in\{\nu,-\nu\}$.
By continuity in the angle, $S\nu=\nu$ for every such rotation.
Hence $\nu$ is parallel to the axis. We choose the origin on the axis. In
cylindrical coordinates, the solution has the form $u=u(r,z)$ and
the exterior zero graphs have equations $z=h_j(r)$. By the estimate
$|u_z(r,h_j(r))|\geq g'(0)/2$ proved just before \eqref{eqn:2-1},
$s_j\in\{-1,1\}$. Hence by \eqref{eqn:2-1}, for fixed $L>0$
and all large $r$ we have
\begin{align*}
    \min_{|t|\leq L}s_j u_z(r,h_j(r)+t)
     \geq\frac12\min_{|t|\leq L}g'(t)>0 .
\end{align*}
Since $L$ is arbitrary, $h_{j+1}-h_j\longrightarrow\infty$.
For $h_j(r)<z<h_{j+1}(r)$, the function $u(r,\cdot)$ has no zero.
By the simplicity of the two zeros at the endpoints, we have
\begin{align*}
 s_j=\lim_{t\downarrow0}\operatorname{sgn}u(r,h_j(r)+t)
    =\operatorname{sgn}u(r,z)
    =\lim_{t\downarrow0}\operatorname{sgn}u(r,h_{j+1}(r)-t)
    =-s_{j+1}.
\end{align*}

Let $E$ be a negative subspace of largest dimension among
rotation-invariant tests and let $I_0=\dim E$. Since
\begin{align*}
    (-\Delta+W''(u))u_z=\partial_z(-\Delta u+W'(u))=0,\qquad
    \int_{B_R}u_z^2\leq2E_u(B_R)\leq2\ell R^2,
\end{align*}
by the rotation-invariant case of \textbf{Lemma~\ref{lem:2-1}},
$u_z$ has at most $I_0+1$ nodal domains.

Since $k=\ell/(\pi\sigma)>0$ and $I>0$ excludes $k=1$ by
\textbf{Subsection~\ref{subsec:2-2}}, we have $k\geq2$.
At a common large radius, we mark each graph in the meridian half-plane.
We join the marks in each nodal domain by paths and project the paths
by $(x',z)\mapsto(|x'|,z)$. Rotational invariance ensures that projected
paths from different domains remain disjoint. We extend the paths
along the graphs to $r=R$ beyond the original paths. In the rectangle
$[-1,R]\times[-T,T]$ with $T$ large, the extended paths meet the
boundary only at the ordered marks. If two groups interlaced, we
would have disjoint paths joining alternate boundary points. Since the
paths are compact and have positive distance from each other, we can
approximate them by disjoint polygonal paths with the same endpoints
and interiors in the open rectangle. Erasing loops leaves two simple
arcs. By the Jordan curve theorem the endpoints of either arc lie on
opposite sides of the other, a contradiction. Hence the partition is
noncrossing.
The first $n=2\lfloor k/2\rfloor$
marks alternate in sign even in cyclic order. By the counting argument in
\textbf{Proposition~\ref{prop:2-1}}, the number $b$ of their groups satisfies
\begin{align*}
    I_0+1\geq b\geq n/2+1,\qquad I_0\geq\lfloor k/2\rfloor .
\end{align*}

Suppose that $k\geq3$. We claim that $u_r$ changes sign. If $u_r$ were everywhere nonnegative or everywhere
nonpositive on $r>0$, then the slopes $h'_j=-u_r(r,h_j)/u_z(r,h_j)$
would alternate between nonnegative and nonpositive values.
For one of $j=1,2$ and all large $r$, we would have
\begin{align*}
    h'_j\geq0\geq h'_{j+1}\quad\Longrightarrow\quad
     (h_{j+1}-h_j)'\leq0,
\end{align*}
which contradicts $h_{j+1}-h_j\longrightarrow\infty$. Hence $u_r$ takes both signs.

To find two more independent negative directions, we consider the
quadratic form in the first angular mode, which is defined by
\begin{align*}
    Q_1(A):=Q_u(A\cos\theta)=Q_u(A\sin\theta)
     =\pi\int_{r>0}\bigl(|A_r|^2+|A_z|^2+(r^{-2}+W''(u))A^2\bigr)r\,dr\,dz .
\end{align*}
Here we take amplitudes for which $A\cos\theta\in H^1_c(\R^3)$.
A smooth approximation followed by projection onto the cosine mode
converges in $H^1$, since rotations and reflection in $x_2$ are
isometries. Hence nonnegativity on smooth tests in this mode implies
nonnegativity on this whole space.

Let's define $h:=(u_r)_+$. By rotational symmetry,
$u_{x_1}(0,0,z)=0$ and $u_r(r,z)=u_{x_1}(r,0,z)$. Hence for $r>0$,
\begin{align*}
 u_r(r,z)&=r\int_0^1 u_{x_1x_1}(sr,0,z)\,ds,\\
 h\cos\theta&=x_1\left(\int_0^1 u_{x_1x_1}(sr,0,z)\,ds\right)_+ .
\end{align*}
Since $u$ is smooth and $r=|(x_1,x_2)|$ is Lipschitz, the last
expression extends across the axis as a locally Lipschitz function.
In particular, $h\cos\theta\in H^1_{\rm loc}(\R^3)$.
We test the Jacobi equation
for $u_{x_1}=u_r\cos\theta$ with $\chi_R^2 h\cos\theta$.
For the radial cutoff of \textbf{Lemma~\ref{lem:2-1}}, we have
$|\nabla\chi_R|\leq C/(|x|\log R)$ on $R<|x|<R^2$ and zero elsewhere.
Since $\int_{B_s}|\nabla u|^2\leq2\ell s^2$, the same integration
by parts as in that lemma, with $\nabla h=\mathbf1_{\{u_r>0\}}\nabla u_r$,
yields
\begin{align*}
    Q_1(\chi_Rh)=\int_{\R^3}|\nabla\chi_R|^2h^2\cos^2\theta
     \leq\int_{\R^3}|\nabla\chi_R|^2|\nabla u|^2\leq C/\log R .
\end{align*}
If $Q_1\geq0$, then for $\zeta\in C_c^\infty$ and
$A=\pi^{-1}\int_0^{2\pi}\zeta\cos\theta\,d\theta$, the Cauchy--Schwarz
inequality yields
\begin{align*}
    |Q_u(h\cos\theta,\zeta)|^2=|Q_1(\chi_Rh,A)|^2
     \leq Q_1(\chi_Rh)Q_1(A)\longrightarrow0 .
\end{align*}
It follows that $h\cos\theta$ satisfies the linearized equation in
$\R^3$. Since it vanishes on $\{u_r<0\}$, by unique continuation we
would have $h\cos\theta\equiv0$, which is impossible. Hence by smooth
approximation and projection, there exists a compactly supported
test amplitude $A$ with $Q_1(A)<0$. By orthogonality, we have
\begin{align*}
    Q_u(e+aA\cos\theta+bA\sin\theta)
     =Q_u(e)+(a^2+b^2)Q_1(A)\qquad\textnormal{for all }e\in E.
\end{align*}
These two independent negative directions yield
$I\geq I_0+2\geq\lfloor k/2\rfloor+2$. For $k\leq2$ the bound
$k\leq2I$ follows directly from $I>0$.
\end{proof}

For the solutions $u_\alpha$ of \cite[Theorem~1]{DPKW}, let $M$
denote the complete embedded two-sided minimal reference surface
of finite total curvature, genus $g_M$ and $k\geq2$ ends.
We assume that its bounded Jacobi fields arise from rigid motions.
Under assumptions (1.16) and (1.18) in that paper, $\{u_\alpha=0\}$
has $k$ ends, and (1.2) allows $\lambda_+\neq\lambda_-$.
For small $\alpha$, \cite[Theorem~2]{DPKW} and
\cite[Corollary~1.2]{ChodoshMaximo} yield
\begin{align*}
    I(u_\alpha)=\operatorname{ind}(M)\geq\frac{2g_M+4k-5}{3}
     =k-1+\frac{2g_M+k-2}{3}\geq k-1 .
\end{align*}
It follows that $k\leq I(u_\alpha)+1\leq2I(u_\alpha)$.

\subsection{Logarithmic separation of the ends}\label{subsec:2-3}

We derive the equations for the heights of the ends. Since the same
equations are needed in \textbf{Section~\ref{sec:3}}, we allow
$3\leq N\leq10$ in the following lemma. We write $X=(y,z)\in\R^m\times\R$,
$r=|y|$ and $D=D_y$.

\begin{lemma}\label{lem:2-3}
Let $u$ be a nonconstant solution of \eqref{eqn:1-1} of finite Morse
index in $\R^N$, $3\leq N\leq10$. Suppose that every blowdown is
supported on a hyperplane. Let $h_1<\cdots<h_k$ be the heights of
the zero graphs over the common plane in \textbf{Subsection~\ref{subsec:2-2}},
and let $s_i$ be the sign of $u_z$ on graph $i$. For functions
$a_1,\ldots,a_k$, let's define
\begin{align*}
    g_i(t)&:=g(s_it),\qquad s_i=(-1)^{i-1}s_1,\\
    G_a(y,z)&:=\sum_{i=1}^k g_i(z-a_i(y))-s_1(1+(-1)^k)/2 .
\end{align*}
For $i<k$, the well between graphs $i$ and $i+1$ is $s_i$. We use
the coefficients of \cite[Section~6]{Multiplicity}, namely
\begin{align*}
    \lambda_i:=\sqrt{W''(s_i)},\qquad
    K_i:=\frac{2\lambda_i^2(A_{s_i}^{(0)})^2}{\sigma}.
\end{align*}

For all sufficiently large $r$, there exist smooth functions
$f_1<\cdots<f_k$ such that $\phi:=u-G_f$ satisfies
\begin{align*}
    \int_\R \phi(y,z)g_i'(z-f_i(y))\,dz=0
    \qquad\textnormal{for all }1\leq i\leq k .
\end{align*}
For any sufficiently small $\beta>0$, there exists some $\eta>0$
such that, with $\|\cdot\|_2$ denoting the norm in $L^2(\R,dz)$,
\begin{equation}\label{eqn:2-2}
 \begin{aligned}
 |f_i-h_i|+|D(f_i-h_i)|&\leq C_\beta r^{-2+3\beta},\\
 \|\phi\|_2+\|\partial_z\phi\|_2+\|D_y\phi\|_2
 &\leq C_\beta r^{-2+3\beta}.
 \end{aligned}
\end{equation}
If $D_i$ denotes the distance from $(y,h_i(y))$ to graph $i+1$,
then
\begin{equation}\label{eqn:2-3}
 \begin{aligned}
 |f_i|+r|Df_i|&\leq C_\beta r^\beta\quad\textnormal{for all }1\leq i\leq k,\\
 e^{-\lambda_i(h_{i+1}-h_i)}&\leq e^{-\lambda_i D_i}\leq Cr^{-2}
                       \quad\textnormal{for }i<k .
 \end{aligned}
\end{equation}
Let's define $I_i:=e^{-\lambda_i(f_{i+1}-f_i)}$ for $i<k$ and
$I_0=I_k=0$. With the terms for missing neighbors omitted, we have
\begin{equation}\label{eqn:2-4}
    \Delta_y f_i=K_{i-1}I_{i-1}-K_iI_i+O(r^{-2-\eta})
    \qquad\textnormal{for all }1\leq i\leq k .
\end{equation}
\end{lemma}

\begin{proof}
If $k=1$, then $u=g(s_1(z-b_1))$ by \textbf{Subsection~\ref{subsec:2-2}},
so we take $f_1=h_1=b_1$ and $\phi=0$.
Suppose that $k\geq2$. On each exterior graph, we have
$\nabla u=u_z(-Dh_i,1)\neq0$ by \eqref{eqn:3-1} after rescaling.
Hence $u_z$ has constant sign on each connected graph. Since the
crossings on every vertical line are simple, the signs alternate.
By considering
$(\widetilde u,\widetilde W)=(-u,W(-\,\cdot\,))$, we obtain
\begin{align*}
    \begin{gathered}
     \widetilde g(t)=-g(-t),\qquad \widetilde s_i=-s_i,\qquad
     \widetilde G_a=-G_a,\qquad
     (\widetilde u-\widetilde G_a)\widetilde g_i'=(u-G_a)g_i',\\
     1+p\widetilde g(-pt)=1-pg(pt),\qquad
     \widetilde\lambda_{-p}=\lambda_p,\qquad \widetilde A_{-p}^{(0)}=A_p^{(0)} .
     \end{gathered}
\end{align*}
Since $\widetilde\sigma=\int_\R(\widetilde g')^2=\sigma$, we also have
$\widetilde K_i=K_i$. Hence we may assume $s_1=1$.

We estimate the error when the profiles are centered at the zeros.
For $r=|y|$ large, let $v_r(X)=u(rX)$ and $\varepsilon=1/r$.
By \textbf{Lemma~\ref{lem:1-1}} and \textbf{Subsection~\ref{subsec:2-2}},
every sequence $r\to\infty$ has a subsequence with limit supported
on $P_\infty$. By the constancy theorem the limit is $j|P_\infty|$,
where $j\omega_m=\ell/\sigma=k\omega_m$. On
$U=B_2\setminus\overline B_{1/2}$, for $r/2>R_0$ and
$\varphi\in C_c^1(U)$, we have
\begin{align*}
 \int_U\left(\varepsilon|\nabla\varphi|^2+
       \varepsilon^{-1}W''(v_r)\varphi^2\right)
 &=r^{-m}Q_u(\varphi(\cdot/r))\geq0,\\
 \int_U\left(\tfrac{\varepsilon}2|\nabla v_r|^2+
       \varepsilon^{-1}W(v_r)\right)
 &=r^{-m} E_u(rU)\leq 2^m\ell .
\end{align*}
Here $u$ is stable outside $B_{R_0}$. We apply
\textbf{Lemma~\ref{lem:3-1}} on finitely many graph cylinders
compactly contained in $U$ whose smaller cylinders cover
$P_\infty\cap\partial B_1$. By the subsequence argument above,
the estimates hold uniformly for all sufficiently large $r$.

Write $Y=(y/r,0)$ and $X_i=(y,h_i(y))$. For fixed $L>0$ we have
\begin{align*}
 |h_j|+r|Dh_j|&\leq C_\beta r^\beta,\qquad |D^2h_j|\leq C/r,\\
 \frac{\max_j|h_j(y)|+L\log r}{r}&=o(1),\qquad
 D_i\leq |X_{i+1}-X_i|\leq 2C_\beta r^\beta .
\end{align*}
If $X'$ lies on graph $i+1$ and $|X'-X_i|\leq |X_{i+1}-X_i|$, then
\begin{align*}
 |X'/r-Y|\leq (|X'-X_i|+|h_i(y)|)/r\leq 3C_\beta r^{\beta-1}=o(1).
\end{align*}
The smaller cylinders cover a compact set, so we may choose $c>0$
independent of $Y$ such that $B_c(Y)$ lies in one of them.
The portion of graph $i+1$ in $\overline B_{|X_{i+1}-X_i|}(X_i)$
is compact for large $r$ and contains $X_{i+1}$. Hence $D_i$ is
attained there. After rescaling, both the nearest point and the
strips $|z-h_j(y)|\leq L\log r$ at $y$ lie in $B_c(Y)$. Since $r\varepsilon=1$, microscopic
distances equal the original distances. We obtain
\begin{align*}
 e^{-\lambda_i(h_{i+1}-h_i)}\leq e^{-\lambda_i D_i}\leq Cr^{-2},\qquad
 \|u-S_0\|_{C^1}\leq Cr^{-2}
\end{align*}
on these strips. We compare the normal profiles in $S_0$ with the
vertical profiles in $G_h$.

Choose $R_1$ so that all $h_j$ are defined for $r>R_1$ and let
$\chi\in C^\infty([0,\infty))$ be zero on $[0,2]$ and one on
$[3,\infty)$. We extend each $\chi(r/R_1)h_j$ by zero across
$r\leq R_1$ and still denote it by $h_j$. Since
\begin{align*}
 |D(\chi(r/R_1)h_j)|
 \leq \|\chi\|_\infty |Dh_j|+
  R_1^{-1}\|\chi'\|_\infty\mathbf1_{\{2R_1\leq r\leq3R_1\}}|h_j|,
\end{align*}
the extended graphs have bounded slopes, say $|Dh_j|\leq K$.
We use these extensions only to measure distances for $r>3R_1$.
Let's define $t_j:=z-h_j(y)$ and denote the signed distance to the
graph by $d_j$, positive above the graph. If $(b,h_j(b))$ is a
nearest point, then by the mean value theorem we have
\begin{align*}
    |d_j|\leq |t_j|\leq |z-h_j(b)|+K|b-y|\leq\sqrt{1+K^2}\,|d_j|.
\end{align*}
If $|t_j|\leq L\log r$, the nearest point is unique. Indeed, all
minimizers of $F(b):=\frac12(|b-y|^2+(h_j(b)-z)^2)$ lie in
$\overline B_{L\log r}(y)$, where
\begin{align*}
    D_b^2F=\mathrm{Id}+Dh_j\otimes Dh_j+(h_j-z)D^2h_j
     \geq (1-C_Lr^{-1}\log r)\mathrm{Id}\geq\frac12\mathrm{Id}.
\end{align*}
By $D_bF=0$, we have
\begin{align*}
    b-y=(z-h_j(b))Dh_j(b),\qquad |b-y|\leq C|t_j|r^{-1+\beta} .
\end{align*}
Let's define
$\displaystyle L_j:=\sup_{B_{L\log r}(y)}|Dh_j|\leq C_\beta r^{-1+\beta}$.
By the above estimate with $K=L_j$ and the expression for the unit
normal to the graph, we have
\begin{align*}
    |d_j-t_j|&\leq(\sqrt{1+L_j^2}-1)|d_j|\leq\frac12 L_j^2|t_j|,\\
     |\nabla d_j-\nabla t_j|
     &=\left|\frac{(-Dh_j(b),1)}{\sqrt{1+|Dh_j(b)|^2}}-(-Dh_j(y),1)\right|
     \leq C(L_j^2+r^{-1}|b-y|),\\
     |d_j-t_j|+|\nabla(d_j-t_j)|
     &\leq C\bigl((1+|t_j|)L_j^2+r^{-1}|b-y|\bigr)
     \leq C(1+|t_j|)r^{-2+2\beta}.
\end{align*}

We use the truncated profiles of \textbf{Lemma~\ref{lem:3-1}}
with $\varepsilon=1/r$, $\omega_j=s_j$ and $b_j=d_j$. By the tail
estimate in that proof, $\|\bar G_j-g_j\|_{C^1(\R)}\leq Cr^{-4}$.
In the tube $|d_j-t_j|=o(1)$. By the chain rule, we have
\begin{align*}
    \nabla(g_j(d_j)-g_j(t_j))
     =g_j'(d_j)\nabla(d_j-t_j)
        +(g_j'(d_j)-g_j'(t_j))\nabla t_j .
\end{align*}
Since $g_j',g_j''$ both decay exponentially, it follows that
\begin{align*}
    |\bar G_j(d_j)-g_j(t_j)|+
     |\nabla(\bar G_j(d_j)-g_j(t_j))|
     \leq C\bigl(r^{-4}+(1+|t_j|)e^{-c|t_j|}r^{-2+2\beta}\bigr).
\end{align*}
On the other hand, if $|t_j|>L\log r$, then
$|d_j|\geq L\log r/\sqrt{1+K^2}$. For sufficiently large $L$, the
truncated profile is constant and differs from $g_j(t_j)$ by
$O(r^{-3})$ in $C^1$. Here and below $\bar G_j(d_j)$ denotes the
constant $s_j\operatorname{sgn}(t_j)$ outside the normal tube.
By \eqref{eqn:3-2}, we have
\begin{align*}
    u-G_h&=(u-S_0)+\sum_j\bigl(\bar G_j(d_j)-g_j(t_j)\bigr),\\
    |u-G_h|+|\nabla(u-G_h)|&\leq Cr^{-2+2\beta}
     \quad\textnormal{on }\mathcal J:=\{z:\min_j|t_j|\leq L\log r\}.
\end{align*}

Outside $\mathcal J$, let's define $s:=\min_j|t_j|$ and $X:=(y,z)$.
We choose $A>\max\{R_*,6R_1\}$ so large that $u$ is stable
outside $B_A$. By \textbf{Subsection~\ref{subsec:2-2}},
\begin{align*}
 X'=(y',z')\in\Sigma\setminus B_A
 \quad\Longrightarrow\quad |y'|\geq |X'|/2>3R_1 .
\end{align*}
Hence every such zero lies on an unchanged part of one of the
extended graphs.
Since $s\leq C(1+|X|)$, we have
\begin{align*}
    \operatorname{dist}(X,\Sigma\cup\overline B_A)
     \geq\min\{s/\sqrt{1+K^2},|X|-A\}\geq cs-C .
\end{align*}
By the estimate following \eqref{eqn:2-1} with $K_0=\overline B_A$,
$p=\operatorname{sgn}u(X)$ and $\mu=\min_p\lambda_p/(4\sqrt N)$,
we obtain
\begin{align*}
 |u-p|+|\nabla u|
 &\leq 1-pu+\sqrt{2e_u}
 \leq Ce^{-\mu\operatorname{dist}(X,\Sigma\cup K_0)}\leq C'e^{-c_0s}.
\end{align*}
For $h_i<z<h_{i+1}$, with $h_0=-\infty$ and $h_{k+1}=+\infty$,
the limiting constants in $G_h$ add up to
\begin{align*}
    \sum_{j\leq i}s_j-\sum_{j>i}s_j-s_1(1+(-1)^k)/2
       =(-1)^{i-1}s_1=\operatorname{sgn}u(y,z).
\end{align*}
Hence the same estimate holds for $G_h$ after decreasing $c_0$ if necessary. For sufficiently large $L$, we have
\begin{align*}
    \int_{\R\setminus\mathcal J}e^{-2c_0s}\,dz
     \leq\sum_j\int_{|t_j|>L\log r}e^{-2c_0|t_j|}\,dz
     =\frac{k}{c_0}r^{-2c_0L}\leq Cr^{-6}.
\end{align*}
Combining the two estimates and using $|\mathcal J|\leq2kL\log r$,
we obtain
\begin{align*}
    \|u-G_h\|_2+\|\nabla(u-G_h)\|_2
     \leq C\bigl(r^{-2+2\beta}\sqrt{\log r}+r^{-3}\bigr)
     \leq C_\beta e_r,\qquad e_r=r^{-2+3\beta}.
\end{align*}

Let's define $\xi:=u-G_h$ and $\psi_{i,a}:=g_i'(z-a_i)$.
Since $\min_{i<k}(h_{i+1}-h_i)\longrightarrow\infty$ and
$\|\xi\|_2\longrightarrow0$, the implicit function argument in
\cite[proof of Proposition~4.6, p.~46, before (4.33)]{LiuSheet}
applies to each vertical line. It yields unique ordered heights $f_i$
near $h_i$ such that, with $\psi_i:=\psi_{i,f}$ and $\zeta:=f-h$,
\begin{align*}
 \langle\phi,\psi_i\rangle&=0,\qquad
 |\zeta|\leq C\|\xi\|_2\leq Ce_r,\\
 J_{ij}&:=\langle\psi_j,\psi_i\rangle-\delta_{ij}\langle\phi,\psi_i'\rangle,
 \qquad \|J^{-1}\|\leq C .
\end{align*}
Here $\langle\cdot,\cdot\rangle$ denotes the inner product in $L^2(dz)$
and $J$ is the Jacobian with respect to $f$. The derivatives of $u$
are bounded by interior estimates, and the derivatives of the test
functions decay exponentially in $|z|$ locally uniformly in $(y,f)$.
Hence the equations depend smoothly on $(y,f)$, so $f$ is smooth.

For the derivative estimate, by translation invariance of the $L^2$ norm,
\begin{align*}
 G_f-G_h&=-\sum_j\int_0^{\zeta_j}g_j'(z-h_j-t)\,dt,\\
 \|G_f-G_h\|_{H^1_z}+\sum_j\|\psi_j-\psi_{j,h}\|_2
 &\leq C(\|g'\|_2+\|g''\|_2)|\zeta|\leq Ce_r .
\end{align*}
Hence $\|\phi\|_{H^1_z}\leq Ce_r$. Differentiating $\phi$ and
$\langle\phi,\psi_i\rangle=0$, we obtain
\begin{align*}
 P&:=D_y\xi+\sum_j(\psi_j-\psi_{j,h})Dh_j,\qquad
 D_y\phi=P+\sum_j\psi_jD\zeta_j,\\
 \sum_jJ_{ij}D\zeta_j&=-\langle P,\psi_i\rangle+
                     Dh_i\langle\phi,\psi_i'\rangle .
\end{align*}
Since $\|P\|_2\leq Ce_r$ and $\|J^{-1}\|\leq C$, we have
$|D\zeta|+\|D_y\phi\|_2\leq Ce_r$. This proves \eqref{eqn:2-2}.
By the estimates for $h_i$, we obtain \eqref{eqn:2-3} and
\begin{align*}
    |Df_i|&\leq |Dh_i|+Ce_r\leq Cr^{-1+\beta},\\
     I_i&:=e^{-\lambda_i(f_{i+1}-f_i)}
         =e^{-\lambda_i(h_{i+1}-h_i)}(1+O(e_r))\leq Cr^{-2}.
\end{align*}

To prove \eqref{eqn:2-4}, let's define $U_i:=g_i(z-f_i)$ and
\begin{align*}
    M_{ij}&:=\langle\psi_j,\psi_i\rangle,\qquad
    B_i:=\left\langle W'(G_f)-\sum_jW'(U_j),\psi_i\right\rangle,\\
    D_*&:=\min_{i<k}(f_{i+1}-f_i)
         \geq\frac{2\log r}{\max_{i<k}\lambda_i}-C .
\end{align*}
We apply \cite[Proposition~4.7]{LiuSheet} at each fixed $y$.
By \textbf{Section~\ref{sec:1}}, the extension of $W$ satisfies
\cite[(1.1)]{LiuSheet}, which allows $W''(1)\neq W''(-1)$.
The positions in that proposition are ordered with minimum gap
$D=D_*\longrightarrow\infty$. With $s_1=1$ and $g(0)=0$, their
$G$ is $G_f$ and the test for layer $i$ is
$s_i g'(s_i(z-f_i))=\psi_i$. In the $i$th gap,
$g_i(t)=g_{i+1}(-t)=g(s_it)$. Hence the coefficients in
\cite[(4.34), (4.36)]{LiuSheet} satisfy
\begin{align*}
  2W''(s_i)(A_{s_i}^{(0)})^2
     e^{-\sqrt{W''(s_i)}(f_{i+1}-f_i)}=\sigma K_iI_i .
\end{align*}
By (4.36) there with no position derivatives, the contribution of
the right neighbor has positive sign in $B_i$ and that of the left
neighbor has negative sign. Applying also (4.37) to the first
function in (4.35), we obtain
\begin{align*}
    |B_i-\sigma(K_iI_i-K_{i-1}I_{i-1})|
     +\|(W''(G_f)-W''(U_i))\psi_i\|_2^2
     &\leq Ce^{-c_WD_*}\sum_{j<k}I_j\leq Cr^{-2-a}
\end{align*}
for some $a>0$. The diagonal terms satisfy $M_{ii}=\sigma$ and
$\langle\psi'_i,\psi_i\rangle=0$. If $i\neq j$, then by exponential
decay and $|z-f_j|+|z-f_i|\geq D_*$, we have
\begin{align*}
    |M_{ij}|+|\langle\psi'_j,\psi_i\rangle|
    &\leq C\int_\R e^{-c(|z-f_j|+|z-f_i|)}\,dz\\
    &\leq Ce^{-cD_*/2}\int_\R e^{-c|z-f_i|/2}\,dz
     \leq Cr^{-a},
\end{align*}
where we decrease $a$ if necessary so that $0<a<1$.

We choose $0<20\beta<\min\{a,1\}$. As in \cite[(4.39)]{LiuSheet},
we multiply $\Delta u=W'(u)$ by the derivative of each profile
and integrate. For this purpose, we use the identities
\begin{align*}
    \Delta U_j&=W'(U_j)+\psi_j'|Df_j|^2-\psi_j\Delta_y f_j,\\
     D_y\psi_i&=-\psi_i'Df_i,\qquad
     \Delta_y\psi_i=\psi_i''|Df_i|^2-\psi_i'\Delta_y f_i .
\end{align*}
Differentiating the orthogonality conditions twice and integrating
by parts in the vertical variable, we obtain
\begin{align*}
    0=\Delta_y\langle\phi,\psi_i\rangle
     &=\langle\Delta_y\phi,\psi_i\rangle
       -2Df_i\cdot\langle D_y\phi,\psi_i'\rangle\\
     &\quad+|Df_i|^2\langle\phi,\psi_i''\rangle
       -\Delta_y f_i\langle\phi,\psi_i'\rangle,\\
     \langle\partial_z^2\phi,\psi_i\rangle
     &=\langle\phi,\psi_i''\rangle=\langle W''(U_i)\phi,\psi_i\rangle .
\end{align*}
The interior estimates for $u$ and the exponential decay of the test
functions justify these operations. Substituting $u=G_f+\phi$ into
the equation, we collect the coefficients of $\Delta_y f_j$. They
form the same matrix $J_{ij}=M_{ij}-\delta_{ij}\langle\phi,\psi_i'\rangle$
as above, evaluated at $\zeta=\zeta(y)$. More precisely, we have
\begin{align*}
    \sum_j J_{ij}\Delta_y f_j+B_i
     &=\sum_j |Df_j|^2\langle\psi_j',\psi_i\rangle
      +2Df_i\cdot\langle D_y\phi,\psi_i'\rangle
      -|Df_i|^2\langle\phi,\psi_i''\rangle\\
     &\quad-\langle (W''(G_f)-W''(U_i))\phi+N_f,\psi_i\rangle,\\
     N_f&=W'(G_f+\phi)-W'(G_f)-W''(G_f)\phi .
\end{align*}
By Taylor's formula, $|N_f|\leq C|\phi|^2$. Using the above integral
estimates and \eqref{eqn:2-2}, we obtain
\begin{align*}
    \Big|\sum_j |Df_j|^2\langle\psi_j',\psi_i\rangle\Big|
     &\leq Cr^{-2+2\beta-a},\\
     |Df_i|\|D_y\phi\|_2+|Df_i|^2\|\phi\|_2
     &\leq Cr^{-1+\beta}e_r=Cr^{-3+4\beta},\\
     |\langle(W''(G_f)-W''(U_i))\phi,\psi_i\rangle|
     &\leq Cr^{-a}\|\phi\|_2\leq Cr^{-2+3\beta-a},\\
     |\langle N_f,\psi_i\rangle|
     &\leq C\|\psi_i\|_\infty\|\phi\|_2^2\leq Cr^{-4+6\beta}.
\end{align*}
Let's define $\eta:=\min\{a-3\beta,1-4\beta\}>0$. Since
$J^{-1}=\sigma^{-1}\mathrm{Id}+O(r^{-a}+e_r)$ and $B_i=O(r^{-2})$,
we have
\begin{align*}
    \Delta_y f_i=-\sum_j(J^{-1})_{ij}B_j+O(r^{-2-\eta})
                  =-\sigma^{-1}B_i+O(r^{-2-\eta}).
\end{align*}
By the estimate for $B_i$, we obtain \eqref{eqn:2-4}.
\end{proof}

\begin{proposition}\label{prop:2-4}
Let $u$ be a nonconstant solution of \eqref{eqn:1-1} of finite Morse
index in $\R^3$. With the notation of \textbf{Lemma~\ref{lem:2-3}},
there exist $c_i,b_i\in\R$ and $\delta>0$ such that
\begin{align*}
    \sum_{i=1}^k c_i=0,\qquad
    \lambda_i(c_{i+1}-c_i)>2\quad\textnormal{for }i<k,\qquad
    |\Delta_y f_i|\leq Cr^{-2-\delta}.
\end{align*}
For any sufficiently small $\beta>0$ and
$0<\gamma<\min\{\delta,1-3\beta\}$, we have
\begin{align*}
    h_i(y)&=c_i\log r+b_i+O(r^{-\gamma}),\qquad
    Dh_i(y)=c_i y/r^2+O(r^{-1-\gamma}),\\
    |h_i-f_i|+|D(h_i-f_i)|&\leq Cr^{-1-\gamma}.
\end{align*}
\end{proposition}

\begin{proof}
By \textbf{Subsection~\ref{subsec:2-2}}, every blowdown is supported
on a plane. If $k=1$, then $u=g_1(z-b_1)$, so the choice
$f_1=h_1=b_1$ in \textbf{Lemma~\ref{lem:2-3}} makes $\phi=0$ and $c_1=0$.

Suppose $k\geq2$. We fix $0<\beta_0<1/3$ sufficiently small in
\textbf{Lemma~\ref{lem:2-3}} and use $\eta=\eta(\beta_0)$ in
\eqref{eqn:2-4}. Since $f_i-h_i=o(1)$ by \eqref{eqn:2-2},
\eqref{eqn:2-3} yields
\begin{align*}
 I_i=e^{-\lambda_i(h_{i+1}-h_i)}e^{o(1)}\leq Cr^{-2}.
\end{align*}
In logarithmic polar coordinates, let's define $t:=\log r$
and $\omega(\theta):=(\cos\theta,\sin\theta)$. For
$L=\partial_t^2+\partial_\theta^2$, the identities
\begin{align*}
    \partial_t=r\partial_r,\qquad
     L=r^2\partial_r^2+r\partial_r+\partial_\theta^2=r^2\Delta_y
\end{align*}
show that we can write \eqref{eqn:2-4} on the cylinder by multiplying
both sides by $r^2$. To include the factor $r^2$ in the exponential
terms, let's define
\begin{align*}
    \kappa_1=0,\qquad \kappa_{i+1}-\kappa_i=2/\lambda_i,\qquad
     v_i(t,\theta)=f_i(e^t\omega(\theta))-\kappa_it .
\end{align*}
Since $Lt=0$, a direct computation yields
\begin{align*}
    r^2I_i
     &=\exp\bigl(2t-\lambda_i(v_{i+1}-v_i)-\lambda_i(\kappa_{i+1}-\kappa_i)t\bigr)
       =e^{-\lambda_i(v_{i+1}-v_i)},\\
     P_i&:=K_ir^2I_i\leq C,\qquad P_0=P_k=0,\\
     Lv_i&=P_{i-1}-P_i+E_i,\qquad |E_i|\leq Cr^2 r^{-2-\eta}=Ce^{-\eta t}.
\end{align*}
In particular, the interaction terms are the negative gradient of
a nonnegative function. Indeed, we have
\begin{align*}
    V(v)=\sum_{j<k}\frac{P_j}{\lambda_j},\qquad
     \frac{\partial V}{\partial v_i}
     =\sum_{j<k}P_j(\delta_{ij}-\delta_{i,j+1})=P_i-P_{i-1}.
\end{align*}

The average of $v$ on each circle is defined by
$\bar v(t):=(2\pi)^{-1}\int_0^{2\pi}v(t,\theta)\,d\theta$.
For the difference $w=v-\bar v$, we claim that for any
$0\leq\gamma<1$, we have
\begin{equation}\label{eqn:2-5}
    Lv=O(e^{-\gamma t})\quad\Longrightarrow\quad
     |w|+|\nabla_{t,\theta}w|=O(e^{-\gamma t}).
\end{equation}
To prove this claim, let's consider the function
$A(t)=\|w(t,\cdot)\|_{L^2(\mathbb S^1)}$. If $A>0$, then by
differentiation and the Cauchy--Schwarz inequality we obtain
\begin{align*}
    AA'&=\int_{\mathbb S^1}w\cdot w_t,\qquad
     (A')^2\leq\int_{\mathbb S^1}|w_t|^2,\\
     (A')^2+AA''&=\int_{\mathbb S^1}(|w_t|^2+w\cdot w_{tt})\\
     &=\int_{\mathbb S^1}(|w_t|^2+|w_\theta|^2+w\cdot Lv).
\end{align*}
Here we used $w_{tt}=Lv-\overline{Lv}-w_{\theta\theta}$,
$\int w=0$ and integration by parts in the last equality. By the
Poincar\'e inequality on the circle, we have
\begin{align*}
    AA''\geq\int_{\mathbb S^1}|w_\theta|^2-CAe^{-\gamma t}
           \geq A^2-CAe^{-\gamma t}.
\end{align*}
For fixed large $T$ and any $\epsilon>0$, let's define
$H(t):=C_\gamma e^{-\gamma t}+\epsilon e^t$. We choose $C_\gamma$
independently of $\epsilon$ so that $C_\gamma e^{-\gamma T}\geq A(T)$
and $(1-\gamma^2)C_\gamma\geq C$. It follows that
\begin{align*}
    -A''+A\leq Ce^{-\gamma t}\leq-H''+H\quad\textnormal{on }\{A>0\}.
\end{align*}
Since $A=O(e^{\beta_0 t})$ by \eqref{eqn:2-3} and $\beta_0<1$, we have $A-H<0$ for all
sufficiently large $t$. If $A-H$ had a positive maximum, it would
occur in the interior. At this point $A>0$ and $(A-H)''\leq0$,
which contradicts the above inequality.

Letting $\epsilon\downarrow0$, we obtain $A\leq C_\gamma e^{-\gamma t}$.
On the strip $Q_b=(t-b,t+b)\times\mathbb S^1$, we have
$Lw=Lv-\overline{Lv}$. By interior estimates and the Sobolev
embedding theorem in dimension two, we obtain
\begin{align*}
    \|w\|_{L^\infty(Q_1)}&\leq C\|w\|_{W^{2,2}(Q_1)}
     \leq C(\|w\|_{L^2(Q_2)}+\|Lw\|_{L^2(Q_2)})\leq Ce^{-\gamma t},\\
     \|w\|_{C^1(Q_{1/2})}&\leq C\|w\|_{W^{2,4}(Q_{1/2})}
     \leq C(\|w\|_{L^4(Q_1)}+\|Lw\|_{L^4(Q_1)})\leq Ce^{-\gamma t}.
\end{align*}

This proves the claim. Since $P_i\leq C$, by taking $\gamma=0$ we
obtain $|w|+|w_t|+|v_\theta|\leq C$. Moreover,
$\bar v''=\overline{Lv}=O(1)$, which implies that
$|v_t|\leq|\bar v'|+|w_t|\leq C(1+t)$.

We will show that the derivative of the average is in fact bounded.
For this purpose, let's consider the function defined by
\begin{align*}
    \mathcal H(t)=\int_{\mathbb S^1}
     \left(\frac12|v_t|^2-\frac12|v_\theta|^2+V(v)\right)d\theta .
\end{align*}
Differentiating, integrating by parts in $\theta$ and using
$Lv+\nabla_v V=E$, we obtain
\begin{align*}
    \mathcal H'(t)
     &=\int_{\mathbb S^1}(v_{tt}\cdot v_t-v_\theta\cdot v_{t\theta}
                              +\nabla_v V\cdot v_t)\,d\theta\\
     &=\int_{\mathbb S^1}(v_{tt}+v_{\theta\theta}+\nabla_v V)\cdot v_t\,d\theta
       =\int_{\mathbb S^1}E\cdot v_t\,d\theta=O((1+t)e^{-\eta t}).
\end{align*}
In particular, $\displaystyle |\mathcal H(t)|\leq|\mathcal H(T)|+\int_T^\infty|\mathcal H'|\leq C$.
Since $V\geq0$ and $|v_\theta|\leq C$, we conclude that
\begin{align*}
    2\pi|\bar v'(t)|^2\leq\int_{\mathbb S^1}|v_t|^2
     \leq2\mathcal H(t)+\int_{\mathbb S^1}|v_\theta|^2\leq C .
\end{align*}

For $j<k$, we average the first $j$ equations in $\theta$ and add
them. All interactions except $P_j$ cancel, so by integration we have
\begin{align*}
    \sum_{i=1}^j\bar v_i''
     &=\sum_{i=1}^j(\overline{P_{i-1}}-\overline{P_i}+\overline{E_i})
       =-\overline{P_j}+\sum_{i=1}^j\overline{E_i},\\
     \int_T^S\overline{P_j}\,dt
     &=\sum_{i=1}^j\left(\bar v_i'(T)-\bar v_i'(S)
                         +\int_T^S\overline{E_i}\,dt\right)
     \leq C+C\int_T^\infty e^{-\eta t}\,dt .
\end{align*}
Letting $S\longrightarrow\infty$ and using $dy=r^2dt\,d\theta$, we obtain
\begin{align*}
    \int_{|y|>e^T} I_j\,dy
     =\frac{2\pi}{K_j}\int_T^\infty\overline{P_j}\,dt<\infty.
\end{align*}
Since $|\bar v_i''|\leq\overline{P_{i-1}}+\overline{P_i} +Ce^{-\eta t}$,
the second derivative of each average is integrable. Hence there exist
constants $a_i\in\R$ such that
\begin{align*}
    \bar v_i'(t)\longrightarrow a_i,\qquad
     \frac{v_i(t,\theta)}t
     =\frac{\bar v_i(T)+w_i(t,\theta)}t
      +\frac1t\int_T^t\bar v_i'(s)\,ds\longrightarrow a_i
\end{align*}
uniformly in the angle. Since $P_i=K_i e^{-\lambda_i(v_{i+1}-v_i)}\leq C$,
we have $v_{i+1}-v_i\geq-C$. Dividing by $t$ and letting $t$ tend to
infinity, we obtain $a_{i+1}\geq a_i$.

We claim that all these inequalities are strict. Indeed, for each
$i$ with $a_{i+1}>a_i$, by uniform convergence we have for all
sufficiently large $t$,
\begin{align*}
    v_{i+1}-v_i\geq\frac12(a_{i+1}-a_i)t,\qquad
     P_i\leq K_i e^{-\lambda_i(a_{i+1}-a_i)t/2}.
\end{align*}
To prove the claim, we proceed by contradiction as in
\cite[proof of Theorem~1.4, (72)--(73)]{Florit}. Suppose that
$a_p=\cdots=a_q$ for a maximal group of consecutive indices with $p<q$.
At either end of this group we have a strict inequality unless the
corresponding interaction is zero. By the above estimate,
$P_{p-1}+P_q=O(e^{-\delta t})$ for some $0<\delta\leq\eta$, also
when $p=1$ or $q=k$.

Let's define $B:=\bar v_q-\bar v_p$. Subtracting the equations for the
two averages and using the equality of their limiting slopes, we have
\begin{align*}
    B''&=\overline{P_{q-1}}+\overline{P_p}
          -\overline{P_q}-\overline{P_{p-1}}+\overline{E_q}-\overline{E_p}
          \geq-Ce^{-\delta t},\\
     B'(t)&=-\int_t^\infty B''(s)\,ds\leq(C/\delta)e^{-\delta t}
     \qquad\textnormal{since }B'(\infty)=a_q-a_p=0 .
\end{align*}
Integrating once more, we obtain $B(t)\leq C$. Since $w$ is bounded, we have
\begin{align*}
    \sum_{i=p}^{q-1}(v_{i+1}-v_i)=B+w_q-w_p\leq C .
\end{align*}
For each $(t,\theta)$, at least one of these differences is at most
$C/(q-p)$. By the definition of the interaction, we must have
\begin{align*}
    \sum_{i=p}^{q-1}P_i\geq
     \min_{p\leq i<q}\bigl(K_i e^{-\lambda_i C/(q-p)}\bigr)>0 ,
\end{align*}
which contradicts $\displaystyle \int_T^\infty\sum_{i=p}^{q-1}\overline{P_i}\,dt<\infty$.
This proves the claim.

For the slopes $c_i=a_i+\kappa_i$, we have
$\lambda_i(c_{i+1}-c_i)=2+\lambda_i(a_{i+1}-a_i)>2$.
Let's define the positive constant
\begin{align*}
    \delta=\min\left\{\eta,\frac12\min_{i<k}\bigl(\lambda_i(a_{i+1}-a_i)\bigr)\right\}>0 .
\end{align*}
By the estimate for each interaction, we have $P_i+|Lv_i|\leq Ce^{-\delta t}$
and $|\Delta_y f_i|=r^{-2}|Lv_i|\leq Cr^{-2-\delta}$. Integrating the
equation for the average twice, we obtain
\begin{align*}
    |\bar v_i'(t)-a_i|&\leq\int_t^\infty |\bar v_i''(s)|\,ds\leq Ce^{-\delta t},\\
     b_i&:=\bar v_i(T)-a_iT+\int_T^\infty(\bar v_i'(s)-a_i)\,ds,\\
     |\bar v_i(t)-a_it-b_i|&\leq\int_t^\infty|\bar v_i'(s)-a_i|\,ds\leq Ce^{-\delta t}.
\end{align*}
With $\delta$ fixed, we apply \eqref{eqn:2-5} for any sufficiently
small $\beta>0$ and $0<\gamma<\min\{\delta,1-3\beta\}$. Since $\omega'(\theta)$ is the unit
vector in the angular direction, we have
\begin{align*}
    f_i&=\kappa_i t+\bar v_i+w_i=c_i\log r+b_i+O(r^{-\gamma}),\\
     Df_i&=r^{-1}\bigl[(\kappa_i+\bar v_i'+\partial_tw_i)\omega
                          +(\partial_\theta w_i)\omega'\bigr]
           =c_i y/r^2+O(r^{-1-\gamma}).
\end{align*}
Since $-2+3\beta<-1-\gamma$, by \eqref{eqn:2-2} we have
$|h_i-f_i|+|D(h_i-f_i)|\leq Cr^{-1-\gamma}$. In particular, the
same expansions hold for $h_i$ and $Dh_i$.

It remains to show that $\sum_i c_i=0$. By the definition
$e_u=\frac12|\nabla u|^2+W(u)$ and the equation for $u$, we have
\begin{align*}
    \operatorname{div}(u_z\nabla u-e_u e_z)
     =u_z\Delta u+\nabla u_z\cdot\nabla u-\partial_z e_u
     =u_z(\Delta u-W'(u))=0 .
\end{align*}
On the cylinder $\{|y|<R,\ |z|<T\}$, the outward unit normal is
$\pm e_z$ on the two bases and $(\omega,0)$ on the lateral boundary.
By the divergence theorem, we obtain
\begin{align*}
    0=R\int_0^{2\pi}\int_{-T}^T u_r u_z\,dz\,d\theta
         +\int_{|y|<R}[u_z^2-e_u]_{z=-T}^{z=T}\,dy .
\end{align*}
For fixed $R$ and any $M>0$, the zeros with $|y|\leq R+M$
have bounded height by \textbf{Subsection~\ref{subsec:2-2}}.
For large $T$, the distance from either base to $\Sigma\cup K_0$
is therefore at least $M$. By \cite[(2.14)]{Energy}, we have
\begin{align*}
 \limsup_{T\longrightarrow\infty}
 \left|\int_{|y|<R}[u_z^2-e_u]_{z=-T}^{z=T}\,dy\right|
 \leq C R^2 e^{-2\mu M}\longrightarrow0\quad\textnormal{as }M\longrightarrow\infty .
\end{align*}
Here $K_0$ and $\mu$ are as in the proof of \textbf{Lemma~\ref{lem:2-3}}.
On $r=R$,
differentiating $u=G_f+\phi$ yields
\begin{align*}
    u_r=-\sum_i(\partial_r f_i)\psi_i+\partial_r\phi,\qquad
     u_z=\sum_j\psi_j+\partial_z\phi .
\end{align*}
Using $\|\psi_i\|_2=\sqrt\sigma$, $|\partial_r f_i|\leq C/R$
and \eqref{eqn:2-2}, uniformly in $\theta$ we have
\begin{align*}
    \int_\R |u_ru_z|\,dz\leq\|u_r\|_2\|u_z\|_2\leq C/R .
\end{align*}
Hence we may let $T\longrightarrow\infty$ under the angular integral
by dominated convergence. With $M_{ij}=\langle\psi_i,\psi_j\rangle$,
we estimate the error by
\begin{align*}
    \left|\langle u_r,u_z\rangle+
              \sum_{i,j}(\partial_r f_i)M_{ij}\right|
     &\leq C\bigl(\|\partial_r\phi\|_2+R^{-1}\|\partial_z\phi\|_2
                 +\|\partial_r\phi\|_2\|\partial_z\phi\|_2\bigr)\\
     &\leq CR^{-2+3\beta}.
\end{align*}
By the above expansions, $R\partial_rf_i=c_i+O(R^{-\gamma})$ and
$M_{ij}=\sigma\delta_{ij}+O(R^{-a})$. Substituting into the integral
over the lateral boundary, we obtain
\begin{align*}
    0&=R\int_0^{2\pi}\langle u_r,u_z\rangle\,d\theta\\
      &=-\sigma\int_0^{2\pi}\sum_i R\partial_rf_i\,d\theta
          +O(R^{-a}+R^{-1+3\beta})\\
      &=-2\pi\sigma\sum_i c_i+O(R^{-\gamma}+R^{-a}+R^{-1+3\beta}).
\end{align*}
Letting $R\longrightarrow\infty$, we conclude that $\sum_i c_i=0$.
\end{proof}

We record a consequence for the horizontal derivatives. Since
$\|g_i'\|_2=\sqrt{\sigma}$, by \eqref{eqn:2-2} and
\textbf{Proposition~\ref{prop:2-4}}, we have
\begin{equation}\label{eqn:2-6}
 \|\nabla_yu(y,\cdot)\|_2
 \leq\sum_i |Df_i|\|g_i'\|_2+\|\nabla_y\phi\|_2
 \leq C(r^{-1}+r^{-2+3\beta})\leq C/r .
\end{equation}

To study solutions with a plane of reflection, we compare the
Dirichlet and Neumann indices on a half-space.

\begin{lemma}\label{lem:2-4}
Let $H\subset\R^3$ be an open half-space with boundary $P$, and let
$L=-\Delta+V$ with $V$ real, smooth and bounded on $\overline H$.
We denote the corresponding bilinear form by $Q_H$ and its indices
on $C_c^\infty(H)$ and $C_c^\infty(\overline H)$ by $I_D$ and $I_N$,
respectively. The functions in the latter space need not vanish
on the boundary. Suppose that $I_D<\infty$ and that
$w_1,\ldots,w_b$ are linearly independent real solutions of
$Lw_j=0$ in $H$, smooth up to $P$, satisfying
\begin{align*}
    w_j|_P=0,\qquad \int_{B_R\cap H} w_j^2\leq C_jR^2\quad\textnormal{for all }R\geq1.
\end{align*}
Then we have $I_N\geq I_D+b$.
\end{lemma}

\begin{proof}
Let $E\subset C_c^\infty(H)$ be a negative subspace of dimension $I_D$.
We only need to find a $b$-dimensional negative subspace in the
$Q_H$-orthogonal complement of this space.

We claim that the outward normal derivatives on the boundary are
linearly independent. Indeed, let $\nu$ denote the outward unit normal.
If $w=\sum_j c_jw_j$ satisfies $\partial_\nu w|_P=0$, we extend
$w,V$ by zero. Since both the trace and the normal derivative vanish,
by Green's formula and elliptic regularity we have
\begin{align*}
    w\in H^1_{\rm loc}(\R^3),\qquad
     \Delta w=Vw\in L^2_{\rm loc}(\R^3),\qquad w\in H^2_{\rm loc}(\R^3).
\end{align*}
By unique continuation \cite[pp.~235--236]{Aronszajn}, we have $w=0$.
Since the solutions are linearly independent, $c_j=0$ for all $j$,
which proves the claim.

Consider the map
\begin{align*}
    T:C_c^\infty(P)\longrightarrow\R^b,\qquad
     (Tf)_j=\int_P f\,\partial_\nu w_j.
\end{align*}
If $c\perp\operatorname{Im}T$, then $\sum_j c_j\partial_\nu w_j=0$
in $\mathcal D'(P)$ and hence pointwise by continuity. By the claim,
$c=0$, so $T$ is onto. Choose $Tf_l=e_l$ and $\chi\in C_c^\infty(\R)$
with $\chi(0)=1$. For $y\in P$ and $t\geq0$, the functions
\begin{align*}
    \eta_l(y-t\nu)=f_l(y)\chi(t)
\end{align*}
belong to $C_c^\infty(\overline H)$ and have trace $f_l$.
Since $Q_H|_E<0$, we can subtract
their $Q_H$-projections onto $E$ without changing the boundary values.
By Green's formula, we obtain
\begin{align*}
    Q_H(w_j,E)=Q_H(\eta_l,E)=0,\qquad
     Q_H(w_j,\eta_l)=\int_P\eta_l\,\partial_\nu w_j=\delta_{jl}.
\end{align*}
For the smooth cutoff $\chi_R$ of \textbf{Lemma~\ref{lem:2-1}},
let's define $W_{j,R}:=\chi_R w_j$ and $A_R:=(Q_H(W_{i,R},W_{j,R}))_{ij}$.
Since $w_j|_P=0$, we may test with $\chi_R^2w_j$. By polarization
and the cutoff estimate of that lemma applied to $\mathbf1_H w_j$,
we obtain
\begin{align*}
 (A_R)_{ij}=\int_H w_iw_j|\nabla\chi_R|^2,\qquad
 |(A_R)_{ij}|\leq\sqrt{(A_R)_{ii}(A_R)_{jj}}\leq C/\log R .
\end{align*}
For large $R$, the cutoff does not change the pairings with $E,\eta_l$. Let's define
$B:=(Q_H(\eta_i,\eta_j))_{ij}$. On the $Q_H$-orthogonal complement of
$E$, we have
\begin{align*}
    \bigl(Q_H(W_{i,R}-t\eta_i,W_{j,R}-t\eta_j)\bigr)_{ij}
     =A_R-2t\,\mathrm{Id}+t^2B\leq -t\,\mathrm{Id}
\end{align*}
provided we choose $t>0$ so small that $t\|B\|\leq1/2$ and $R$ so
large that $\|A_R\|\leq t/2$. Since $W_{j,R}-t\eta_j\in C_c^\infty(\overline H)$,
their span and $E$ form a negative subspace of dimension $I_D+b$.
This proves $I_N\geq I_D+b$.
\end{proof}

\begin{proposition}\label{prop:2-5}
Let $u$ be a nonconstant solution of \eqref{eqn:1-1} in $\R^3$ of
finite Morse index with a plane of reflection. If this plane is
perpendicular to the plane of the ends and $Q_u\geq0$ on tests
supported in one of the two open half-spaces, then $u$ is invariant
under rotations about a line perpendicular to the plane of the ends.
For such a perpendicular plane of reflection, if $I\leq3$, then the
same axial symmetry holds and $k\leq3$. For any plane of reflection,
if $I=1$ or $I=2$, then $k=2$.
\end{proposition}

\begin{proof}
Let $H$ be either half-space bounded by the plane of reflection.
Let's define $L:=-\Delta+W''(u)$ and use the indices $I_N,I_D$
of \textbf{Lemma~\ref{lem:2-4}}. We claim that $I\geq I_N+I_D$.
Take arbitrary finite-dimensional negative spaces $E_N,E_D$ of
Neumann and Dirichlet tests, respectively. In coordinates
$H=\{(x',s):s>0\}$, for $f\in E_N$ and $g\in E_D$ let's define
\begin{align*}
 f_e(x',s)=f(x',|s|),\qquad g_o(x',s)=\operatorname{sgn}(s)g(x',|s|).
\end{align*}
Since $g$ vanishes near the plane, $g_o$ is smooth. The function
$f_e$ is Lipschitz, since $f$ has bounded gradient on the closed
half-space and $\big||s|-|t|\big|\leq|s-t|$. Both extensions have
compact support and belong to $H^1(\R^3)$. In particular, a.e.,
\begin{align*}
 \nabla f_e(x',s)&=\big(\nabla_{x'}f(x',|s|),
                  \operatorname{sgn}(s)\partial_s f(x',|s|)\big),\\
 Q_u(f_e+g_o)&=2Q_H(f)+2Q_H(g)
\end{align*}
by reflection symmetry. The extended spaces have zero intersection
by parity, so their direct sum is negative. Let $v_1,\ldots,v_b$
be a basis of this sum. For a smooth compactly supported mollifier
$\rho_\delta$, let $v_{i,\delta}=\rho_\delta*v_i$. Since
$v_{i,\delta}\to v_i$ in $H^1$ and $W''(u)$ is bounded, we have
\begin{align*}
 G_\delta:=\big(Q_u(v_{i,\delta},v_{j,\delta})\big)_{i,j}
 \longrightarrow \big(Q_u(v_i,v_j)\big)_{i,j}<0 .
\end{align*}
For small $\delta$, $G_\delta<0$, so the smooth tests are linearly
independent and span a negative space. Hence
$b=\dim E_N+\dim E_D\leq I$ for all such spaces, and $I_N+I_D\leq I$.

Suppose that the plane of reflection is vertical. By a change of
coordinates, we may assume that $H=\{y_2>0\}$. If $k=1$, the solution
is planar and therefore axially symmetric. Suppose that $k\geq2$.
Differentiating the solution with respect to
translations and rotations, we obtain two Jacobi fields. Since both
are odd across $\partial H$, we have
\begin{align*}
    T=u_{y_2},\quad J=y_1u_{y_2}-y_2u_{y_1},\qquad
     LT=LJ=0,\qquad T|_{\partial H}=J|_{\partial H}=0.
\end{align*}
We have $\displaystyle \int_{B_R}T^2\leq2E_u(B_R)\leq CR^2$.
We choose $R_0$ so that for $r>R_0$ we have the bound in \eqref{eqn:2-6}. Since $J^2\leq r^2|\nabla_yu|^2$,
it follows from \eqref{eqn:2-6} that for $R>R_0$,
\begin{align*}
    \int_{B_R}J^2
     \leq 2R_0^2 E_u(B_R)
         +\int_{R_0<|y|<R}r^2\int_{\R}|\nabla_yu|^2\,dz\,dy
     \leq CR^2 .
\end{align*}

If $I_D=0$, we claim that each nonzero
$w\in\operatorname{span}_{\R}\{T,J\}$ has a strict sign in the half-space.
Let's define $w^+:=\max(w,0)$. With the logarithmic cutoff in
\textbf{Lemma~\ref{lem:2-1}}, we test $Lw=0$ with $\chi_R^2w^+$. This test is
admissible by the zero trace and smooth approximation. By stability,
for any $\xi\in C_c^\infty(H)$ and all sufficiently large $R$, we have
\begin{align*}
    Q_H(\chi_Rw^+)&=\int_H(w^+)^2|\nabla\chi_R|^2
        \leq C_w(1+\log R)/(\log R)^2,\\
     |Q_H(w^+,\xi)|^2&=|Q_H(\chi_Rw^+,\xi)|^2
          \leq Q_H(\chi_Rw^+)\,Q_H(\xi)\longrightarrow0 .
\end{align*}
It follows that $Lw^+=0$ weakly. By unique continuation as in
\textbf{Lemma~\ref{lem:2-1}} and Harnack's inequality, each nonzero $w$ has
a strict sign in $H$. In particular, evaluation at any fixed $X\in H$
is injective, which implies that $\dim\operatorname{span}_{\R}\{T,J\}|_H\leq1$.

Since $k\geq2$, we have $I>0$. If $T\equiv0$, the vector
$e_{y_2}$ would be a period of $u$, contrary to
\textbf{Subsection~\ref{subsec:2-2}}.
If $I_D=0$, then $J$ is a multiple of $T$ in $H$. For some $b\in\R$ we have
\begin{align*}
    J=bT\ \textnormal{in }H
     \quad\Longrightarrow\quad
     \big((y_1-b)\partial_{y_2}-y_2\partial_{y_1}\big)u=0
     \quad\textnormal{in }\R^3
\end{align*}
by odd reflection. That is, the solution is invariant under rotations
about the line $\{y_1=b,y_2=0\}$.

If the solution is not axially symmetric, then we must have $I_D\geq1$
and $T,J$ must be linearly independent. By \textbf{Lemma~\ref{lem:2-4}}, we obtain
\begin{align*}
    I\geq I_N+I_D\geq 2I_D+2\geq4 .
\end{align*}
Hence the solution is axially symmetric whenever $I\leq3$.
By \textbf{Proposition~\ref{prop:2-3}}, if $k\geq3$, then
$I\geq\lfloor k/2\rfloor+2$. In particular, $k\leq3$ for $I=3$
and $k\leq2$ for $I\leq2$.

Suppose that $I\in\{1,2\}$. Let $\mathcal R$ denote reflection across $\partial H$.
By the symmetry calculation in the proof of \textbf{Lemma~\ref{lem:1-1}}
with center on $\partial H$, we have
$D\mathcal R(P_\infty)=P_\infty$. Hence $D\mathcal R(e_z)=\pm e_z$.
It remains to consider the case where
the plane of reflection is horizontal and $H=\{z>z_0\}$. We have
\begin{align*}
    Lu_z=0,\qquad u_z|_{\partial H}=0,\qquad
     \int_{B_R}u_z^2\leq2E_u(B_R)\leq CR^2.
\end{align*}
Since $e_z$ is not a period, $u_z\not\equiv0$. By \textbf{Lemma~\ref{lem:2-4}}, $2\geq I\geq 2I_D+1$,
which implies that $I_D=0$. Applying the above argument to the positive
part of $u_z$, we conclude that $u_z$ has a strict sign in $H$.
By monotonicity on $[z_0,\infty)$ and reflection symmetry, we have
\begin{align*}
    k=\#\{z:u(y,z)=0\}
     =2\#\{z>z_0:u(y,z)=0\}+\mathbf{1}_{\{u(y,z_0)=0\}}\leq2
     \qquad\textnormal{for }|y|\gg1.
\end{align*}
Since $k=\ell/(\pi\sigma)>0$ and $I>0$ excludes $k=1$, in either
case we have $k=2$.
\end{proof}

\subsection{An index estimate using the two-component first-order equation}\label{subsec:2-4}

In this subsection, we prove that $k\leq2I$ for a nonplanar solution
in $\R^3$ of finite Morse index $I$ with $k$ ends. We call $u$
nonplanar if it cannot be written as $u(x)=v(e\cdot x)$ for any
$e\in\mathbb S^2$ and any function $v$ on $\R$. For the quartic
potential, this is \cite[Theorem~1.1, (1.3)]{IndexThree}.
We use the two-component equation of \cite[Sections~3--4]{IndexThree}
with coefficient $q'(u)$. To allow $q''$ to change sign, we will use
a matrix depending on $u$ and $\nabla u$ to compare two quadratic forms.

We choose coordinates $x=(y,z)\in\R^2\times\R$ as in
\textbf{Proposition~\ref{prop:2-4}}.
For $\mathbb C^2$-valued functions, let's define $\displaystyle D:=\sum_{j=1}^3 S_j\partial_j$, where
\begin{align*}
    S_1=\begin{pmatrix}0&1\\1&0\end{pmatrix},\qquad
     S_2=\begin{pmatrix}0&-i\\i&0\end{pmatrix},\qquad
     S_3=\begin{pmatrix}1&0\\0&-1\end{pmatrix}.
\end{align*}
By direct computation, we have $S_i^*=S_i$ and $S_iS_j+S_jS_i=2\delta_{ij}\mathrm{Id}$.
In particular, $D^*=-D$. For any $v\in\R^3$ and $b\in\mathbb C^2$, it follows that
\begin{align*}
    D^2=\sum_j\partial_j^2+\sum_{i<j}(S_iS_j+S_jS_i)\partial_i\partial_j
     =\Delta,\qquad
     |(S\cdot v)b|^2=b^*(S\cdot v)^2b=|v|^2|b|^2 .
\end{align*}
For $F=(F_1,F_2)\in C_c^\infty(\R^3;\mathbb C^2)$, let's define the quadratic form $Q$ by adding the two
scalar quadratic forms. We have
\begin{align*}
    Q(F)=\sum_{a=1}^2\int_{\R^3}
     (|\nabla F_a|^2+W''(u)|F_a|^2)\,dx,\qquad
     \big|Q(F)-\|\nabla F\|_2^2\big|\leq\max_{[-1,1]}|W''|\,\|F\|_2^2,
\end{align*}
where we used \eqref{eqn:1-1}. By polarization and density, we can extend
this form to $H^1(\R^3;\mathbb C^2)$.

\begin{lemma}\label{lem:2-5}
Let $u$ be a solution of \eqref{eqn:1-1} in $\R^3$ with positive
finite Morse index and $k$ ends. Let's define $B:=D+q'(u)$.
Then there exist $k$ smooth solutions $\psi_j$ of $B\psi_j=0$,
linearly independent over $\mathbb C$, and common smooth cutoffs
$0\leq\chi_R\leq1$, equal to one on $B_R^3$ and zero outside
$B_{R^2}^3$, such that
\begin{align*}
    \lim_{R\longrightarrow\infty}\int_{\R^3}|\nabla\chi_R|^2|\psi_j|^2=0
     \qquad\textnormal{for all }1\leq j\leq k.
\end{align*}
\end{lemma}
\begin{proof}
By \cite[Appendix~A.1, (A.2)]{Energy}, $u\equiv0$ has infinite
index, whereas $W''(\pm1)>0$ implies that the two wells have index
zero. Hence $u$ is nonconstant. We will use the smoothness of $q$
up to both endpoints. For $p=\pm1$ and small $t\geq0$, Taylor's
formula yields
\begin{align*}
 q(p(1-t))=t\left(2\int_0^1(1-s)W''(p(1-st))\,ds\right)^{1/2}.
\end{align*}
The expression in parentheses is smooth and equals $\lambda_p^2>0$
at $t=0$. Hence $q'(p)=-p\lambda_p$ and $\|q''\|_{L^\infty(-1,1)}<\infty$.

Let's define $\rho:=(1+|y|^2)^{1/2}$. We will prove that for some $0<a<1/2$
and some compact set $K$, we have
\begin{align*}
    \|\rho^{a-1}\psi\|_2\leq C\big(\|\rho^a B\psi\|_2+\|\psi\|_{L^2(K)}\big)
    \qquad\textnormal{for all }\psi\in C_c^\infty(\R^3;\mathbb C^2).
\end{align*}
This estimate will allow us to correct a linear combination of
approximate solutions on the ends. Each independent obstruction
to solving the equation will provide a further solution.

Since
$\lambda_j(c_{j+1}-c_j)>2$ for $j<k$, we can choose $0<\eta<\gamma$
such that $2+2\eta<\lambda_j(c_{j+1}-c_j)$ for every $j<k$.
For $r=|y|$, let's define $p_i:=c_i y/r^2$ and $d_j:=h_{j+1}-h_j$.
By the estimates for $h_i$ and \eqref{eqn:2-2}, we have
\begin{align*}
    Dh_i&=p_i+O(r^{-1-\eta}),\qquad
     e^{-\lambda_j d_j/2}\leq Cr^{-\lambda_j(c_{j+1}-c_j)/2}
     \leq Cr^{-1-\eta},\\
    \|u-G_h\|_{L^\infty_z}
     &\leq \|u-G_f\|_{H^1_z}+\|g'\|_\infty\sum_i|f_i-h_i|
     \leq Cr^{-2+3\beta}\leq Cr^{-1-\eta}.
\end{align*}
Here we used $\|v\|_\infty^2\leq2\|v\|_2\|v'\|_2$ on $\R$
and $\gamma<1-3\beta$.
For $\lambda_*=\min(\lambda_-,\lambda_+)$, we choose a positive constant $A$ such that $A\lambda_*>1+\eta$.
The boundaries of the strips are defined by
\begin{align*}
    M_0=h_1-A\log r,\quad M_j=(h_j+h_{j+1})/2\quad\textnormal{for all }1\leq j<k,
     \quad M_k=h_k+A\log r .
\end{align*}
For fixed $L>1$, we consider the strip $M_{i-1}-L<z<M_i+L$.
If $l<i$, then $z-h_l\geq d_l/2-L$. On the other hand, if $l>i$, then $h_l-z\geq d_{l-1}/2-L$.
By the decay of the one-dimensional solution, we have
\begin{align*}
    \begin{aligned}
     |g_l(z-h_l)-s_l|&\leq C_L e^{-\lambda_l d_l/2}&& (l<i),\\
     |g_l(z-h_l)+s_l|&\leq C_L e^{-\lambda_{l-1} d_{l-1}/2}&& (l>i).
     \end{aligned}
\end{align*}
Here we used $-s_l=s_{l-1}$ for $l>1$.
Since $\displaystyle \sum_{l<i}s_l-\sum_{l>i}s_l=s_1(1+(-1)^k)/2$, the constant terms in $G_h-g_i(z-h_i)$ cancel.
For $m_i(t):=q'(g_i(t))$, the mean value theorem yields
\begin{align*}
    |q'(u)-m_i(z-h_i)|
     \leq \|q''\|_\infty\big(|u-G_h|+|G_h-g_i(z-h_i)|\big)
     \leq C_L r^{-1-\eta}.
\end{align*}
We use this bound in place of \cite[(4.5)]{IndexThree}.
Let $p=-s_1$ in the lower exterior region $z<M_0+L$ and $p=s_k$
in the upper one $z>M_k-L$. By the same estimates,
\begin{align*}
    |u-p|\leq C_L(r^{-1-\eta}+e^{-\lambda_* A\log r})
    \qquad\textnormal{for all sufficiently large }r.
\end{align*}
For bounded $r$, the distance to $K_0\cup\{u=0\}$ tends to
infinity as $z\longrightarrow\pm\infty$, since the zeros have
bounded height over each fixed disk. The sign for large $|z|$
agrees with that at a fixed large radius by connectedness.
By the estimate following \eqref{eqn:2-1}, we have
\begin{align*}
 |u-p|\leq C\exp\left(-\frac{\lambda_*}{4\sqrt3}
       \operatorname{dist}((y,z),K_0\cup\{u=0\})\right)\longrightarrow0,
\end{align*}
where $K_0$ is a ball outside which $u$ is stable.
Hence $q'(u)\longrightarrow q'(p)=-p\lambda_p$ in both exterior regions.

To prove the weighted estimate on a strip, let's define $t:=z-h_i(y)$ and
\begin{align*}
    N=S_3\partial_t+m_i(t),\qquad D_y=S_1\partial_{y_1}+S_2\partial_{y_2},
     \qquad B_i^0=D_y+N
\end{align*}
in the variables $(y,t)$. Since $g'=q(g)$, the function
$v_i(t):=g'(s_it)$ satisfies
\begin{align*}
   v_i'=s_i m_i v_i,\qquad \int_\R v_i^2\,dt=\sigma.
\end{align*}
If $NU=0$, then $U_1'=-m_iU_1$ and $U_2'=m_iU_2$. Hence
$U_1=C_1v_i^{-s_i}$ and $U_2=C_2v_i^{s_i}$. Since $v_i^{-1}$
tends to infinity at both ends, we have
\begin{align*}
    \ker_{L^2_t}N=\mathbb C\phi_i,\qquad
     \phi_i(t)=\frac{v_i(t)}{\sqrt{\sigma}}
     \begin{cases}e_2,&s_i=1,\\ e_1,&s_i=-1,\end{cases}
\end{align*}
where $e_1,e_2$ are the standard coordinate vectors in $\mathbb C^2$.
For $N^*=-S_3\partial_t+m_i$, the two equations interchange. In particular, $\ker_{L^2_t}N^*=\mathbb C S_1\phi_i$.

We show that $\|h\|_{H^1_t}\leq C\|Nh\|_2$ for $h\perp\phi_i$.
Up to signs and order, the diagonal entries of $N$ are
$A_i:=\partial_t-s_i m_i$ and $A_i^*=-\partial_t-s_i m_i$.
Since $W=q^2/2$ and $g_i'=s_iq(g_i)$, we have
\begin{align*}
 A_i^*A_i=-\partial_t^2+m_i^2+s_im_i'
         =-\partial_t^2+W''(g_i),\qquad A_iv_i=0 .
\end{align*}
By the one-layer case of \cite[Lemma~4.8]{LiuSheet},
reflecting $t$ if $s_i=-1$, for $f\in H^1(\R)$ we have
\begin{align*}
 f\perp v_i\quad\Longrightarrow\quad
 \|A_if\|_2^2=\int_\R(|f'|^2+W''(g_i)|f|^2)\,dt\geq c\|f\|_{H^1}^2 .
\end{align*}
The estimate holds for complex $f=f_1+\mathrm i f_2$ as well.
Since $v_i$ and $m_i$ are real, we have
\begin{align*}
 f\perp v_i\quad\Longrightarrow\quad f_1,f_2\perp v_i,\qquad
 \|A_if\|_2^2=\sum_{l=1}^2\|A_if_l\|_2^2
 \geq c\sum_{l=1}^2\|f_l\|_{H^1}^2=c\|f\|_{H^1}^2 .
\end{align*}
Hence $A_i(H^1)$ is closed in $L^2$, since we can choose all
preimages perpendicular to $v_i$. Its orthogonal complement is zero,
as $A_i^*w=0$ implies $w=C/v_i\notin L^2$ unless $C=0$.
For $w\in H^1$, choose $A_if=w$ with $f\perp v_i$. We obtain
\begin{align*}
 \|w\|_2^2&=|\langle A_i^*w,f\rangle|
       \leq C\|A_i^*w\|_2\|w\|_2,\\
 \|w'\|_2&\leq\|A_i^*w\|_2+\|m_i\|_\infty\|w\|_2
       \leq C\|A_i^*w\|_2 .
\end{align*}
The two estimates prove the claim, since $h\perp\phi_i$ imposes
orthogonality to $v_i$ on the component where $N$ acts by $\pm A_i$.

We return to the weighted estimate. For $0<a<\min(\eta,1/2,\lambda_*/2)$, let's define $w:=\rho^a$.
For any smooth $Z$ compactly supported in $r>R$, we use the
orthogonal decomposition on each vertical line as in
\cite[(4.6)--(4.7)]{IndexThree}
\begin{align*}
    b(y)=\int_\R\phi_i(t)^* Z(y,t)\,dt,\quad
     Z=b(y)\phi_i+h,\qquad \int_\R\phi_i^*h\,dt=0 .
\end{align*}
Since $S_2\phi_i=-\mathrm i s_i S_1\phi_i$, we obtain
\begin{align*}
    B_i^0(b\phi_i)&=(\partial_{y_1}-\mathrm i s_i\partial_{y_2})b\, S_1\phi_i,\\
     \int_\R (S_1\phi_i)^*B_i^0h\,dt
     &=\sum_{j=1}^2\partial_{y_j}\int_\R(S_jS_1\phi_i)^*h\,dt
       +\int_\R(N^*S_1\phi_i)^*h\,dt=0 .
\end{align*}
The last equality follows from $S_jS_1\phi_i\in\mathbb C\phi_i$ for $j=1,2$ and the equation for the
adjoint. Since $w$ is independent of $t$, the two terms are still
orthogonal after multiplication by $w$. Hence
\begin{align*}
    \|wB_i^0Z\|_2^2
     =\|w(\partial_{y_1}-\mathrm i s_i\partial_{y_2})b\|_{L^2_y}^2
      +\|wB_i^0h\|_{L^2_{y,t}}^2 .
\end{align*}

We estimate the two terms separately. Since $D_yS_3=-S_3D_y$ and $D_y$ commutes with $m_i$,
we have $(B_i^0)^*B_i^0=-\Delta_y+N^*N$. Applying the above claim to $wh\perp\phi_i$, we obtain
\begin{align*}
    c\|wh\|_{H^1}^2&\leq\|\nabla_y(wh)\|_2^2+\|N(wh)\|_2^2
     =\|B_i^0(wh)\|_2^2,\\
     \|B_i^0(wh)\|_2&\leq\|wB_i^0h\|_2+\|\,|\nabla w|h\|_2
     \leq\|wB_i^0h\|_2+\frac aR\|wh\|_2 .
\end{align*}
For sufficiently large $R$, we can absorb the last term into the left-hand side.

For $s=\log r$ and $b_*(s,\theta):=r^a b(r\cos\theta,r\sin\theta)$,
we have $dy=r^2ds\,d\theta$ and
\begin{align*}
    r^{a+1}(\partial_{y_1}\pm\mathrm i\partial_{y_2})b
     =e^{\pm\mathrm i\theta}(\partial_s-a\pm\mathrm i\partial_\theta)b_* .
\end{align*}
We apply the cylinder estimate in \cite[proof of Proposition~4.3]{IndexThree}
with the noninteger weight $\mu=-a$. Since $b_*$ vanishes near $r=R$,
we may extend it by zero to the whole cylinder. We obtain
\begin{align*}
    \|r^{a-1}b\|_2+\|r^a\nabla_y b\|_2
     &\leq C\|b_*\|_{H^1(\R\times\mathbb S^1)}
      \leq C_a\|(\partial_s-a\pm\mathrm i\partial_\theta)b_*\|_2\\
     &=C_a\|r^a(\partial_{y_1}\pm\mathrm i\partial_{y_2})b\|_2 .
\end{align*}
Combining the two estimates and using $w\asymp r^a$ for $r>R$, we conclude that
\begin{align*}
    E_i(Z):=\|wb/r\|_2+\|w\nabla_y b\|_2+\|wh\|_{H^1}
     \leq C_a\|wB_i^0Z\|_2 .
\end{align*}

It remains to compare $B_i^0$ with $B$. Let's define $S'\cdot p:=S_1p_1+S_2p_2$.
If we differentiate with respect to $y_j$ with $z$ fixed, then the
derivative in the new coordinates is $\partial_{y_j}-(\partial_{y_j}h_i)\partial_t$.
The Jacobian is one, and in these coordinates we have
\begin{align*}
    B=D_y+(S_3-S'\cdot Dh_i)\partial_t+q'(u).
\end{align*}
As in \cite[(4.2)--(4.3)]{IndexThree}, we cancel the leading term
in $S'\cdot Dh_i$ by a change of basis. Here it suffices to use
\begin{align*}
    T_i=\mathrm{Id}+\frac12 S_3(S'\cdot p_i),\qquad
     |T_i-\mathrm{Id}|\leq C/r,\qquad |\nabla T_i|\leq C/r^2 .
\end{align*}
Since $S_3(S'\cdot p_i)S_3=-S'\cdot p_i$, we have $[S_3,T_i]=S'\cdot p_i$ and
\begin{align*}
    (S_3-S'\cdot Dh_i)T_i-T_i S_3
     = S'\cdot(p_i-Dh_i)-(S'\cdot Dh_i)(T_i-\mathrm{Id})
     =O(r^{-1-\eta}).
\end{align*}
If $Z$ is supported on the enlarged strip, then by the product rule we have
\begin{align*}
    B(T_iZ)-T_iB_i^0Z
     &=\sum_{j=1}^2[S_j,T_i]\partial_{y_j}Z
       +\big((S_3-S'\cdot Dh_i)T_i-T_iS_3\big)\partial_t Z\\
     &\quad +(D_yT_i)Z+(q'(u)-m_i)T_iZ .
\end{align*}
Here $D_y$ acts on each column of $T_i$.
Substituting $Z=b\phi_i+h$ and using $\|\phi_i\|_{H^1_t}\leq C$, we obtain on $r>R$
\begin{align*}
    \|wr^{-1}\nabla_y Z\|_2
     &\leq CR^{-1}\big(\|w\nabla_y b\|_2+\|wh\|_{H^1}\big),\\
     \|wr^{-1-\eta}Z\|_2+\|wr^{-1-\eta}\partial_t Z\|_2
     &\leq CR^{-\eta}\big(\|wb/r\|_2+\|wh\|_{H^1}\big).
\end{align*}
Since $T_i^{-1}$ is uniformly bounded for large $r$, by the estimate for the flat
equation we have
\begin{align*}
    E_i(Z)\leq C_a\|wB_i^0Z\|_2
     \leq C_a'\|wB(T_iZ)\|_2+C_{a,L}R^{-\eta}E_i(Z).
\end{align*}
We choose $R$ sufficiently large, depending on $L$, so that the coefficient
of the last term is at most $1/2$. Hence $E_i(Z)\leq C_a''\|wB(T_iZ)\|_2$ with a constant independent of $L$.

For the two exterior regions, it suffices to consider a test function $H$
supported where $|q'(u)-q'(p)|\leq\lambda_p/4$. Since $|\nabla\log w|=ar/(1+r^2)\leq a/2\leq\lambda_p/4$ and $D^*=-D$, we have
\begin{align*}
    \big(\|\nabla(wH)\|_2^2+\lambda_p^2\|wH\|_2^2\big)^{1/2}
     &=\|(D+q'(p))(wH)\|_2\\
     &\leq\|wBH\|_2+\frac12\lambda_p\|wH\|_2.
\end{align*}
It follows that $\|wH\|_{H^1}\leq C\|wBH\|_2$.

To prove the weighted estimate, we use a partition
$\sum_i\zeta_i^2+\zeta_-^2+\zeta_+^2=1$ subordinate to the strips and the two exterior regions, as in \cite[(4.8)--(4.12)]{IndexThree}.
We choose $R$ so large that the bands
$\mathcal A_j:=\{|z-M_j|\leq L\}$, $0\leq j\leq k$, are disjoint
for $r>R$. On $\mathcal A_j$, the adjacent cutoffs are defined by
\begin{align*}
    \cos\omega((z-M_j)/L),\qquad \sin\omega((z-M_j)/L),
\end{align*}
where $\omega$ is smooth, zero on $(-\infty,-1/2]$ and $\pi/2$ on
$[1/2,\infty)$. With this choice the supports lie inside the enlarged
strips and the corresponding exterior regions. Since $|DM_j|\leq C/r$, we have $|\nabla\zeta|\leq C/L$
on $\mathcal A:=\bigcup_j\mathcal A_j$, and $\nabla\zeta=0$ elsewhere.
We choose a ball so large that outside this ball the estimate
for the corresponding well holds if $r\leq 2R$, and
$|z|>L+\max_j|M_j(y)|$ if $R<r\leq2R$. On the exterior of this
ball the partition extends smoothly to $r\leq R$ by taking
$\zeta_+=1$ for $z>0$ and $\zeta_-=1$ for $z<0$, with all other
cutoffs zero.
For a test function $\psi$ supported outside this ball, let's define
\begin{align*}
    Z_i=T_i^{-1}\zeta_i\psi,\qquad H_\pm=\zeta_\pm\psi,\qquad
     E=\sum_i E_i(Z_i)+\sum_\pm\|wH_\pm\|_{H^1}.
\end{align*}
The support of each strip piece lies in $r>R$. Since $Z_i=b_i\phi_i+h^{(i)}$, we have
\begin{align*}
    \|\rho^{a-1}\zeta_i\psi\|_2
     \leq C\big(\|wb_i/r\|_2+\|wh^{(i)}\|_2\big)\leq CE_i(Z_i).
\end{align*}
For each cutoff we have $B(\zeta\psi)=\zeta B\psi+(S\cdot\nabla\zeta)\psi$. Hence, summing the preceding estimates,
we obtain
\begin{align*}
    \|\rho^{a-1}\psi\|_2\leq CE,\qquad
     E\leq C_a\sum_\zeta\|wB(\zeta\psi)\|_2
     \leq C_a'\big(\|wB\psi\|_2+L^{-1}\|w\psi\|_{L^2(\mathcal A)}\big).
\end{align*}
We only need to estimate the integral over the bands.
On $\mathcal A_j$ for $1\leq j<k$, the decay of the one-dimensional solutions implies
\begin{align*}
    |\phi_j(z-h_j)|+|\phi_{j+1}(z-h_{j+1})|
     \leq C e^{-\lambda_j(d_j/2-L)}\leq C_L r^{-1-\eta}.
\end{align*}
On the two outer bands, the same estimate holds with the factor $e^{-\lambda_*(A\log r-L)}$.
Since each band has length $2L$ in the $z$ direction, we obtain by integration
\begin{align*}
    \|w\zeta_i\psi\|_{L^2(\mathcal A)}
     &\leq C\|wh^{(i)}\|_2+C_L\|wr^{-1-\eta}b_i\|_2,\\
     \|w\psi\|_{L^2(\mathcal A)}
     &\leq CE+C_L R^{-\eta}\sum_i\|wb_i/r\|_2
     \leq (C+C_LR^{-\eta})E .
\end{align*}
We choose $L$ such that $C_a'C/L\leq1/4$. For this choice of $L$, there exists $R$
sufficiently large such that $C_a'C_LR^{-\eta}/L\leq1/4$. Combining these inequalities, we have $E\leq2C_a'\|wB\psi\|_2$.

For an arbitrary test function $\psi$, we choose a smooth cutoff $\xi$ which is
zero near the excluded ball and one outside a larger compact set $K$.
Applying the preceding estimate to $\xi\psi$, we conclude that
\begin{align*}
    \|\rho^{a-1}\psi\|_2
     \leq C\|wB(\xi\psi)\|_2+\|\psi\|_{L^2(K)}
     \leq C'\big(\|wB\psi\|_2+\|\psi\|_{L^2(K)}\big).
\end{align*}

We claim that the range of $B$ is closed. Let $\mathcal D$ be the completion of the smooth compactly supported
functions in the norm below. The norm and the target space are defined by
\begin{align*}
    \|\psi\|_{\mathcal D}^2=\|\rho^{a-1}\psi\|_2^2+\|wB\psi\|_2^2,
     \qquad \mathcal Y=L^2(w^2\,dx).
\end{align*}
If a sequence $(\psi_l)$ is Cauchy in $\mathcal D$, then $\psi_l$ and $B\psi_l$ converge in $L^2_{\rm loc}$.
By testing against smooth compactly supported functions, we know that
the second limit is $B\psi$ in the sense of distributions.
For a smooth compactly supported cutoff $\xi$ equal to one near $K$,
by the product rule and density, we have
\begin{align*}
    \|\nabla(\xi\psi)\|_2=\|D(\xi\psi)\|_2
     \leq \|\xi B\psi\|_2+\|(|\nabla\xi|+|\xi q'(u)|)\psi\|_2
     \leq C_\xi\|\psi\|_{\mathcal D}.
\end{align*}
By Rellich's theorem, the restriction $\mathcal D\to L^2(K)$ is compact.
By density, the weighted estimate yields
\begin{align*}
    \|\psi\|_{\mathcal D}\leq C\big(\|B\psi\|_{\mathcal Y}
     +\|\psi\|_{L^2(K)}\big)\qquad\textnormal{for all }\psi\in\mathcal D .
\end{align*}
By Peetre's lemma, as in \cite[proof of Proposition~4.3, (4.13)]{IndexThree},
$B\mathcal D$ is closed in $\mathcal Y$ and
$\mathcal K:=\ker(B|_{\mathcal D})$ is finite dimensional.

Let $\Pi$ denote the orthogonal projection of $\mathcal Y$ onto
$(B\mathcal D)^{\perp_{\mathcal Y}}$. For any $G$ in its image, let's define
$\Phi:=w^2G$. Since $w=\rho^a$ and $a<1/2$, we have
\begin{align*}
    \|\rho^{a-1}\Phi\|_2&\leq\|\rho^{-a}\Phi\|_2=\|G\|_{\mathcal Y},\\
    \int_{\R^3}\Phi^*B\psi&=\int_{\R^3}w^2G^*B\psi=0
    \qquad\textnormal{for all }\psi\in C_c^\infty(\R^3;\mathbb C^2).
\end{align*}
Hence $(-D+q'(u))\Phi=0$ in the sense of distributions.
The antilinear isometry $\mathcal C\Phi:=\mathrm iS_2\overline\Phi$
satisfies
\begin{align*}
   S_j(\mathrm i S_2)=-(\mathrm i S_2)\overline{S_j}
     \quad\Longrightarrow\quad
   B\mathcal C\Phi=\mathcal C(-D+q'(u))\Phi=0 .
\end{align*}
Hence the map $G\mapsto\mathcal C(w^2G)$ takes the orthogonal
complement of the range into the solutions of $B\psi=0$.

We now construct an approximate solution with a constant leading
coefficient on each end. Let $\xi_0(r)$ be a smooth cutoff supported
in $\{r>R_1\}$ for $R_1$ larger than the radius of the excluded
ball and equal to one for $r>2R_1$.
For each $i$, the approximate solution is defined by
\begin{align*}
    Y_i=\xi_0(r)\zeta_i T_i\phi_i(z-h_i).
\end{align*}
Here we have chosen the coefficient $b(y)$ of the one-dimensional solution
to be one. In particular, $B_i^0\phi_i=0$ and $\nabla_y\phi_i=0$ for fixed $t$. For large $r$, by the
estimates on the strips and the bands, we have
\begin{align*}
    BY_i&=\zeta_i B(T_i\phi_i)+(S\cdot\nabla\zeta_i)T_i\phi_i,\\
     \|BY_i\|_{L^2_z}
     &\leq C_L r^{-1-\eta}\|\phi_i\|_{H^1_t}
        +\frac CL\|\phi_i(z-h_i)\|_{L^2_z(\mathcal A_{i-1}\cup\mathcal A_i)}
     \leq C_L' r^{-1-\eta}.
\end{align*}
Since $a<\eta$, we have
\begin{align*}
    \int_{r>2R_1}w^2|BY_i|^2\,dx
    \leq C_L\int_{2R_1}^\infty r^{2a-1-2\eta}\,dr
    =\frac{C_L(2R_1)^{2a-2\eta}}{2(\eta-a)}.
\end{align*}
The support of $Y_i$ for $r\leq2R_1$ is bounded. Hence $BY_i\in\mathcal Y$.
For $Y(b):=\sum_i b_iY_i$, we estimate its norm on the intervals
$J_i(y):=\{z:|z-h_i(y)|<1\}$. Since the distances from $h_i$ to
$M_{i-1}$ and $M_i$ tend to infinity and $L$ is fixed, for large $r$
these intervals are disjoint and lie outside the bands. On $J_i$ we
have $\xi_0=\zeta_i=1$ and $Y(b)=b_i T_i\phi_i(z-h_i)$.
By the anticommutation relations,
$T_i^*T_i=(1+|p_i|^2/4)\mathrm{Id}$. Hence
\begin{align*}
    \|Y(b)\|_{L^2_z}^2
     &\geq\sum_i |b_i|^2\int_{-1}^1|T_i\phi_i(t)|^2\,dt
       \geq |b|^2\min_i\int_{-1}^1|\phi_i(t)|^2\,dt,\\
    \|Y(b)\|_{L^2_z}^2
     &\leq |b|^2\sum_i\|Y_i\|_{L^2_z}^2\leq C|b|^2.
\end{align*}
Each $\phi_i$ is nonzero on $(-1,1)$. Since $\rho$ is comparable to
$r$ for large $r$, we obtain
\begin{align*}
    \|\rho^{a-1}Y(b)\|_2^2
     \geq c|b|^2\int_R^\infty r^{2a-1}\,dr=\infty\qquad\textnormal{if }b\neq0.
\end{align*}

For $b\in\mathbb C^k$, let's define $\mathcal T b:=\Pi B Y(b)$.
If $b\in\ker\mathcal T$, then $BY(b)\in B\mathcal D$ since the
range is closed. Hence there exists a unique $H_b\in\mathcal K^\perp$
in $\mathcal D$ satisfying $BH_b=-BY(b)$. The map $b\mapsto H_b$
is linear. It follows that the space of solutions of $B\psi=0$
contains the two complex subspaces
\begin{align*}
    \mathcal V_1&=\{Y(b)+H_b:b\in\ker\mathcal T\},\\
    \mathcal V_2&=\{\mathcal C(w^2G):G\in\operatorname{im}\mathcal T\}.
\end{align*}
For every $\psi\in\mathcal V_2$ we have $\rho^{a-1}\psi\in L^2$.
If $Y(b)+H_b\in\mathcal V_2$, then $\rho^{a-1}Y(b)\in L^2$,
so $b=0$ and $H_b=0$. Since $\mathcal C$ is antilinear and injective,
we conclude that
\begin{align*}
    \dim_{\mathbb C}(\mathcal V_1\oplus\mathcal V_2)
    =\dim_{\mathbb C}\ker\mathcal T+\operatorname{rank}\mathcal T=k .
\end{align*}

By elliptic regularity, all these solutions are smooth.
For $\psi=Y(b)+H$ with $\rho^{a-1}H\in L^2$ and $s\geq2$, we have
\begin{align*}
    \int_{B_s^3}|\psi|^2
    &\leq 2\int_{|y|<s}\|Y(b)\|_{L^2_z}^2\,dy
      +2(1+s^2)^{1-a}\|\rho^{a-1}H\|_2^2
     \leq C_\psi s^2.
\end{align*}
Applying the logarithmic cutoff estimate in the proof of
\textbf{Lemma~\ref{lem:2-1}}, we obtain
\[
    \int|\nabla\chi_R|^2|\psi|^2
    \leq \frac{C_\psi}{\log R}\longrightarrow0
    \qquad\textnormal{for all }\psi\in\mathcal V_1\oplus\mathcal V_2 .\qedhere
\]
\end{proof}

The following identity compares two quadratic forms and holds for
either sign of $q''$.

\begin{lemma}\label{lem:2-6}
Let $u$ be a nonplanar solution of \eqref{eqn:1-1} in $\R^3$.
In this lemma we write $q=q(u)$, $P=\nabla u$ and $t=|P|$. Let's define
\begin{align*}
    A=S\cdot P,\quad M_-=q\,\mathrm{Id}-A,\quad T=t\,\mathrm{Id}-A,
     \quad B=D+q'(u),\quad K=|D^2u|^2-|\nabla t|^2 .
\end{align*}
The matrix $X$ is defined by $X:=A/t$ on $\{t>0\}$ and $X=0$ on $\{t=0\}$.
Then $q>t$ everywhere, and for any $F\in C_c^\infty(\R^3;\mathbb C^2)$ we have
\begin{align}
 \|B(M_-F)\|_2^2-Q(TF)
 ={}&\int_{\R^3}\sum_{i=1}^3(\partial_iF)^*
 (q-t)\big[(q+t)\mathrm{Id}-2A\big]\partial_iF \nonumber\\
 &+\int_{\R^3} K F^*(\mathrm{Id}-X)F .\label{eqn:2-7}
\end{align}
Both integrands are nonnegative. In particular, the first integrand is
bounded below by $(q-t)^2|\nabla F|^2$.
\end{lemma}
\begin{proof}
Since $u$ is nonplanar, it is nonconstant. By \cite[Lemma~A.2]{Energy},
we have $|u|<1$. By Modica's gradient estimate \cite{Modica} and its
equality case \cite{CGS}, we have $|\nabla u|<q(u)$ everywhere.

In the definition of $K$, $D^2u$ denotes the Hessian of the scalar
function $u$. On two-component functions, $D^2=\Delta\,\mathrm{Id}$.
We consider the operator $H=-\Delta+V$, where $V=V^*$.
For a smooth Hermitian matrix $G$, we write $G_i=\partial_iG$ and apply $H$ to each
column of $G$. By direct computation, we have
\begin{align*}
    H(GF)=(HG)F-G\Delta F-2\sum_iG_i\partial_iF .
\end{align*}
We take the inner product with $GF$ and integrate the second term by
parts. Since $\partial_i(G^2)=G_iG+GG_i$, we have
\begin{align*}
    -\int F^*G^2\Delta F
     =\int\sum_i\big(|G\partial_iF|^2+F^*(G_iG+GG_i)\partial_iF\big).
\end{align*}
Since the last term in the product rule subtracts $2GG_i$ from $G_iG+GG_i$, taking
real parts yields
\begin{align*}
    \int (GF)^*H(GF)
     =\int\sum_i|G\partial_iF|^2
     +\operatorname{Re}\int F^*\Big(G(HG)F+\sum_i[G_i,G]\partial_iF\Big).
\end{align*}

Let's define $L:=-\Delta+W''(u)$. By the identities $W'=qq'$ and $D^2=\Delta$,
we have
\begin{align*}
    A^2&=t^2\mathrm{Id},\qquad
     DA=\sum_{i,j} S_iS_j\partial_{ij}u=\Delta u\,\mathrm{Id}=qq'\mathrm{Id},\\
     LA&=S\cdot\nabla(-\Delta u+W'(u))=0,\\
     BM_-&=q'A-DA+q'(q\,\mathrm{Id}-A)=0 .
\end{align*}
The product rule also yields $D(q'F)=q''AF+q'DF$, so
\begin{align*}
    B^*BF=(-D+q')(D+q')F=-\Delta F+(q')^2F-q''AF .
\end{align*}
In particular, $B^*B$ has a Hermitian potential and $B^*BM_-=0$.

Since $t$ need not be smooth at a critical point, let's define $t_\delta:=(t^2+\delta^2)^{1/2}$,
$T_\delta:=t_\delta\mathrm{Id}-A$ and $K_\delta:=|D^2u|^2-|\nabla t_\delta|^2$ for $\delta>0$. By differentiating the square of $t_\delta$, we have
\begin{align*}
    t_\delta\Delta t_\delta+|\nabla t_\delta|^2
     &=\frac12\Delta|\nabla u|^2
     =|D^2u|^2+\nabla u\cdot\nabla\Delta u
     =|D^2u|^2+W''t^2,\\
     t_\delta Lt_\delta
     &=-K_\delta+W''(t_\delta^2-t^2)=W''\delta^2-K_\delta .
\end{align*}
Since $LA=0$, the identity for the regularized multiplier becomes
\begin{align*}
    T_\delta(LT_\delta)=(W''\delta^2-K_\delta)(\mathrm{Id}-A/t_\delta).
\end{align*}
We apply the above product rule to $(B^*B,M_-)$ and $(L\mathrm{Id},T_\delta)$.
We claim that the terms involving one derivative of $F$ are the same.
In fact, for any scalar function $s$, we have
\begin{align*}
    [\partial_i(s\,\mathrm{Id}-A),s\,\mathrm{Id}-A]=[\partial_i A,A].
\end{align*}
Subtracting the two equalities, we obtain
\begin{align*}
    \|B(M_-F)\|_2^2-Q(T_\delta F)
     ={}&\int\sum_i(\partial_iF)^*(M_-^2-T_\delta^2)\partial_iF\\
     &+\int (K_\delta-W''\delta^2)F^*(\mathrm{Id}-A/t_\delta)F .
\end{align*}
Since $t$ is locally Lipschitz, $\nabla t=0$ a.e. on $\{t=0\}$.
On $\{t>0\}$ we have $\nabla t=D^2u\,\nabla u/t$, so
\begin{align*}
    \nabla t_\delta=(t/t_\delta)\nabla t\longrightarrow\nabla t\quad\textnormal{a.e.},\qquad
     |\nabla t_\delta|\leq|D^2u|,\qquad \|A/t_\delta\|=t/t_\delta\leq1 .
\end{align*}
It follows that $T_\delta F\longrightarrow TF$ in $H^1$, $A/t_\delta\longrightarrow X$ everywhere and $K_\delta\longrightarrow K\geq0$ almost everywhere.
We may therefore pass to the limit by dominated convergence on the
support of $F$. To estimate the term containing the gradient, we have
\begin{align*}
    M_-^2-T^2
     &=(q^2-t^2)\mathrm{Id}-2(q-t)A\\
     &=(q-t)^2\mathrm{Id}+2(q-t)(t\,\mathrm{Id}-A).
\end{align*}
The eigenvalues of $A$ are $\pm t$, so $t\,\mathrm{Id}-A\geq0$ and
$\mathrm{Id}-X\geq0$. By the last equality we obtain \eqref{eqn:2-7} and both lower bounds.
\end{proof}

We can now prove the index estimate.

\begin{proposition}\label{prop:2-6}
Let $u$ be a nonplanar solution of \eqref{eqn:1-1} in $\R^3$
with finite Morse index $I$ and $k$ ends. Then $k\leq2I$.
\end{proposition}
\begin{proof}
By \cite[Corollary~1.1]{Energy}, $I>0$. As in the proof of
\textbf{Lemma~\ref{lem:2-1}}, we choose a real subspace
$E=\operatorname{span}\{\eta_1,\ldots,\eta_I\}\subset C_c^\infty(\R^3)$
on which $Q_u$ is negative definite. For a complex-valued function
$v\in H^1_{\rm loc}(\R^3)$, let's define
\begin{align*}
    Q_u(v,\eta_l):=\int_{\R^3}(\nabla v\cdot\nabla\eta_l+W''(u)v\eta_l).
\end{align*}
If $v$ has compact support and $Q_u(v,\eta_l)=0$ for all $l$, then
both $\operatorname{Re}v$ and $\operatorname{Im}v$ belong to
$E^{\perp_{Q_u}}$. In particular,
$Q_u(\operatorname{Re}v)+Q_u(\operatorname{Im}v)\geq0$.

Suppose, by contradiction, that $k>2I$. Let $\psi_1,\ldots,\psi_k$
and $\chi_R$ be as in \textbf{Lemma~\ref{lem:2-5}}. With the notation
of \textbf{Lemma~\ref{lem:2-6}}, for each $a\in\mathbb C^k$ we have
\begin{align*}
    \psi=\sum_{j=1}^ka_j\psi_j,\qquad
    F=M_-^{-1}\psi=\frac{q\,\mathrm{Id}+A}{q^2-t^2}\psi,\qquad
    Y=TF .
\end{align*}
Since $q>t$ and $A^2=t^2\mathrm{Id}$, $F$ is smooth. On any ball
$B$ we have
\begin{align*}
    |t(x)-t(y)|\leq|\nabla u(x)-\nabla u(y)|
       \leq\|D^2u\|_{L^\infty(B)}|x-y|\qquad (x,y\in B).
\end{align*}
Hence $Y=(t\,\mathrm{Id}-A)F$ is locally Lipschitz even at the critical
points of $u$, so $Y\in H^1_{\rm loc}$. Since $k>2I$, we can choose $a\in\mathbb C^k$
with $|a|=1$ satisfying the $2I$ homogeneous linear equations
\begin{align*}
    Q_u(Y_j,\eta_l)=0
    \qquad\textnormal{for all }j=1,2\textnormal{ and }1\leq l\leq I .
\end{align*}
We fix this choice of $a$. For every sufficiently large $R$,
$\chi_R=1$ on a neighborhood of $\bigcup_l\operatorname{supp}\eta_l$,
so $Q_u(\chi_RY_j,\eta_l)=0$ and $Q(\chi_RY)\geq0$.
By $B\psi=0$, we have
\begin{align*}
   B(M_-\chi_RF)=B(\chi_R\psi)=(S\cdot\nabla\chi_R)\psi .
\end{align*}
Applying \eqref{eqn:2-7} to $\chi_RF$ and using the two lower
bounds in \textbf{Lemma~\ref{lem:2-6}}, we obtain
\begin{align*}
   \int_{B_R}\big((q-t)^2|\nabla F|^2+ KF^*(\mathrm{Id}-X)F\big)
    &\leq \|B(\chi_R\psi)\|_2^2-Q(\chi_RY)\\
    &\leq \sum_{j=1}^k\int_{\R^3}|\nabla\chi_R|^2|\psi_j|^2
    \longrightarrow0 .
\end{align*}
Since the integrand on the left is independent of $R$ and nonnegative,
it vanishes almost everywhere. Hence $F$ is a constant vector $v$,
and $v\neq0$ by the linear independence of the $\psi_j$.

On $\{t>0\}$, the function $Kv^*(\mathrm{Id}-X)v$ is continuous.
Since it vanishes almost everywhere, it vanishes at every point
of this open set. Let's define $\nu:=\nabla u/t$ there. Since
$\nu\cdot\partial_i\nu=0$ and $X^2=\mathrm{Id}$ there, we have
\begin{align*}
    K&=\sum_i|(\partial_i t)\nu+t\partial_i\nu|^2-|\nabla t|^2
      =t^2|\nabla\nu|^2,\\
    0&=Kv^*(\mathrm{Id}-X)v=\frac12 K|v-Xv|^2.
\end{align*}
If $K>0$ at a regular point, then $Xv=v$ in a neighborhood of
that point. Differentiating, we obtain
\begin{align*}
    0=\sum_i|(\partial_i X)v|^2
     =\sum_i|(S\cdot\partial_i\nu)v|^2
     =|\nabla\nu|^2|v|^2>0,
\end{align*}
a contradiction. Hence $\nabla\nu=0$ on $\{t>0\}$. Since $u$ is
nonconstant, there is a ball on which $t>0$ and $\nu=e$ for a
fixed unit vector $e$. For each $\tau\perp e$ we have
\begin{align*}
 (-\Delta+W''(u))\partial_\tau u=0\quad\textnormal{in }\R^3,\qquad
 \partial_\tau u=t\,\tau\cdot e=0\quad\textnormal{on this ball}.
\end{align*}
By unique continuation \cite{Aronszajn}, $\partial_\tau u\equiv0$.
Hence $u(x)=u((x\cdot e)e)$, contrary to nonplanarity.
\end{proof}

\section{Multiplicity in dimensions four through ten}\label{sec:3}

In this section, we prove that if $4\leq N\leq10$, then every blowdown
of a nonconstant solution of finite Morse index has multiplicity one.
When $\lambda_+=\lambda_-$, this assertion is
\cite[Theorem~1.3]{LiuSheet}. We explain how to use the local
estimates of \cite[Section~5.1]{LiuSheet} when the two decay rates
are different. For a hyperplane, we apply the scalar stability
inequality to the heights in \textbf{Lemma~\ref{lem:2-3}}. For a
nonflat cone, we compare the two outermost graphs on its regular part.

We need the following local estimates in both cases. We include
dimension three because we also use these estimates to study the ends.

\begin{lemma}\label{lem:3-1}
Let $3\leq N\leq10$ and let $W$ satisfy the assumptions on the
potential in \eqref{eqn:1-1}. Let $v_j$ be a stable solution of the
equation $\varepsilon_j^2\Delta v_j=W'(v_j)$ in an open set, where
$\varepsilon_j\longrightarrow0$ and $|v_j|\leq1$. Assume that the rescaled
energies are locally bounded.
Suppose that the corresponding varifolds converge there to $Q|\Gamma|$,
where $\Gamma$ is a smooth embedded minimal hypersurface and $Q$ is a
positive integer. Then on each compact interior graph patch the zero set
consists of $Q$ ordered graphs that converge in $C^2$ to $\Gamma$, and
\begin{align*}
    |H_{\{v_j=0\}}|\leq C\varepsilon_j,\qquad
     \max_i e^{-\lambda_{p_i}D_{i,j}}\leq C\varepsilon_j^2.
\end{align*}
Here $D_{i,j}$ is the distance from either zero graph to the adjacent
one across the well $p_i$, measured in units of $\varepsilon_j$.
If $Q=1$, we omit the second inequality. Moreover, on each smaller
patch and in the strip $|v_j|\leq 1-b$, for any fixed $0<b<1$, we have
\begin{equation}\label{eqn:3-1}
 \varepsilon_j|\nabla v_j|\geq c_b,\qquad
 |A_{\{v_j=v_j(X)\}}|+|\nabla^T\log|\nabla v_j||\leq C_b .
\end{equation}
On each smaller graph cylinder let $b_i$ be the signed distance to
the $i$th zero graph in microscopic coordinates, positive above it.
Let $\omega_i$ be the sign of the upward derivative on that graph.
For $S_0$ defined below by the normal profiles centered at the zeros,
and every fixed $0<\theta<1$, we have on microscopic unit balls
\begin{equation}\label{eqn:3-2}
 S_0=\sum_{i=1}^Q\bar G_i(b_i)-\omega_1(1+(-1)^Q)/2,\qquad
 \|v-S_0\|_{C^{2,\theta}}\leq C\varepsilon_j^2 .
\end{equation}
Here $v$ denotes $v_j$ in microscopic coordinates and $\bar G_i$
agrees with $g(\omega_i\,\cdot\,)$ up to distance
$2+4|\log\varepsilon_j|/\min_p\lambda_p$ and equals the corresponding
well one unit farther out, with the smooth cutoff specified below.
\end{lemma}

\begin{proof}
We use the smooth nonnegative extension of $W$ in
\cite[Lemma~A.2]{Energy}. Since it has no additional critical
points, both $W(s)$ and $W(-s)$ satisfy \cite[(1.1)]{LiuSheet}.
Let $Z_j=\{v_j=0\}$ and $m=N-1$. By \cite[Theorem~1(2)--(3)]{HT},
the transition regions
converge locally to $\Gamma$ and
\begin{align*}
 \varepsilon_j|\nabla v_j|^2\,dX
 \rightharpoonup Q\sigma\HH^m\lfloor\Gamma .
\end{align*}

Since $m\leq9$, we can use the planar sheeting theorem
\cite[Theorem~1.1]{LiuSheet} for either order of the two decay rates.
We record the change of scale. For $w(Y)=v_j(X_0+\rho Y)$, $\tau=\varepsilon_j/\rho$ and
$\psi_\rho(X)=\psi((X-X_0)/\rho)$, we have $\tau^2\Delta w=W'(w)$
and, for every compactly supported $C^1$ test in the rescaled domain,
\begin{align*}
 \int(\tau|\nabla\psi|^2+\tau^{-1}W''(w)\psi^2)
 =\rho^{-m}\int(\varepsilon_j|\nabla\psi_\rho|^2+
       \varepsilon_j^{-1}W''(v_j)\psi_\rho^2)\geq0 .
\end{align*}
For $P_j\longrightarrow P\in\Gamma$, with $X_0=P$ and
$\psi\in C_c(B_1)$, we have
\begin{align*}
 \int\psi\,\tau|\nabla w|^2
 &=\rho^{-m}\int\psi_\rho\,\varepsilon_j|\nabla v_j|^2\,dX\\
 &\xrightarrow{j\to\infty}
 Q\sigma\rho^{-m}\int_\Gamma\psi_\rho\,d\HH^m
 \xrightarrow{\rho\downarrow0}Q\sigma\int_{T_P\Gamma}\psi\,d\HH^m .
\end{align*}
Given any $s_j\longrightarrow0$ with $s_j>0$, we can choose
$\rho_j\downarrow0$ so slowly that the rescaled measures converge
to the last measure and
\begin{align*}
 \frac{\varepsilon_j+|P_j-P|+s_j}{\rho_j}\longrightarrow0.
\end{align*}
Indeed, at $\rho=1/l$ we require the quotient and the errors in the
first limit for the first $l$ tests of a countable dense family to
be less than $1/l$. We include cutoffs exhausting $B_1$ to bound the
measures on compact subsets.

In particular, at any zeros $P_j\to P$, the normal lines converge
to the normal line of $\Gamma$ by \cite[Theorem~1.1 and its proof up
to the graph count]{LiuSheet} on this sequence. By the projection
and counting argument in \cite[proof of Lemma~6.3, before the
normalization of $W$]{LiuSheet}, $Z_j$ consists locally of $Q$
ordered graphs converging in $C^1$ to $\Gamma$. This part of the
argument uses only the planar theorem. If $a_j:=|A_{Z_j}(P_j)|\to\infty$,
we choose $s_j=a_j^{-1}$. For $w_j(Y)=v_j(P+\rho_jY)$ we obtain
\begin{align*}
 |A_{\{w_j=0\}}((P_j-P)/\rho_j)|=\rho_j a_j\longrightarrow\infty,
\end{align*}
contrary to the $C^{2,\theta}$ bound of that theorem. Hence
$|A_{Z_j}|$ is locally bounded.

For points $X_j$ in a fixed compact subset of the domain, let's
define $U_j(Z)=v_j(X_j+\varepsilon_j Z)$. By the scaling formula
with $\rho=\varepsilon_j$, $U_j$ is stable and
$\Delta U_j=W'(U_j)$ on balls of radii tending to infinity.
By interior estimates, a subsequence converges smoothly on compact
subsets to a stable entire solution $U$. If $|v_j(X_j)|\leq1-b$,
then $\operatorname{dist}(X_j,Z_j)\leq C_b\varepsilon_j$.
Otherwise $U$ would have one sign and hence would be a well or
zero by \cite[Lemma~4.5]{LiuSheet}. The former contradicts
$|U(0)|\leq1-b$, and zero is unstable by \cite[Appendix~A.1]{Energy}.

As in \cite[proof of Corollary~1.2]{WW}, we center at a nearest
zero and rotate the limiting normal to $e_N$. By $C^1$ convergence
each graph at scale $\varepsilon_j$ either escapes to infinity or
converges to a plane perpendicular to $e_N$, along a subsequence.
Indeed, for a graph $x_N=H_j(x')$ the rescaled slope is
$DH_j(x'_j+\varepsilon_j Z')=o(1)$ locally. Above the highest
finite plane the limit has a strict sign by Harnack's inequality
and unique continuation. By \cite[Lemma~5.3]{LiuSheet}, applied
also to the reflected potential, $U=g(\pm t)$ there, where $t$
is height above this plane. By unique continuation
\cite{Aronszajn} for the difference, the identity holds everywhere.
Hence two zeros on a vertical line cannot remain a bounded distance
apart in these coordinates, since $g$ has a single simple zero.
The same holds for the distance between the graphs, since a
vertical gap is at most $\sqrt{1+\|DH_j\|_\infty^2}$ times the
distance to the neighboring graph of height $H_j$.

For $n=\nabla v_j/|\nabla v_j|$ and $P_n=\mathrm{Id}-n\otimes n$,
let's define
\begin{align*}
 \mathcal B_j^2
 :=|A_{\{v_j=v_j(X)\}}|^2+|\nabla^T\log|\nabla v_j||^2
 =\frac{|P_nD^2v_j|^2}{|\nabla v_j|^2}.
\end{align*}
For the limiting profile $P_nD^2U=0$. Hence on $|v_j|\leq1-b$
the preceding compactness argument yields
\begin{align*}
 \varepsilon_j|\nabla v_j|\geq\tfrac12\min_{|g|\leq1-b}g'>0,\qquad
 \varepsilon_j\mathcal B_j=o(1).
\end{align*}

We specify the profiles in \eqref{eqn:3-2}.
For the upward normals
$\nu_i$ to the zero graphs, let's define
\begin{align*}
    \omega_i=\operatorname{sgn}(\partial_{\nu_i}v_j),\qquad
    G_i(t)=g(\omega_i t),\qquad k=\min_p\lambda_p,\qquad
    L=2+4|\log\varepsilon_j|/k .
\end{align*}
The signs alternate since the zeros on each vertical line are simple.
Choose a smooth cutoff $\chi_0$ equal to one on $(-\infty,0]$ and zero
on $[1,\infty)$. For $p=\omega_i\operatorname{sgn}t$ and $|t|\geq L$,
let's define
\begin{align*}
    \bar G_i(t)=p+\chi_0(|t|-L)(G_i(t)-p),
\end{align*}
and let $\bar G_i=G_i$ for $|t|<L$. By the expansion in
\textbf{Section~\ref{sec:1}}, $g'=\sqrt{2W(g)}$ and $G_i''=W'(G_i)$,
for every fixed integer $a\geq0$ we have
\begin{align*}
    |\partial_t^a(G_i-p)|\leq C_a e^{-\lambda_p|t|}\quad (|t|\geq1),\qquad
    \|\bar G_i-G_i\|_{C^a(\R)}\leq C_a e^{-kL}\leq C_a\varepsilon_j^4.
\end{align*}

We specify the two estimates needed from Wang and Wei and Liu et al.
Write
\begin{align*}
 Y=(X-X_0)/\rho,\qquad \delta=\varepsilon_j/\rho,\qquad
 Z=Y/\delta,\qquad w(Y)=v_j(X),\qquad v(Z)=w(\delta Z).
\end{align*}
For the moment suppose $\delta\to0$ and, after rotation, on a fixed
ball in $Y$ we have
\begin{align*}
 \delta|\nabla_Y w|^2\,dY&\rightharpoonup
     q_0\sigma\HH^m\lfloor\{Y_N=0\},\qquad 1\leq q_0\leq Q,\\
 |\nabla_Yw|&>0,\qquad \mathcal B_Y=\rho\mathcal B_j\leq C
     \quad\textnormal{on }\{|w|\leq1-b\}.
\end{align*}
The second line is \cite[(1.6)]{WW}. A fixed dilation to the unit
ball changes $\delta$ by a fixed factor and leaves $Z$ unchanged.
By \cite[Theorem~1.1]{LiuSheet}, the zero set consists locally of
$q_0$ ordered graphs. We denote them in $Z$ coordinates by $\Gamma_i$.
We always compute distances on a slightly larger patch than the one
on which the estimate is used.
For each adjacent pair, $D_i$ denotes the distance from a point
of either graph to the other graph. The well in this gap is
$p_i=\omega_i=-\omega_{i+1}$. On smaller interior cylinders the
two estimates are
\begin{align*}
 \mathcal A:=\max_{i<q_0}\sup e^{-\lambda_{p_i}D_i}\leq C\delta^2,
 \qquad \max_i\|H_i\|_{C^\theta}\leq C\delta^2 .
\end{align*}
Here $H_i$ is the mean curvature of $\Gamma_i$, the norms are on
microscopic unit graph disks, and the supremum includes both choices
of the reference graph. For $q_0=1$ we take $\mathcal A=0$.

If $\lambda_+=\lambda_-=k$, we use \cite[Proposition~10.1 and the
estimate between (11.1) and (11.2)]{WW}. Indeed, with
$\widehat W=W/k^2$, $\widehat\delta=\delta/k$ and $\widehat Z=kZ$,
we have
\begin{align*}
 \widehat W''(\pm1)&=1,\qquad
 \widehat\delta^2\Delta_Yw=\widehat W'(w),\\
 \widehat\delta|\nabla\psi|^2+\widehat\delta^{-1}\widehat W''(w)\psi^2
 &=k^{-1}\big(\delta|\nabla\psi|^2+\delta^{-1}W''(w)\psi^2\big),\\
 e^{-\widehat D_i}&=e^{-kD_i},\qquad
 \widehat H_i(kZ)=H_i(Z)/k .
\end{align*}
Since $k$ is fixed, changing back to $Z$ preserves both bounds
up to a constant.

If $\lambda_+\neq\lambda_-$, then $W''(p)/k^2=(\lambda_p/k)^2>1$
at the faster well. In this case we use \cite[Section~5.1, from
the discussion before (5.6) to Remark~5.1]{LiuSheet} for the two
estimates.
They are proved there under the preliminary bound above, before
returning to the original scale. For $q_0=1$ the paragraph preceding
(5.6) treats the equation without interactions. For $q_0\geq2$
their $k_i,d_i,\sigma_0$ agree with $\lambda_{p_i},D_i,\sigma$.
In fact, both profiles facing the gap approach $p_i$, and
\begin{align*}
 1-p_iG_i(t)=1-p_iG_{i+1}(-t)
   =A_{p_i}^{(0)}e^{-\lambda_{p_i}t}+O(e^{-2\lambda_{p_i}t})
       \qquad(t\to+\infty).
\end{align*}
With $a_i=2\lambda_{p_i}^2(A_{p_i}^{(0)})^2 e^{-\lambda_{p_i}D_i}/\sigma$
as in \cite[(4.34), (A.4) and Section~5.1]{LiuSheet}, the terms
from this gap in the two layer equations are $-a_i$ and $a_i$.
The corresponding coefficients in the gap equation and in the
stability inequality agree, since
\begin{align*}
 \lambda_{p_i}\big(a_i-(-a_i)\big)=2\lambda_{p_i}a_i,\qquad
 \tfrac12\lambda_{p_i}a_i\big(\zeta-(-\zeta)\big)^2
    =2\lambda_{p_i}a_i\zeta^2 .
\end{align*}
Here the two signed displacements are $-\zeta,\zeta$ and all others
are zero. Since $N\leq10$, we can choose $(N-3)/4<q<2$, so
$m-2(2q+1)=N-3-4q<0$ as required in that proof.
The enlargements there stay inside the original ball since
$\delta|\log\delta|^2\to0$. The last two estimates before
Remark~5.1 are the bounds for $\mathcal A$ and $H_i$ above.

We derive the profile estimate directly with the centers on the zero
graphs. Here we only need the preceding two bounds, $|A_{\Gamma_i}|\leq
C\delta$ and the microscopic limits proved above. In particular the
following computation also applies to curved limiting patches once
these bounds hold. Let $S$ be the sum in \eqref{eqn:3-2} with the signs
numbered from the lowest of the $q_0$ graphs and cutoff radius $L_\delta=2+4|\log\delta|/k$. We denote
the corresponding profiles by $\bar G_{i,\delta}$ and the upward
signed distances and projections by $b_i$ and $P_i$.

We claim that, on smaller cylinders, in microscopic coordinates,
\begin{align*}
 \|\mathcal R\|_{C^\theta(B_1)}\leq C\delta^2,\qquad
 \mathcal R:=\Delta S-W'(S),\qquad
 \sup_{\bigcup_i\Gamma_i}|S|\leq C\delta^2 .
\end{align*}
We check the distance terms. In coordinates tangent to $\Gamma_i$
at any given point, its height $h$ satisfies $\|h\|_{C^2(B'_2)}\leq
C\delta$ by the curvature bound and $h(0)=|Dh(0)|=0$. With the
appropriate choice of sign,
\begin{align*}
 \left(\mathrm{Id}-\frac{Dh\otimes Dh}{1+|Dh|^2}\right):D^2h
   =\pm\sqrt{1+|Dh|^2}\,H_i .
\end{align*}
Since the coefficients are uniformly elliptic and Lipschitz, by the
interior Schauder estimate $\|h\|_{C^{2,\theta}(B'_1)}\leq C\delta$.
For $|t|\leq L_\delta+3$ the normal coordinates
$(y,t)\mapsto y+t\nu_i(y)$ are one-to-one on smaller patches. Indeed,
in graph coordinates their derivative differs from the identity by at
most $C(\|Dh\|_\infty+\delta(L_\delta+3))<1/2$ on a convex product
after rotation and restriction to a small fixed patch. Hence $P_i$
and $b_i$ are uniformly Lipschitz there. With
$A_i=D_{\Gamma_i}\nu_i$ and $H_i=\operatorname{tr}A_i$, we have
\begin{align*}
 |\nabla b_i|&=1,\qquad
 \Delta b_i=H_i(P_i)-b_i\operatorname{tr}
  \big[A_i^2(\mathrm{Id}+b_i A_i)^{-1}\big](P_i).
\end{align*}
In fact, a principal curvature $\kappa$ becomes $\kappa/(1+t\kappa)$
at distance $t$. Since $\|A_i\|_{C^\theta}\leq C\delta$, on a unit ball
centered at $Z$ in this tube we obtain
\begin{align*}
 \|\Delta b_i\|_{C^\theta}&\leq C\delta^2(1+|b_i(Z)|),\\
 \|\Delta(\bar G_{i,\delta}(b_i))-W'(\bar G_{i,\delta}(b_i))\|_{C^\theta}
 &\leq C\delta^4+C e^{-k|b_i(Z)|}(1+|b_i(Z)|)\delta^2\leq C\delta^2 .
\end{align*}
Here the cutoff contributes $O(\delta^4)$ by the tail estimates,
and no distance derivatives are needed where the profile is constant.

For $Z$ between $\Gamma_i$ and $\Gamma_{i+1}$, let $p=p_i$ and
\begin{align*}
 a=\bar G_{i,\delta}(b_i)-p,\qquad b'=\bar G_{i+1,\delta}(b_{i+1})-p .
\end{align*}
If both tails are present, the triangle inequality yields
\begin{align*}
 |b_i|+|b_{i+1}|&\geq |P_iZ-P_{i+1}Z|
       \geq\operatorname{dist}(P_iZ,\Gamma_{i+1}),\\
 (|a|+|\nabla a|)(|b'|+|\nabla b'|)
 &\leq C e^{-\lambda_p(|b_i|+|b_{i+1}|)}\leq C\mathcal A .
\end{align*}
For $l<i$ the segment $[P_lZ,Z]$ meets $\Gamma_{l+1}$. For $l>i+1$
it meets $\Gamma_{l-1}$. In either case let $\iota$ be $1$ or $-1$,
respectively. The well facing $Z$ from $\Gamma_l$ is $p_l^*=\iota\omega_l$,
the well in this first gap. Hence for each such nonconstant profile
\begin{align*}
 |\bar G_{l,\delta}(b_l)-p_l^*|+|\nabla(\bar G_{l,\delta}(b_l))|
 &\leq Ce^{-\lambda_{p_l^*}|b_l|}
 \leq Ce^{-\lambda_{p_l^*}\operatorname{dist}(P_lZ,\Gamma_{l+\iota})}
 \leq C\mathcal A .
\end{align*}
By alternation, $S=p+a+b'+O_{C^1}(\mathcal A)$. Since $W'(p)=0$,
\begin{align*}
 W'(p+a+b')-W'(p+a)-W'(p+b')
 =ab'\int_0^1\int_0^1 W'''(p+sa+tb')\,ds\,dt .
\end{align*}
The right side and its gradient are $O(\mathcal A)$. Hence the
difference $W'(S)-\sum_l W'(\bar G_{l,\delta}(b_l))$ is
$O(\mathcal A)$ in $C^1$ in the gap. In the two exterior
regions only one adjacent profile occurs, and the same computation
applies with the other difference zero. On $\Gamma_i$, the $i$th
profile vanishes and all other profiles differ from their facing wells
by $O(\mathcal A)$ by the same segment estimate. Their well values add
up to $\omega_1(1+(-1)^{q_0})/2$. This proves the claim.

Let $R=v-S$. Then
\begin{align*}
 (-\Delta+c)R=\mathcal R,\qquad
 c=\int_0^1 W''(S+tR)\,dt,\qquad
 \sup_{\bigcup_i\Gamma_i}|R|\leq C\delta^2.
\end{align*}
The coefficient $c$ is uniformly bounded in $C^\theta$ on unit balls
by the profile bounds and interior estimates for $v$. Suppose
$|R|/\delta^2$ is unbounded on a smaller cylinder. In a slightly
larger cylinder let $d$ be the microscopic distance to its boundary.
At a maximum point $Z_j^*$ of $d^2|R|$, with $d_j=d(Z_j^*)$ and
$m_j=|R(Z_j^*)|$, we have
\begin{align*}
 d_j^2m_j\to\infty,\qquad d_j\leq C/\delta,\qquad
 m_j\leq C,\qquad d_j\to\infty,\qquad \delta^2/m_j\to0 .
\end{align*}
Consequently $|R(Z_j^*+\cdot)|/m_j\leq4$ on $B_{d_j/2}$. By the interior
Schauder estimate, a subsequence of $R(Z_j^*+\cdot)/m_j$ converges in
$C^2_{\rm loc}$ to a bounded function $U$ with $|U(0)|=1$.
If all the graphs escape to infinity after translation, $v$ and
$S$ converge locally to the same well $p$ by the one-sign limit
above and alternation. Otherwise, only one graph stays at bounded
distance, and both functions converge to the same profile $G(t)=g(\pm t)$,
where $t$ is signed height over its limiting plane. Since
$\|\mathcal R\|_{C^\theta}/m_j\to0$, we obtain, respectively,
\begin{align*}
 (-\Delta+\lambda_p^2)U=0,\qquad\textnormal{or}\qquad
 (-\Delta+W''(G))U=0,\quad U(y,0)=0 .
\end{align*}
The trace follows from $|R|\leq C\delta^2$ at the zeros.

In the second case, for $f\in H^1(\R)$ with $f(0)=0$, write
$f=c_0G'+h$ with $h\perp G'$ in $L^2(\R)$. Since
$|c_0|g'(0)=|h(0)|\leq C\|h\|_{H^1}$ and $-G'''+W''(G)G'=0$,
by \cite[Lemma~4.8 with one layer]{LiuSheet} we have
\begin{align*}
 \int_\R (|f'|^2+W''(G)f^2)
  =\int_\R (|h'|^2+W''(G)h^2)
  \geq c_1\|h\|_{H^1}^2\geq c_2\|f\|_2^2.
\end{align*}
For the constant potential $\lambda_p^2$ the last bound is immediate.
Let $\chi_r$ be one on $B_r$, supported in $B_{2r}$, with
$|\nabla\chi_r|\leq C/r$. Applying the bound on each vertical line
to $\chi_r U$ and testing the equation with $\chi_r^2U$, we obtain
\begin{align*}
 I(r):=\int_{B_r}U^2
   \leq C\int_{\R^N}|\nabla\chi_r|^2U^2
   \leq Cr^{-2}I(2r).
\end{align*}
For any integer $s>N/2$, iteration yields
$I(r)\leq C_s r^{-2s}I(2^sr)\leq C_s' r^{N-2s}\to0$, a contradiction.
Hence $\|R\|_\infty\leq C\delta^2$ in the interior. On smaller
microscopic unit balls the Schauder estimate yields
\begin{align*}
 \|v-S\|_{C^{2,\theta}(B_1)}
 \leq C\big(\|R\|_{L^\infty(B_2)}+\|\mathcal R\|_{C^\theta(B_2)}\big)
 \leq C\delta^2 .
\end{align*}

We verify the preliminary bound. On a slightly larger relatively
compact patch $\mathcal U$, let $d(X)=\operatorname{dist}(X,\partial\mathcal U)$.
If \eqref{eqn:3-1} fails on an interior patch, choose $X_j$ so that
\begin{align*}
 M_j=\mathcal B_j(X_j),\qquad
 d(X_j)M_j=\max_{\mathcal U\cap\{|v_j|\leq1-b\}}d\,\mathcal B_j\to\infty .
\end{align*}
Take $X_0=X_j$, $\rho=M_j^{-1}$ and $\delta=\varepsilon_j M_j=o(1)$.
Since $d(X_j+\rho Y)\geq d(X_j)/2$ on $B_1$ for large $j$, we have
\begin{align*}
 \mathcal B_Y(0)=1,\qquad
 \mathcal B_Y\leq2\quad\textnormal{on the strip in }B_1,\qquad
 |A_{\Gamma_i}|=\varepsilon_j|A_{Z_j}|\leq C\varepsilon_j .
\end{align*}

We check the planar convergence on this scale. After rotation and
passage to a subsequence the rescaled graphs have slopes tending to
zero and their heights at the center have limits in $[-\infty,\infty]$.
At least one limit is zero since
$\operatorname{dist}(X_j,Z_j)\leq C_b\varepsilon_j$. Choose a fixed
cylinder $B'_{2s}\times(-2s,2s)\Subset B_1$ meeting only the $q_0$
graphs $Y_N=f_i(Y')$ with zero limiting height. For $\zeta\in C_c(B_s)$
and fixed $T>0$, the strips $|Y_N-f_i|\leq T\delta$ are disjoint
for large $j$. By the microscopic limit at the zeros,
\begin{align*}
 &\int_{|Y_N-f_i|\leq T\delta}\zeta\,\delta|\nabla_Y w|^2\,dY\\
 &\quad=\int_{B'_s}\int_{-T}^T
    \big(\zeta\,\delta^2|\nabla_Y w|^2\big)(Y',f_i(Y')+\delta t)\,dt\,dY'\\
 &\quad\longrightarrow
 \int_{B'_s}\zeta(Y',0)\,dY'\int_{-T}^T(g'(t))^2\,dt .
\end{align*}
For the complement, let $D$ be the distance in $Y$ to the zeros
or the boundary of the larger cylinder, whichever is smaller.
Since $|Df_i|\leq1$, for $Y\in B_s$ we have
\begin{align*}
 D&\geq\min\{s,2^{-1/2}\min_i|Y_N-f_i(Y')|\},\\
 \delta|\nabla_Y w|^2
 &\leq C\delta^{-1}e^{-cD/\delta}
 \leq C\delta^{-1}\left(e^{-c's/\delta}
         +\sum_i e^{-c'|Y_N-f_i(Y')|/\delta}\right).
\end{align*}
Indeed, for $D>2\delta$, by \cite[Lemma~2.2]{Energy} at level zero
on microscopic balls of radius $D/(2\delta)$ we have
$|w-\operatorname{sgn}w(Y)|\leq Ce^{-cD/\delta}$ on $B_\delta(Y)$.
The gradient estimate follows by interior estimates, and for
$D\leq2\delta$ we use $\delta|\nabla_Yw|\leq C$. Hence the omitted
integral is bounded in absolute value by
$C_\zeta(\delta^{-1}e^{-c's/\delta}+e^{-c'T})$. Letting $j\to\infty$
and $T\to\infty$ in this order, we obtain the required planar limit
with coefficient $q_0\sigma$.

We may now use both cited bounds and the estimate for $v-S$ at the
origin. Let $t$ be the signed distance to the nearest graph, oriented
so that the profile is $g(t)$, and let $\nu=\nabla t$. Since
$|t(0)|\leq C_b$, moving from the nearest zero to the origin changes
the other tail bounds by at most the factor
$\exp(C_b\max_p\lambda_p)$. By the same segment estimate as above
and the formula for parallel curvatures, at the origin we have
\begin{align*}
 \nabla v&=g'(t)\nu+O(\delta^2),\qquad
 |D^2t|\leq C\varepsilon_j/(1-C_b C\varepsilon_j),\\
 D^2v&=g''(t)\nu\otimes\nu+g'(t)D^2t+O(\delta^2).
\end{align*}
Since $\min_{[-C_b,C_b]}g'>0$, we have $n=\nu+O(\delta^2)$. Hence
\begin{align*}
 1=\mathcal B_Y(0)
    =\frac{|P_nD^2v(0)|}{\delta|\nabla v(0)|}
    \leq C\frac{\delta^2+\varepsilon_j}{\delta}
    =C(\delta+M_j^{-1})\to0 .
\end{align*}
This contradiction proves \eqref{eqn:3-1}.

It remains to transfer the two geometric estimates to the original
patch. Both $D_i$ and the microscopic mean curvature are measured
in $Z=(X-X_0)/\varepsilon_j$, independently of $\rho$. If either
bound fails, there are points $P_j\in Z_j$ tending to $P\in\Gamma$
such that
\begin{align*}
 B_j=\varepsilon_j^{-2}\left(
    e^{-\lambda_{p_i}D_{i,j}(P_j)}
      +\|H_Z\|_{C^\theta(B_1^Z(P_j)\cap\Gamma_l)}
                         \right)\to\infty .
\end{align*}
Here $\Gamma_l$ contains $P_j$ and we choose an incident gap
maximizing the exponential at $P_j$ when $Q>1$. For $Q=1$ we omit
the exponential. We identify $P_j$ with its image in $Z$
in the norm. In the diagonal choice at the beginning of the proof
take $s_j=B_j^{-1/2}$. Then
\begin{align*}
 \frac{P_j-P}{\rho_j}\to0,\qquad
 \rho_j^2 B_j\to\infty,\qquad
 \mathcal B_Y=\rho_j\mathcal B_j\leq C_b\rho_j .
\end{align*}
The rescalings about $P$ have planar limit of multiplicity $Q$.
All $Q$ graphs occur on the smaller cylinder by
\cite[Theorem~1.1]{LiuSheet}. The graphs converge to the plane in $C^1$, so the adjacent
distances in $Y$ at the marked point are $o(1)$. Their nearest
points and the microscopic unit disk therefore lie in the smaller
cylinder for large $j$.
Applying the planar estimates with $\delta=\varepsilon_j/\rho_j$,
we obtain
\begin{align*}
 \varepsilon_j^2 B_j\leq C(\varepsilon_j/\rho_j)^2,
 \qquad \rho_j^2B_j\leq C ,
\end{align*}
a contradiction. Taking $\rho=1$ in the direct profile calculation
now proves \eqref{eqn:3-2}, including on balls away from the graphs.

Since $H_X=H_Z/\varepsilon_j$, the microscopic estimates on unit
disks yield
\begin{align*}
 \|H_X\|_\infty\leq C\varepsilon_j,\qquad
 |H_X(X)-H_X(X')|
 \leq C\varepsilon_j\min\{1,(|X-X'|/\varepsilon_j)^\theta\}
\end{align*}
on each graph. The coefficients in the graph equation above are
uniformly elliptic and Lipschitz in $X$ by the initial curvature
bound. By the interior Schauder estimate the graphs are uniformly
bounded in $C^{2,\theta}$. Their $C^1$ convergence implies $C^2$
convergence.
\end{proof}

We consider the case when the supports of the blowdowns are hyperplanes.
We show that in dimensions four through ten, stability rules out the
existence of two or more zero graphs.

\begin{proposition}\label{prop:3-1}
Let $4\leq N\leq10$, $m=N-1$, and assume \eqref{eqn:1-1}. Suppose that
$u$ is stable outside a ball and $E_u(B_R(0))\leq C_uR^m$ for $R\geq1$.
If the support of every nonzero blowdown is a hyperplane, then either
$u$ is a constant well or $u(X)=g(e\cdot X-b)$. In particular, we have
$E_u(B_s(Y))\leq\sigma\omega_m s^m$.
\end{proposition}

\begin{proof}
The two constant wells have zero energy. If $u\equiv0$, then
\begin{align*}
 R^{-m}E_u(B_R)=\omega_N W(0)R\longrightarrow\infty ,
\end{align*}
contrary to the assumed energy bound. Hence we may assume that
$u$ is nonconstant.
By \cite[p.~1, after (1.2)]{Energy}, $u$ has finite Morse index.
For every blowdown $V$, by \textbf{Lemma~\ref{lem:1-1}} we have
$\sigma\|V\|(B_1)=\ell>0$. Hence every blowdown is supported on
a hyperplane. By \textbf{Subsection~\ref{subsec:2-2}} we have
$Q=\ell/(\sigma\omega_m)\in\mathbb N$. If $Q=1$, then $u$ is a
planar transition. Suppose, by contradiction, that $Q\geq2$.
By \textbf{Lemma~\ref{lem:2-3}} with $k=Q$, the orthogonal decomposition
$u=G_f+\phi$ is defined on $\Omega_R\times\R$, where
$\Omega_R:=\{y\in\R^m: r=|y|>R\}$. By \eqref{eqn:2-2}--\eqref{eqn:2-4},
for some $\alpha>0$ we have
\begin{align*}
    |Df_i|=o(1),\qquad |\Delta f_i|\leq Cr^{-2},\qquad
    I_i=e^{-\lambda_i(f_{i+1}-f_i)}\leq Cr^{-2}\quad\textnormal{for }i<Q,\\
    \|\phi(y,\cdot)\|_\infty=o(1),\qquad
    B_\phi(y):=\int_\R\big(\phi^2+|D_y\phi|^2\big)\,dz
        \leq Cr^{-2-2\alpha}.
\end{align*}
Here we used $\|\phi\|_\infty^2\leq2\|\phi\|_2\|\partial_z\phi\|_2$
on each vertical line and $|f_i-h_i|=o(1)$.
Since $m\geq3$, $f_i=o(r)$ and $\Delta f_i=O(r^{-2})$, we can
apply the Newtonian potential estimate in \cite[proof of Lemma~6.5,
(6.20)]{LiuSheet} after extending $f_i$ smoothly across a fixed ball.
With $x=rX$, we obtain
\begin{align*}
 |Df_i(y)|\leq C\int_{\R^m}\frac{|x|^{-2}}{|y-x|^{m-1}}\,dx
 =\frac Cr\int_{\R^m}\frac{|X|^{-2}}{|y/r-X|^{m-1}}\,dX\leq\frac{C'}r .
\end{align*}

Following \cite[(4.49)--(4.50)]{LiuSheet}, let's define
\begin{align*}
 \sum_{i=1}^Q c_i=0,\qquad c_{i+1}-c_i=\lambda_i^{-1},\qquad
 D_c:=\sum_{i=1}^Q c_i^2,\qquad
 b:=\frac1{D_c}\sum_{i=1}^Q c_i f_i,\qquad
 a:=\frac1{D_c}\sum_{i<Q}\frac{K_i I_i}{\lambda_i}.
\end{align*}
The same $a$ occurs in the equation and in the stability
inequality. Indeed, with the missing terms at the endpoints
understood to be zero, we have
\begin{align*}
 \sum_{i=1}^Q c_i(K_{i-1}I_{i-1}-K_i I_i)
   &=\sum_{i<Q}\lambda_i K_i I_i(c_{i+1}-c_i)^2
     =D_c a .
\end{align*}
By \eqref{eqn:2-4} and \cite[(4.53)]{LiuSheet}, decreasing $\alpha$
if necessary, we obtain
\begin{equation}\label{eqn:3-3}
    \Delta b=a+O(r^{-2-\alpha}),\qquad
    0<c_{W,Q}e^{-b}\leq a\leq Cr^{-2}.
\end{equation}

We apply the scalar stability inequality
\cite[Proposition~4.9 and (4.54)]{LiuSheet}. If $s_1=-1$,
we replace $(u,W)$ by $(-u,W(-\,\cdot\,))$. By the identities at the
beginning of the proof of \textbf{Lemma~\ref{lem:2-3}}, the orthogonality
conditions and $\lambda_i,K_i$ are unchanged. Hence we may assume $s_1=1$.
The extension of $W$ in \cite[Lemma~A.2]{Energy} satisfies
\cite[(1.1)]{LiuSheet}. The two decay rates may differ in
\cite[Sections~4.3--4.4]{LiuSheet}. Since $g(0)=0$, the coefficient
in \cite[(4.41)]{LiuSheet} is
\begin{align*}
 2W''(s_i)^{3/2}(A_{s_i}^{(0)})^2=\sigma\lambda_i K_i .
\end{align*}
For large $R$, $u$ is stable on $\Omega_R\times\R$ and the
orthogonality in \cite[(4.38)]{LiuSheet} holds by
\textbf{Lemma~\ref{lem:2-3}}. Moreover,
\begin{align*}
 \sup_{\Omega_R\times\R}(|Df_i|+|\phi|)=o(1),\qquad
 D:=\inf_{i<Q,\,y\in\Omega_R}(f_{i+1}-f_i)\longrightarrow\infty .
\end{align*}
For $\zeta\in C_c^1(\Omega_R)$ the test
$\psi=\zeta\sum_i c_i g_i'(z-f_i)$ is admissible. Indeed, for
$\chi\in C_c^\infty(\R)$ equal to one on $[-1,1]$, the exponential
decay in \cite[(4.34)]{LiuSheet} yields
\begin{align*}
 \|\chi(z/T)\psi-\psi\|_{H^1(\Omega_R\times\R)}
 \leq C_\zeta e^{-cT}.
\end{align*}
Also $\chi(z/T)\zeta\phi\longrightarrow\zeta\phi$ in $H^1$ by
\eqref{eqn:2-2}, and $W''(u)$ is bounded.

Since $\sum_i|Df_i|^2\leq Cr^{-2}$ and $B_\phi\leq Cr^{-2-2\alpha}$,
by \cite[(4.54)]{LiuSheet} with $\eta_i=c_i\zeta$, for $0<\tau<1$
we have
\begin{align*}
 \int_{\Omega_R}a\zeta^2
 &\leq [1+C(\epsilon_D+\tau)]\int_{\Omega_R}|D\zeta|^2\\
 &\quad+[C(\epsilon_D+\tau)+C_\tau R^{-2\alpha}]
             \int_{\Omega_R}r^{-2}\zeta^2 .
\end{align*}
Here $\epsilon_D\longrightarrow0$ as $D\longrightarrow\infty$.
For any $\eta>0$, we choose $\tau$ small and $R$ large so that
$C(\epsilon_D+\tau)+C_\tau R^{-2\alpha}\leq\eta$.

In the notation of \cite[Lemma~4.10]{LiuSheet}, we may take
$\beta=\lambda=1$, $\kappa=1+\eta$, $F=0$,
$e=Cr^{-2-\alpha}$ and $g=\eta r^{-2}$ by \eqref{eqn:3-3}.
For fixed $R_1>R$, the averaged errors in \cite[(4.56)--(4.57)]{LiuSheet}
satisfy
\begin{align*}
 E_*&=\lim_{S\longrightarrow\infty}\frac{C}{\log S}
        \int_{R_1}^{S}r^{-1-\alpha}\,dr=0,\qquad
 G_*=\lim_{S\longrightarrow\infty}\frac{\eta}{\log S}
        \int_{R_1}^{S}\frac{dr}{r}=\eta,\qquad F_*=0 .
\end{align*}
Writing $d=m-2=N-3$, by \cite[(4.60)]{LiuSheet} we obtain
\begin{align*}
 2\leq(1+\eta)\frac d4+\frac\eta d .
\end{align*}
Letting $\eta\downarrow0$, we have $2\leq d/4\leq7/4$, a contradiction.
Hence $Q=1$. By \textbf{Lemma~\ref{lem:1-1}}, we have
$E_u(B_s(Y))\leq\ell s^m=\sigma\omega_m s^m$.
\end{proof}

We show that the integer multiplicity is independent of the sequence
of radii. For this part there is no upper restriction on the dimension.

\begin{lemma}\label{lem:3-2}
Let $N\geq4$ and let $u$ be a nonconstant solution of
\eqref{eqn:1-1} which is stable outside a ball and satisfies
$E_u(B_R)\leq C_u R^{N-1}$ for $R\geq1$. Every blowdown has the form
$Q|C|$ with the same positive integer $Q$. Here $C$ is a stable
minimal hypercone of unit multiplicity whose regular part is connected
and two-sided. For $4\leq N\leq7$, $C$ is a hyperplane. For all
$N\geq8$, we have $\dim_{\HH}\operatorname{sing}C\leq N-8$.
If $8\leq N\leq10$ and every limiting support is nonflat, then $Q=1$.
\end{lemma}

\begin{proof}
We use the geometric part of \cite[proofs of Lemmas~6.1--6.2]{LiuSheet},
which depends only on the properties of the limiting cones.
By \cite[p.~1, after (1.2)]{Energy}, $u$ has finite Morse index.
Let $V$ be a blowdown, $C=\operatorname{spt}\|V\|$ and
$S=\operatorname{sing}C$. By \textbf{Lemma~\ref{lem:1-1}}, $V$
is a stationary integral cone, stable on its regular part away
from the origin, with $\|V\|(B_s)=\ell s^m/\sigma$ and $\ell>0$.
By the dimension estimate on annuli,
\begin{align*}
    S\subset\{0\}\quad(m\leq6),\qquad
    \dim_{\HH}S\leq m-7\quad(m\geq7),\qquad
    \HH^{m-1}(S)=0 .
\end{align*}
Hence the cutoff argument in \cite[Section~5, proof of
Theorem~1.1]{WickSharp} applies to each component $M$ of
$\operatorname{reg}C$. Indeed, on compact subsets, by monotonicity
$\HH^m(M\cap B_r(x))\leq\|V\|(B_r(x))\leq C_0r^m$ for $r\leq1$.
It follows that $|M|$ is stationary across $S$. The closures of
two different components would meet at the origin by dilation
invariance and intersect only in $S$, contrary to
\cite[Theorem~3.2]{WickSharp}. By the constancy theorem,
$V=q|C|$ for some positive integer $q$.

Since $\dim_{\HH}S+2<N$, every smooth closed curve in
$\R^N\setminus S$ extends to a smooth map of a disk into this open set. By the intersection argument
in \cite[proof of Lemma~6.1]{LiuSheet}, $\operatorname{reg}C$ is
two-sided. The regular part is stable since its compactly supported
tests avoid a singular vertex, and a cone smooth at the vertex is a
plane. For $m\leq6$, Simons' theorem implies that $C$ is a plane
\cite[proof of Lemma~6.1]{LiuSheet}.

For cones with these properties the nonempty classes
\begin{align*}
 \mathcal K_q=\{q|C|:q\HH^m(C\cap B_1)\leq\ell/\sigma\},
 \qquad 1\leq q\leq\ell/(\sigma\omega_m),\quad q\in\mathbb N ,
\end{align*}
are disjoint and compact by \cite[proof of Lemma~6.2]{LiuSheet}
and \cite[Lemma~3.2]{ZWang}. Convergence of the unit multiplicity
cones is smooth on compact regular patches. The upper bound on $q$
follows from monotonicity at a regular point $z$, since
\begin{align*}
 1\leq\frac{\HH^m(C\cap B_r(z))}{\omega_mr^m}
 \leq \Theta_C(0)(1+|z|/r)^m,\qquad
 \Theta_C(0)=\frac{\HH^m(C\cap B_1)}{\omega_m}
 \leq\frac{\ell}{\sigma q\omega_m}.
\end{align*}
Letting $r\longrightarrow\infty$, we obtain $\Theta_C(0)\geq1$.
For every blowdown the last inequality in the display is an equality
by \textbf{Lemma~\ref{lem:1-1}}.
If $\Theta_C(0)=1$, then the ratio centered at $z$ is constant,
so $C$ coincides with its tangent plane at $z$.

For each compactly supported continuous test $\zeta$, we have
\begin{align*}
 V_R(\zeta)=\frac1{\sigma R^m}\int_{\R^N}
    \zeta(y/R,T_u(y))e_u(y)\,dy,\qquad T_u(y)=(\nabla u(y))^\perp,
\end{align*}
with a fixed plane at critical points. This is continuous in $R>0$
by dominated convergence. Since $\|V_R\|(B_s)\leq\ell s^m/\sigma$,
the family of blowdowns
$\bigcap_{j\geq1}\overline{\{V_R:R\geq j\}}$
is an intersection of nested compact connected sets in the local
varifold topology. It is connected, so only one of the finitely
many disjoint closed families occurs. We denote its multiplicity
by $Q$. The supports with unit multiplicity therefore form a compact family.

Suppose that $8\leq N\leq10$, every limiting support is nonflat
and $Q\geq2$. We use the comparison in
\cite[proof of Proposition~6.4]{LiuSheet} with the local estimates
of \textbf{Lemma~\ref{lem:3-1}}. If $V_R\rightharpoonup Q|C|$
along a sequence, we work on a graph cylinder
$U\Subset B_b\setminus\{0\}$ around a regular point of $C$.
For all large $R$, $u_R=u(R\,\cdot)$ is stable in $U$ and
\begin{align*}
 R^{-2}\Delta u_R=W'(u_R),\qquad R^{-m}E_u(RU)\leq b^m\ell .
\end{align*}
With a fixed normal $\nu_C$ we use the spherical coordinates
of \cite[(6.10)]{LiuSheet},
\begin{align*}
 \Psi_C(r,\theta,h)
 =r\cos(h/r)\theta+r\sin(h/r)\nu_C(\theta),
 \qquad \theta\in\operatorname{reg}C\cap\mathbb S^{N-1}.
\end{align*}
Here $|\Psi_C|=r$, $|\partial_h\Psi_C|=1$ and
$\partial_h\Psi_C|_{h=0}=\nu_C$. Since the change of coordinates
is smooth, by \textbf{Lemma~\ref{lem:3-1}} with $\varepsilon=1/R$,
the ordered heights $h_1^R<\cdots<h_Q^R$ on smaller patches satisfy
\begin{align*}
 \max_i\|h_i^R\|_{C^2}=o(1),\qquad
 \max_i |H_i^R|\leq C_0/R,\qquad
 D_i\geq(2\log R-O(1))/\lambda_{p_i}.
\end{align*}
Here $D_i$ is the adjacent distance in the original variables.

These three estimates are the only properties of the solutions used
after (6.9) in the proof of \cite[Proposition~6.4]{LiuSheet}. We recall
how the normalization there removes the error in the mean curvature.

By the compactness and comparison argument in
\cite[proof of Proposition~6.4, up to (6.12)]{LiuSheet}, we may choose
reference cones $C_l$ with $V_{2^l}-Q|C_l|\rightharpoonup0$ and
a fixed $\rho>0$ such that the regular portions $\Sigma_C(8\rho)$
of the links defined there are nonempty. If $C_l\to C$, limits of
points of $\Sigma_{C_l}(\rho)$ are regular, and neighborhoods of
points in $\Sigma_C(8\rho)$ are represented in $\Sigma_{C_l}(\rho)$.
Writing $h_{i,l}$ for the heights over $C_l$ at scale $2^l$, we have
\begin{align*}
    D_l:=2^l\sup_{\theta\in\Sigma_{C_l}(\rho)}
       (h_{Q,l}-h_{1,l})(1,\theta)\longrightarrow\infty,\qquad
       2^{-l}D_l\longrightarrow0 .
\end{align*}
Indeed, each outer arc crosses an adjacent gap, and the rescaled
heights tend uniformly to zero on these patches. Choose $l_j\to\infty$
such that
\begin{align*}
    M_j=D_{l_j}=\max_{l_0\leq l\leq l_j}D_l,\qquad
    R_j=2^{l_j},\qquad \delta_j=M_j/R_j\longrightarrow0 .
\end{align*}
Passing to a subsequence, $C_{l_j}\to C$ and $V_{R_j}\rightharpoonup Q|C|$.
On compact regular patches of $C$, let $h_j^+=h_Q^{R_j}$ and
$h_j^-=h_1^{R_j}$. For the mean curvature operator $\mathcal H$
with $D\mathcal H(0)=\Delta_C+|A_C|^2$, we obtain
\begin{align*}
 v_j&=\frac{h_j^+-h_j^-}{\delta_j}>0,\qquad
 L_j=\int_0^1D\mathcal H\big((1-s)h_j^-+sh_j^+\big)\,ds,\\
 |L_jv_j|&=\frac{|\mathcal H(h_j^+)-\mathcal H(h_j^-)|}{\delta_j}
 \leq\frac{2C_0/R_j}{M_j/R_j}=\frac{2C_0}{M_j}\longrightarrow0 .
\end{align*}
Since $h_j^\pm\to0$ in $C^2$, $L_j\to\Delta_C+|A_C|^2$ locally.
By the comparison of normal arcs from the same lower point in
\cite[(6.11)]{LiuSheet}, points approaching the supremum with
relative error $o(1)$ yield $x_j\to x_*\in\operatorname{reg}C$
with $v_j(x_j)\to1$. By connectedness and the Harnack and interior
estimates in \cite[(6.13)--(6.14)]{LiuSheet}, along a subsequence,
\begin{align*}
 v_j\longrightarrow v\quad\textnormal{in }C^1_{\rm loc}(\operatorname{reg}C),
 \qquad (\Delta_C+|A_C|^2)v=0,\qquad v(x_*)=1,\qquad v>0 .
\end{align*}
For fixed $\theta\in\Sigma_C(8\rho)$ and $a\geq1$ an integer,
$V_{2^{-a}R_j}\rightharpoonup Q|C|$ since $C$ is a cone. Hence
$C_{l_j-a}\to C$. By $\Psi_C(r,\theta,h)=r\Psi_C(1,\theta,h/r)$
and the same comparison at $r=2^{-a}$, as in \cite[(6.15)]{LiuSheet},
\begin{align*}
 0<v(2^{-a}\theta)
  =\lim_j\frac{R_j(h_j^+-h_j^-)(2^{-a},\theta)}{M_j}
  \leq\limsup_j\frac{D_{l_j-a}}{M_j}\leq1 .
\end{align*}

We apply \cite[Theorem~1.4]{ZWang} in the smooth ambient space
$\R^N$ to the two-sided stable minimal hypersurface
$\operatorname{reg}C$ of unit multiplicity. Its closure has singular
set of dimension at most $m-7$, and the vertex is singular since
$C$ is nonflat. For $\Lambda=1$, the positive $C^2$ function $v$
satisfies
\begin{align*}
 \Delta_C v+|A_C|^2v-\Lambda v=-v<0.
\end{align*}
The theorem implies $\liminf_{\operatorname{reg} C\ni X\to0}v(X)=+\infty$,
contrary to $v(2^{-a}\theta)\leq1$ for every $a\geq1$.
\end{proof}

To apply the preceding results, it remains to show that if one
blowdown is supported on a hyperplane, then so is every blowdown.

\begin{lemma}\label{lem:3-3}
Let $4\leq N\leq10$ and let $u$ be a nonconstant solution of
\eqref{eqn:1-1} which is stable outside a ball and satisfies
$E_u(B_R)\leq C_u R^{N-1}$ for $R\geq1$. Then every blowdown has
multiplicity one on its regular part. In particular, if $4\leq N\leq7$,
then the solution is a planar transition.
\end{lemma}

\begin{proof}
By \textbf{Lemma~\ref{lem:3-2}}, all limiting supports have the
same density $\Theta_C(0)=\ell/(\sigma Q\omega_m)$. As shown there,
this density equals one precisely for a hyperplane. Consequently,
if one support is a plane, every support is a plane, and this
always occurs for $4\leq N\leq7$. By
\textbf{Proposition~\ref{prop:3-1}}, in this case $u$ is a single
planar transition and $\ell=\sigma\omega_m$, so $Q=1$.
Otherwise $8\leq N\leq10$ and all supports are nonflat. The last
assertion of \textbf{Lemma~\ref{lem:3-2}} implies $Q=1$.
\end{proof}

\section{Energy estimates in dimensions eight and higher}\label{sec:4}

In this section, let $N\geq8$ and let $u$ be a solution of
\eqref{eqn:1-1} with finite Morse index. By \textbf{Lemma~\ref{lem:1-1}}, for any blowdown of $u$,
we have
\begin{align*}
 \ell=\frac{\sigma}{N-1}\int_L\theta\,d\HH^{N-2}.
\end{align*}
If we know an upper bound for the multiplicity $\theta$, it suffices
to estimate the area of $L$. More precisely, we have the following result.

\begin{theorem}\label{thm:4-1}
Let $N\geq8$ and let $u$ be a bounded entire solution of \eqref{eqn:1-1}
which is stable outside a ball. With the notation
$\displaystyle \sigma=\int_{-1}^1\sqrt{2W(s)}\,ds$ of \textbf{Section~\ref{sec:1}}, let's define
\begin{align*}
    \begin{gathered}
     d=N-2,\qquad h=(d-1)^2/4,\qquad
     F=h^2+\frac d2 h(h-d),\qquad J=(1+\frac d2)h(h-d),\\
     q_N=\left\lfloor(1+\sqrt d)/2\right\rfloor,\qquad
     K=\sqrt{1+8(1+h+F+3J)},\qquad T=60K .
    \end{gathered}
\end{align*}
Then for any $x\in\R^N$ and $R>0$, we have
\begin{align*}
    E_u(B_R(x))\leq
     \frac{7\sigma q_N}{12(N-1)}|\mathbb S^{N-1}|\sqrt{1+T^2}\,R^{N-1}
     \leq 60\sigma|\mathbb S^{N-1}|(N-2)^2 R^{N-1}.
\end{align*}
Moreover, if $L$ is the link of any blowdown of $u$ and $\theta$ is
its multiplicity, then
\begin{align*}
    \HH^{N-2}(L)\leq\frac7{12}|\mathbb S^{N-1}|\sqrt{1+T^2},\qquad
     \int_L\theta\,d\HH^{N-2}\leq
     \frac7{12}q_N|\mathbb S^{N-1}|\sqrt{1+T^2}.
\end{align*}
\end{theorem}

For each regular point $x$ of the link, we consider how far we can
move along either normal to the link while $x$ remains the unique
nearest point. For this purpose, we introduce a function of two points
$x,y$ on the link.

\begin{lemma}\label{lem:4-1}
Let $d\geq1$ and let $C$ be a stationary integral hypercone in $\R^{d+2}$. Suppose that its
restrictions to balls away from the vertex satisfy the stability and
structural hypotheses of \cite[Theorem~3.3]{WickGeneral}.
Let $L$ be its closed spherical link and $M$ the regular part of $L$.
At each $x\in M$ we may choose either spherical unit normal $\nu_x$.
The kernel and its supremum are defined by
\begin{align*}
    K_x(y)=\frac{4|\nu_x\cdot y|}{|y-x|^2+(\nu_x\cdot y)^2},
     \qquad B(x)=\sup_{y\in L\setminus\{x\}}K_x(y).
\end{align*}
The function $B$ is finite and locally Lipschitz on $M$, and
\begin{align*}
    2\|A_x\|_{\rm op}\leq B(x),\qquad
     |\nu_x\cdot y|\leq B(x)(1-x\cdot y)\quad\textnormal{for all }y\in L.
\end{align*}
If $B(x)>2\|A_x\|_{\rm op}$, then the supremum is attained at a point of $M\setminus\{x\}$.
\end{lemma}

\begin{proof}
If $y=x$, then $\nu_x\cdot y=1-x\cdot y=0$. For $y\neq x$,
let's define $r:=|y-x|$ and $z:=|\nu_x\cdot y|/r$. Since
$r^2=2(1-x\cdot y)$ and $|\nu_x\cdot(y-x)|\leq r$, we have
\begin{align*}
    \frac{|\nu_x\cdot y|}{1-x\cdot y}
     =\frac{2z}{r}\leq\frac{4z}{r(1+z^2)}=K_x(y)\leq B(x).
\end{align*}

Near $x_0\in M$, we write $M$ as a smooth graph $X$ over a ball
$B_{4a}\subset T_{x_0}M$ with $X(0)=x_0$. We choose a smooth normal
on this graph. For $x=X(q)$, $|q|\leq a/4$, $|v|=1$ and $0<s\leq2a$,
let $y=X(q+sv)$. Since $\nu_x\cdot DX(q)v=0$, we have
\begin{align*}
    V:=\frac{y-x}{s}&=\int_0^1DX(q+\tau sv)v\,d\tau,\qquad |V|\geq1,\\
    b:=\frac{\nu_x\cdot y}{s^2}
     &=\int_0^1(1-\tau)\nu_x\cdot D^2X(q+\tau sv)[v,v]\,d\tau,\\
    K_x(y)&=\frac{4|b|}{|V|^2+s^2 b^2}.
\end{align*}
Here the projection of $V$ onto $T_{x_0}M$ is $v$. At $s=0$ the last
quotient extends continuously with value
\begin{align*}
    \frac{2|\nu_x\cdot D^2X(q)[v,v]|}{|DX(q)v|^2}
     =\frac{2|\langle A_xDX(q)v,DX(q)v\rangle|}{|DX(q)v|^2}.
\end{align*}
Indeed, we differentiate $\nu_{X(q)}\cdot DX(q)v=0$ in the direction $v$
and use $D_w\nu=-A_xw$. Since $DX(q)$ maps onto $T_xM$, the maximum
at $s=0$ is $2\|A_x\|_{\rm op}\leq B(x)$.

Every $y=X(q')\in X(B_a)$ different from $x$ occurs above since
$|q'-q|\leq5a/4$. The compact sets $X(\overline B_{a/4})$ and
$L\setminus X(B_a)$ are disjoint, so the distance between them is positive
if the latter is nonempty. Hence $B(X(q))$ is the maximum over the fixed
parameters $(v,s)\in\mathbb S^{d-1}\times[0,2a]$ and $y\in L\setminus X(B_a)$.
In both families the functions inside the absolute values and the
denominators have uniformly bounded $q$-derivatives by compactness,
and the denominators are bounded away from zero. Writing $F_\alpha(q)$
for either quotient, we obtain
\begin{align*}
    B(x)<\infty,\qquad
    |B(x)-B(x')|\leq\sup_\alpha|F_\alpha(q)-F_\alpha(q')|
    \leq C|q-q'|\leq C|x-x'|,
\end{align*}
where $x'=X(q')$ with $|q'|\leq a/4$.
If $B(x)>2\|A_x\|_{\rm op}$, the maximum cannot occur at $s=0$.
Hence $B(x)=K_x(y)$ for some $y\neq x$.

We claim that $y$ is a regular point. In fact, since $K_x(-x)=0<K_x(y)$,
we can write $y=\cos s\,x+\sin s\,v$ for some $|v|=1$, $v\perp x$
and $0<s<\pi$. By direct computation, we have
\begin{align*}
    r=2\sin(s/2),\qquad z=|\nu_x\cdot v|\cos(s/2)>0.
\end{align*}
Since $K_x=4z/[r(1+z^2)]$, differentiating its logarithm with respect
to $s$, we obtain
\begin{align*}
    \frac{d}{ds}\log K_x(y)
     =-\frac{r'}r+\frac{1-z^2}{1+z^2}\frac{z'}z
     =-\frac12\cot(s/2)-\frac{1-z^2}{2(1+z^2)}\tan(s/2)<0 .
\end{align*}
In particular, the function $F(X):=K_x(X/|X|)$ satisfies $DF(y)\neq0$.
Let's define $e:=-\nabla F(y)/|\nabla F(y)|$. Since $F$ attains its
maximum on the cone at $y$, for bounded $Z$ we have
\begin{align*}
    y+\rho Z\in\operatorname{spt}\|C\|
     \ \Longrightarrow\
     0\geq F(y+\rho Z)-F(y)=-\rho|\nabla F(y)|\,Z\cdot e+O(\rho^2|Z|^2).
\end{align*}
By monotonicity and compactness, there exists a nonzero stationary
integral tangent cone $D$ at $y$. Dividing the above inequality by
$\rho$ and passing to the limit, we know that $D$ lies in
$\{Z\cdot e\geq0\}$. For any nonincreasing radial cutoff $\eta$, we
apply stationarity to $X(Z)=\eta(|Z|)e$. Since $Z\in T_ZD$ almost
everywhere, we have
\begin{align*}
    0=\int\operatorname{div}_{T_ZD}X\,d\|D\|
       =\int\eta'(|Z|)\frac{Z\cdot e}{|Z|}\,d\|D\|(Z).
\end{align*}
The integrand is nonpositive. By choosing $\eta'<0$ on any prescribed
annulus, we conclude that $Z\cdot e=0$ almost everywhere. The constancy
theorem implies $D=q|P|$, where $P=e^\perp$ and $q\in\mathbb N$.

Since $|y|=1$, the stability and structural hypotheses hold
in $B_{1/2}(y)$. By the sheeting theorem and its consequence for
planar tangent cones \cite[Section~1 and Theorem~3.3]{WickGeneral},
$y$ is regular for $C$ for every $q\geq1$. The radial vector
$y\in T_yC$ is transverse to the sphere, so $y\in M$.
\end{proof}

If the supremum is attained away from $x$, we can vary the two
points simultaneously. The following lemma is the differential
inequality we will use in this case.

\begin{lemma}\label{lem:4-2}
Let $L,M$ and $B$ be as in \textbf{Lemma~\ref{lem:4-1}}. Let's define $p:=2/B$
wherever $B>0$. Suppose $d\geq2$ and $x\in M$, and assume that a distinct
point $y\in M$ attains the supremum $B(x)>0$. If $p(x)(1+|A_x|)<1/20$,
then every $C^2$ function $l$ that touches $\log p$ from below at $x$ satisfies
\begin{align*}
    \Delta l(x)\leq-1-\frac1{25}|\nabla l(x)|^2 .
\end{align*}
\end{lemma}
\begin{proof}
The regular link is minimal in the sphere. Indeed, at $r_0 x$ the
principal curvatures of the cone are $0,\kappa_1(x)/r_0,\ldots,
\kappa_d(x)/r_0$, where $\kappa_i$ are the spherical principal
curvatures. By stationarity, $\sum_i\kappa_i=0$.

Let's define $b:=y-x$, $r:=|b|$ and $e:=b/r$. We orient the local normal $n$
at $x$ so that $z=n\cdot e>0$. Near this pair of points we have
\begin{align*}
    \Phi(b,n):=\frac{2}{K_x(y)}
     =\frac{r^2+(n\cdot b)^2}{2n\cdot b}
     =rf(z),\qquad f(z)=\frac12(z+z^{-1}).
\end{align*}
For fixed $x$, the function $\Phi$ attains its minimum $p(x)$ at $y$.
Since $l$ touches $\log p$ from below at $x$, it suffices to compare
$l$ and $\log\Phi$ along suitable pairs of geodesics through $x$ and
$y$. We will choose their initial velocities to coincide in $d-1$
directions.

Let's define $A:=A_x$, $S:=|A|^2$, $u:=\operatorname{proj}_{T_xM}e$ and $v:=|u|$.
Since $x\cdot e=(x\cdot y-1)/r=-r/2$, we have
\begin{align*}
    e=u+zn-\frac r2 x,\qquad 1-z^2=v^2+r^2/4,\qquad
     r(1+\sqrt S)\leq p(1+\sqrt S)=:\delta<1/20 ,
\end{align*}
where we have used $r\leq p$ since $f\geq1$. By direct computation,
\begin{align*}
    \begin{gathered}
     f'=\frac12(1-z^{-2}),\qquad f''=z^{-3},\qquad
     t:=-\frac{zf'}f=\frac{1-z^2}{1+z^2},\\
     1+t=\frac{2}{1+z^2},\qquad
     \frac{f''}{f}=\frac{1+t}{z^2},\qquad
     \frac rz=\frac{2p}{1+z^2}=p(1+t).
     \end{gathered}
\end{align*}

To choose the tangent frames, we use the orthogonal projection
$P=\mathrm{Id}-e\otimes e$ onto $e^\perp$. For variations $(W,\eta)$ of $(b,n)$, we have
\begin{align*}
    dr=e\cdot W,\qquad de=PW/r,\qquad
     dz=\eta\cdot e+n\cdot PW/r .
\end{align*}
Substituting the above equalities into $d\Phi=f\,dr+rf'\,dz$, we obtain
\begin{align*}
    Z:=\Phi_b=fe+f'Pn=(f-zf')e+f'n,\qquad
     \Phi_n=f'b,\qquad Z\cdot e=f.
\end{align*}
Since $y$ is a minimum point for fixed $x$, we have $Z\perp T_yM$.
For the reflection $R=\mathrm{Id}-2e\otimes e$, we have
\begin{align*}
    Rx=x-2(x\cdot e)e=x+re=y,\qquad
     -RZ/f=2e-Z/f=(1-t)e+(t/z)n .
\end{align*}
Since $R(T_yM)\subset x^\perp$, we project $-RZ/f$
onto $x^\perp$. The projection is
\begin{align*}
    (1-t)u+hn,\qquad
     h=(1-t)z+t/z=z+t(1-z^2)/z\geq z>0 .
\end{align*}
It follows that $R(T_yM)=x^\perp\cap((1-t)u+hn)^\perp$.
We choose an orthonormal frame $E_i$ at $x$ with $u=vE_1$.
We may choose $E_1$ arbitrarily if $v=0$. The angle $0\leq\theta<\pi/2$ is defined by
\begin{align*}
    (1-t)v\cos\theta-h\sin\theta=0,\qquad
     \tan\theta=\frac{(1-t)v}{h}=\frac{2z^3v}{1-z^2+2z^4}.
\end{align*}
With this choice, $\cos\theta E_1-\sin\theta n$ belongs to $R(T_yM)$,
as do the $E_i$ for $i>1$. Since $RE_i=E_i$ for $i>1$, the frame at $y$ is
\begin{align*}
    F_1=R(\cos\theta E_1-\sin\theta n),\qquad F_i=E_i\quad\textnormal{if }i>1.
\end{align*}

To bound the two projections of $W=F_1-E_1$, we estimate the angle.
Since $h\geq z$, we have $z\tan\theta\leq v$. A second bound follows from
\begin{align*}
    \frac{11}{10}zv-\tan\theta
     =\frac{zv(22z^4-31z^2+11)}{10(1-z^2+2z^4)}\geq0,
     \qquad 31^2-4\cdot22\cdot11=-7.
\end{align*}
Let's define $a:=\tan(\theta/2)$ and $s:=v\cos\theta-z\sin\theta$.
Then $0\leq a\leq\tan\theta\leq\frac{11}{10}zv$ and $s\geq0$.
Since $1-\cos\theta=a\sin\theta$, we have
\begin{align*}
    W&=-\sin\theta(n+aE_1)-2se,\\
    |\operatorname{proj}_{T_xM}W|
     &=a\sin\theta+2sv=2v^2\cos\theta+(a-2zv)\sin\theta\leq2v^2,\\
    |PW|^2&=\sin^2\theta\big(1+a^2-(z+av)^2\big)\\
     &=\sin^2\theta\big(1-z^2+a(a(1-v^2)-2zv)\big)
       \leq\left(\frac{11}{10}zv\right)^2(1-z^2).
\end{align*}

We compare the lower test with the kernel along geodesics $x_i(\tau),y_i(\tau)$
with initial data $(x,E_i),(y,F_i)$, respectively. For small $|\tau|$, we have
\begin{align*}
    l(x_i(\tau))\leq\log p(x_i(\tau))
     \leq\log\Phi\bigl(y_i(\tau)-x_i(\tau),n(x_i(\tau))\bigr)
\end{align*}
with equality at zero. Let's define $W_i:=F_i-E_i$ and $n_i:=D_{E_i}n=-AE_i$.
A subscript $i$ on $\Phi'$ or $\Phi''$ denotes differentiation along
this pair at zero. Since $Z\cdot F_i=0$, differentiation at the contact point yields
\begin{align*}
    rf\,\partial_{E_i}l=\Phi_i'
     &=Z\cdot W_i+f'b\cdot n_i\\
     &=-(f-zf')u\cdot E_i-rf' u\cdot AE_i .
\end{align*}
Using $rf'/f=-p(1+t)t$, we obtain
\begin{align*}
    \nabla l=-\frac{1+t}{r}(u-ptAu),\qquad
     |\nabla l|^2\geq(1-\delta)^2 X,\qquad X:=\frac{(1+t)^2v^2}{r^2},
\end{align*}
because $pt|Au|\leq p\sqrt S\,v\leq\delta v$.

To compute the Hessian of $\Phi$ in the ambient variables $(b,n)$,
we differentiate along the straight line $(b+\tau W_i,n+\tau n_i)$.
Dots denote derivatives at zero, so
\begin{align*}
    \dot z=z_i:=n_i\cdot e+n\cdot PW_i/r,\qquad
     \ddot r=\frac{|W_i|^2-(e\cdot W_i)^2}{r}=\frac{|PW_i|^2}{r}.
\end{align*}
Differentiating $rz=n\cdot b$ twice along this line yields
$z\ddot r+2\dot r\dot z+r\ddot z=2n_i\cdot W_i$. Consequently,
\begin{align*}
    D^2\Phi[(W_i,n_i),(W_i,n_i)]
     &=f\ddot r+f'(2\dot r\dot z+r\ddot z)+rf''\dot z^2\\
     &=\frac{f-zf'}r|PW_i|^2+2f'n_i\cdot W_i+rf''z_i^2 .
\end{align*}
Along the geodesic pairs we must add the acceleration terms.
By minimality, $\Delta x=-dx$ and $\Delta y=-dy$. Taking the
trace of the derivative of $D_{E_i}n=-AE_i$ in a geodesic frame and using the
Codazzi identity, we obtain
\begin{align*}
    \Delta n=-\operatorname{div}_M A-|A|^2 n+(\operatorname{tr}A)x=-Sn,
     \qquad \operatorname{div}_M A=\nabla(\operatorname{tr}A)=0.
\end{align*}
Combining the above equalities, we obtain
\begin{align*}
    Z\cdot(\Delta y-\Delta x)+\Phi_n\cdot\Delta n
     =-drf-Srf'z=rf(-d+tS).
\end{align*}
Since $\log\Phi-l$ has a local minimum at the point of contact,
by the second derivative test, we have
\begin{align*}
    \Delta l+|\nabla l|^2
     &=\Delta l+\sum_i\left(\frac{\Phi_i'}{rf}\right)^2
     \leq \frac1{rf}\sum_i\Phi_i''\\
     &=-d+tS+\frac{2f'}{rf}n_1\cdot W+
     \underbrace{\frac{1+t}{r^2}|PW|^2+\frac{f''}f\sum_i z_i^2}_{=:Q},
\end{align*}
where $W_1=W$ and $W_i=0$ for $i>1$.

To estimate the trace, we use the decomposition $z_i=n\cdot PW_i/r+n_i\cdot e$.
Since $\sum_i(n_i\cdot e)^2=|Au|^2$, the triangle inequality yields
\begin{align*}
    \sqrt Q
     &\leq\frac1r\left((1+t)|PW|^2+\frac{f''}f(n\cdot PW)^2\right)^{1/2}
           +\sqrt{\frac{f''}f}\,|Au|\\
     &\leq\sqrt{\frac{f''}f}\left(\frac{|PW|}{r}+|Au|\right).
\end{align*}
The last inequality follows from $|n\cdot PW|\leq|Pn||PW|=\sqrt{1-z^2}|PW|$ and
$(1+t)+(f''/f)(1-z^2)=f''/f$. Substituting the bound on $|PW|$
and the identity $r/z=p(1+t)$, we obtain
\begin{align*}
    \sqrt{\frac{f''}f}\,\frac{|PW|}{r}
     &\leq \frac{11}{10}\sqrt{\frac{1-z^2}{1+t}}\,\sqrt X
     =\frac{11}{10}\sqrt{\frac{1-z^4}{2}}\,\sqrt X,\\
     \sqrt{\frac{f''}f}\,|Au|
     &\leq\frac{r\sqrt S}{z\sqrt{1+t}}\sqrt X
     =p\sqrt S\sqrt{1+t}\,\sqrt X\leq\sqrt2\,\delta\sqrt X .
\end{align*}
Combining these bounds, we find $Q\leq\frac12(1.1+2\delta)^2 X$.
Since $n_1$ is tangent and $|\operatorname{proj}_{T_xM}W|\leq2v^2$,
the remaining terms satisfy
\begin{align*}
    \frac{2|f'n_1\cdot W|}{rf}
     &\leq\frac{4t\sqrt S\,v^2}{rz}
     =\frac{4t}{1+t}p\sqrt S\,X
     =2(1-z^2)p\sqrt S\,X\leq2\delta X,\\
     tS&=\frac{v^2+r^2/4}{1+z^2}S
     =\frac{r^2S(1+z^2)}4 X+\frac{r^2S}{4(1+z^2)}
     \leq\frac12\delta^2X+\delta^2/4 .
\end{align*}
For $0\leq\delta<1/20$, the coefficient of $X$ is bounded by
\begin{align*}
    \frac12(1.1+2\delta)^2+2\delta+\frac12\delta^2
     \leq \frac12(1.2)^2+\frac1{10}+\frac1{800}
     =0.82125<0.8664=\frac{24}{25}(1-\frac1{20})^2 .
\end{align*}
Using $d\geq2$ and $(1-\delta)^2X\leq|\nabla l|^2$, we conclude that
\begin{align*}
    \Delta l\leq-d+\delta^2/4-|\nabla l|^2+
     \frac{24}{25}(1-\delta)^2X\leq-1-\frac1{25}|\nabla l|^2 .
\end{align*}
These estimates also hold for $v=0$, when $\theta=0$, $W=0$ and $X=0$.
\end{proof}

To integrate the differential inequality, we will also need the
following estimates for the second fundamental form of the link.

\begin{lemma}\label{lem:4-3}
Let $M$ be the two-sided regular part of a nonzero stationary integral
hypersurface of unit multiplicity in $\mathbb S^{d+1}$, where $d\geq6$.
Suppose the singular set $S$ of the hypersurface satisfies $\HH^{d-4}(S)=0$.
Let $A$ denote the spherical second fundamental form. Let's define
$a:=|A|$ and $h:=(d-1)^2/4$. The average of a function is defined by
$\displaystyle \langle f\rangle:=|M|^{-1}\int_M f\,dS$. If
\begin{align*}
    \int_M a^2\varphi^2\,dS\leq
     \int_M (|\nabla\varphi|^2+h\varphi^2)\,dS
     \qquad\textnormal{for all }\varphi\in C_c^1(M),
\end{align*}
then
\begin{align*}
    \langle a^2\rangle\leq h,\qquad
     \langle a^4\rangle\leq h^2+\frac d2 h(h-d),\qquad
     \langle|\nabla A|^2\rangle\leq(1+\frac d2)h(h-d).
\end{align*}
\end{lemma}
\begin{proof}
We check the connectedness assumption in \cite[Section~1.1]{ZhuLink}.
If the support were the union of two disjoint nonempty closed
sets, its restrictions to these sets would be stationary, since
the sets have positive distance. The cones $C_1,C_2$ over the two
restrictions are stationary in $\R^{d+2}$. In fact, if $M_i$ is
the corresponding part of $M$ and $X(r\theta)=f(r,\theta)\theta+Y(r,\theta)$
is a smooth compactly supported vector field with $Y\perp\theta$, then
\begin{align*}
 \int_{C_i}\operatorname{div}_{C_i}X
 &=\int_0^\infty\int_{M_i}
   \big[\partial_r(r^d f)+r^{d-1}\operatorname{div}_{M_i}Y\big]\,dS\,dr=0 .
\end{align*}
Here $r^df$ vanishes at both endpoints, and the integral of
$\operatorname{div}_{M_i}Y$ vanishes for each $r$ by stationarity.
Their supports meet only at the origin, contrary to
\cite[Theorem~3.2]{WickSharp} since $\HH^d(\{0\})=0$.

To use $1$ and $a$ as test functions when $S$ is nonempty, we
observe that the assumed inequality implies
\begin{align*}
    \lambda_1(-\Delta-a^2-d)
     =\inf_{0\neq\varphi\in C_c^1(M)}
     \frac{\int_M(|\nabla\varphi|^2-(a^2+d)\varphi^2)\,dS}
          {\int_M\varphi^2\,dS}\geq-h-d .
\end{align*}
Since $\HH^{d-4}(S)=0$, we deduce from \cite[Lemma~3.3]{ZhuLink}
and Kato's inequality that $a\in L^4(M)$ and $\nabla A,\nabla a\in L^2(M)$.

If $a\equiv0$, all the estimates follow immediately. Otherwise,
since $1,a\in W^{1,2}(M)\cap L^4(M)$, both are admissible by
\cite[Lemma~4.1 and proof of Theorem~4.2, (4.2)]{ZhuLink}.
With $\mu=\langle a^2\rangle$, $X=\langle|\nabla a|^2\rangle$ and
$Y=\langle|\nabla A|^2\rangle$, the stability inequality yields
\begin{align*}
    \mu\leq h,\qquad \langle a^4\rangle\leq X+h\mu .
\end{align*}

By Simons' identity and the improved Kato inequality
\cite[(1.5)--(1.6)]{ZhuLink}, we have
\begin{align*}
    \frac12\Delta a^2=|\nabla A|^2+d a^2-a^4,\qquad
     |\nabla A|^2\geq(1+2/d)|\nabla a|^2\quad\textnormal{a.e.}
\end{align*}
In particular, $\Delta a^2\in L^1(M)$ and
$\|\nabla a^2\|_{4/3}\leq2\|a\|_4\|\nabla A\|_2<\infty$.
By \cite[Lemma~2.3]{ZhuLink} with $q=4$, $u=1$ and $v=a^2$, we have
\begin{align*}
 0=\tfrac12\langle\Delta a^2\rangle=Y+d\mu-\langle a^4\rangle .
\end{align*}
Combining this equality with the above inequalities, we have
\begin{align*}
    (1+2/d)X\leq Y=\langle a^4\rangle-d\mu\leq X+(h-d)\mu,
     \qquad X\leq\frac d2(h-d)\mu.
\end{align*}
Since $h-d=[d(d-6)+1]/4\geq1/4$ for $d\geq6$, we can substitute $\mu\leq h$ to obtain
\[
 \begin{aligned}
 \langle a^4\rangle&\leq X+h\mu\leq [h+\frac d2(h-d)]\mu
 \leq h^2+\frac d2 h(h-d),\\
 Y&\leq X+(h-d)\mu\leq(1+\frac d2)(h-d)\mu
 \leq(1+\frac d2)h(h-d).
 \end{aligned}\qedhere
\]
\end{proof}

We are now in a position to prove \textbf{Theorem~\ref{thm:4-1}}.

\begin{proof}
Since $u$ is stable outside a ball, we have $I<\infty$
by \cite[p.~1, after (1.2)]{Energy}. This excludes $u\equiv0$ by
\cite[Appendix~A.1, (A.2)]{Energy}.
For a constant well, the energy is zero and the link is empty.
Suppose that $u$ is nonconstant. By \textbf{Lemmas~\ref{lem:1-1}}
and \textbf{\ref{lem:3-2}}, each blowdown has the form
\begin{align*}
 V=j|C|,\qquad 0<\ell=\sigma\|V\|(B_1)
 =\sup_{x,r}r^{1-N}E_u(B_r(x)).
\end{align*}
Here $C$ has unit multiplicity and its regular part is connected
and two-sided. Let $M$ denote the regular part of the link and
$dS$ its area element. We have $\theta=j$ on $M$.

If $8\leq N\leq10$, then $j=1$ by \textbf{Lemma~\ref{lem:3-3}}.
Suppose that $N\geq11$ and $j\geq2$. The assumptions in
\eqref{eqn:1-1} agree with \cite[(1.1)]{Multiplicity} for $n=N$.
Every point of $M$ is a nonzero regular point of the blowdown,
and $u$ is stable outside a ball. With $\Lambda_j(p)$ defined in
\cite[(1.2)]{Multiplicity}, by \cite[Theorem~1.2(ii) and
Lemma~2.1]{Multiplicity} we obtain
\begin{align*}
 N-3\geq 4\min_{p=\pm1}\Lambda_j(p)
 \quad\Longrightarrow\quad
 N-3\geq4j(j-1)\quad\textnormal{unless }(j,N)=(4,50).
\end{align*}
In the latter implication we use a minimizing sign $p$ and the
fact that $N-3$ is an integer. Since $4j(j-1)+1=(2j-1)^2$
and $q_{50}=3$, in all dimensions under consideration we have
\begin{align*}
 j\leq q_N\quad\textnormal{if }N\neq50,\qquad
 j\leq4\quad\textnormal{if }N=50,\qquad j\leq\tfrac43 q_N .
\end{align*}

Let $S=L\setminus M$. If $S\neq\varnothing$, the map
$(r,\xi)\mapsto r\xi$ is bi-Lipschitz from $(1,2)\times S$
onto the singular part of $C$ in $B_2\setminus\overline B_1$.
By \textbf{Lemma~\ref{lem:3-2}}, we have
\begin{align*}
 1+\dim_{\HH} S\leq N-8=d-6 .
\end{align*}
Hence $S=\varnothing$ for $N=8$ and $\HH^{d-4}(S)=0$ for every $N\geq8$.
The cone $|C|=V/j$ is stationary. Dividing the stability inequality in
\cite[Theorem~3, (3.1)]{Tonegawa} by $j$ proves stability on annuli. Since
$\dim_{\mathcal H}\operatorname{sing}C\leq N-8<N-2$, the classical
junctions of \cite[Theorem~3.3]{WickGeneral} are excluded, as required
in \textbf{Lemma~\ref{lem:4-1}}.

Since $T_{r\xi}C=\R\xi\oplus T_\xi M$, the cone normal is a spherical
normal to $M$. For a smooth vector field $Y$ tangent to the sphere and
$0\neq\zeta\in C_c^1(0,\infty)$ with $\zeta\geq0$, let
$X(r\xi)=r\zeta(r)Y(\xi)$. Since $X\cdot\xi=0$, by the polar coordinate
formula in the proof of \textbf{Lemma~\ref{lem:4-3}}, we have
\begin{align*}
    0=\int_C\operatorname{div}_C X
     =\left(\int_0^\infty r^d\zeta(r)\,dr\right)
        \int_M\operatorname{div}^{\mathbb S}_{T_\xi M}Y\,dS .
\end{align*}
The first factor is positive. Hence the link with multiplicity one is
stationary in the sphere.

We claim that the stability inequality in \textbf{Lemma~\ref{lem:4-3}} holds.
In fact, for any $0\neq f\in C_c^1(0,\infty)$ and $\varphi\in C_c^1(M)$,
we have
\begin{align*}
    |A_C(r\xi)|^2=r^{-2}|A(\xi)|^2,\qquad
     |\nabla_C(f\varphi)|^2=|f'|^2\varphi^2+r^{-2}f^2|\nabla_M\varphi|^2 .
\end{align*}
Taking $f\varphi$ as a test function in the stability inequality on the
cone and dividing both sides by $\int_0^\infty r^{d-2}f^2\,dr$, we obtain
\begin{align*}
    \int_M |A|^2\varphi^2\,dS\leq\int_M |\nabla\varphi|^2\,dS+
     \frac{\int_0^\infty r^d|f'|^2\,dr}{\int_0^\infty r^{d-2}f^2\,dr}
     \int_M\varphi^2\,dS .
\end{align*}
To compute the sharp radial Hardy constant as in \cite[Section~4.4]{LiuSheet},
let's define $t:=\log r$, $\beta:=(d-1)/2$ and $f(r):=r^{-\beta}w(t)$.
By the chain rule, $f'(r)=r^{-\beta-1}(w'-\beta w)$, so
\begin{align*}
    \frac{\int_0^\infty r^d|f'|^2\,dr}{\int_0^\infty r^{d-2}f^2\,dr}
     =\frac{\int_\R(w'-\beta w)^2\,dt}{\int_\R w^2\,dt}
     =h+\frac{\int_\R|w'|^2\,dt}{\int_\R w^2\,dt},
\end{align*}
since $\displaystyle \int_\R ww'\,dt=0$. Replacing a fixed nonzero
$w\in C_c^1(\R)$ by $w(t/R)$ multiplies the last quotient by $R^{-2}$.
Letting $R\longrightarrow\infty$, we obtain the stability inequality with constant $h$.

With $a=|A|$, $H=\sqrt{1+a^2}$ and $\displaystyle \langle f\rangle=|M|^{-1}\int_M f\,dS$,
\textbf{Lemma~\ref{lem:4-3}} yields
\begin{align*}
    \langle a^2\rangle\leq h,\qquad
     \langle a^4\rangle\leq F,\qquad
     \langle |\nabla A|^2\rangle\leq J .
\end{align*}

We claim that $\langle B^2\rangle\leq60^2(1+h+F+2J)$.
To prove this inequality, let's define
\begin{align*}
    U=\max\{B^2/60^2,H^2\},\qquad P=\{U>H^2\},\qquad
     c=1+\frac1{50}.
\end{align*}
Let $\phi$ be a $C^2$ function such that $\phi(x)=U(x)$ and
$\phi\geq U$ in a neighborhood of $x$. To estimate
$\Delta\phi-c|\nabla\phi|^2/U$ at $x$, we consider two cases.

\noindent (a) If $x\in P$, then $B>60H>2\|A\|_{\rm op}$. By
\textbf{Lemma~\ref{lem:4-1}}, there exists a regular point different from $x$
at which the supremum is attained. Moreover,
\begin{align*}
    p(1+a)=\frac{2(1+a)}B<\frac{2(1+a)}{60\sqrt{1+a^2}}
     \leq\frac{2\sqrt2}{60}<\frac1{20}.
\end{align*}
Since $p=1/(30\sqrt U)$ near $x$, the function
$l=-\log30-\frac12\log\phi$ touches $\log p$ from below at $x$.
By \textbf{Lemma~\ref{lem:4-2}}, we have
\begin{align*}
    -\frac{\Delta\phi}{2U}+\frac{|\nabla\phi|^2}{2U^2}
     =\Delta l\leq-1-\frac1{25}|\nabla l|^2
     =-1-\frac{|\nabla\phi|^2}{100U^2}.
\end{align*}
Multiplying by $-2U$ reverses the inequality and yields
$\Delta\phi\geq 2U+c|\nabla\phi|^2/U$.

\noindent (b) If $x\notin P$, then $\phi\geq U\geq H^2$ with equality at $x$,
even when $B=60H$. At this minimum of the difference, we have
$\nabla\phi=\nabla a^2$ and $\Delta\phi\geq\Delta a^2$.
By Simons' identity and $|\nabla a^2|\leq2a|\nabla A|$, we obtain
\begin{align*}
    \Delta\phi-c\,\frac{|\nabla\phi|^2}{U}
     &\geq 2(|\nabla A|^2+d a^2-a^4)-c\,\frac{|\nabla a^2|^2}{1+a^2}\\
     &\geq -2a^4+(2-4c)|\nabla A|^2
     \geq -2(a^4+2|\nabla A|^2).
\end{align*}
Let's define $E:=a^4+2|\nabla A|^2$. In either case we have
\begin{align*}
    \Delta\phi-c\,\frac{|\nabla\phi|^2}{U}\geq 2(U-H^2)-2E.
\end{align*}

To integrate this inequality without assuming $U\in L^1(M)$, let's define
\begin{align*}
    G_\epsilon(t)=-\frac{(1+\epsilon t)^{1-c}}{\epsilon(c-1)}
     \qquad\textnormal{for }t>0,\quad \epsilon>0.
\end{align*}
Since $c>1$, we have
\begin{align*}
    |G_\epsilon(t)|\leq\frac1{\epsilon(c-1)},\qquad
    G_\epsilon'(t)=(1+\epsilon t)^{-c}\in(0,1],\qquad
    \frac{G_\epsilon''(t)}{G_\epsilon'(t)}
     =-\frac{c\epsilon}{1+\epsilon t}\geq-\frac ct .
\end{align*}
If $\psi$ touches $G_\epsilon(U)$ from above, then
$\phi=G_\epsilon^{-1}(\psi)$ touches $U$ from above. At the contact point,
\begin{align*}
    \Delta\psi
     &=G_\epsilon'(U)\Delta\phi+G_\epsilon''(U)|\nabla\phi|^2\\
     &\geq G_\epsilon'(U)\left(\Delta\phi-c\,\frac{|\nabla\phi|^2}{U}\right)\\
     &\geq 2G_\epsilon'(U)(U-H^2)-2E .
\end{align*}
Since $B$ is locally Lipschitz, the right side is continuous.
In local coordinates, the positive square root of $(g^{ij})$ and the
first-order coefficients of the Laplacian are smooth. We may therefore
apply \cite[Theorem~1]{Ishii} to obtain
\begin{align*}
    \Delta G_\epsilon(U)\geq 2G_\epsilon'(U)(U-H^2)-2E
     \qquad\textnormal{in }\mathcal D'(M).
\end{align*}

We have
\begin{align*}
    0\leq Z_\epsilon:=G_\epsilon'(U)(U-H^2)
      \leq\frac{U}{1+\epsilon U}\leq\frac1\epsilon .
\end{align*}
Since $\overline M$ is compact, $\HH^{d-2}(S)=0$ and the Euclidean
mean curvature has length $d$, by \cite[Proposition~A.2]{ZhuLink}
there exists $0\leq\chi_\epsilon\leq1$ in $C_c^\infty(M)$ with
\begin{align*}
    |\{\chi_\epsilon\neq1\}|\leq\epsilon^2,\qquad
    \|\Delta\chi_\epsilon\|_1\leq\epsilon^2.
\end{align*}
Testing with $\chi_\epsilon$, we obtain
\begin{align*}
    2\int_M Z_\epsilon\,dS
     &\leq 2\int_M\chi_\epsilon Z_\epsilon\,dS+2\epsilon\\
     &\leq 2\int_M E\,dS+\int_M G_\epsilon(U)\Delta\chi_\epsilon\,dS+2\epsilon\\
     &\leq 2\int_M E\,dS+\left(2+\frac1{c-1}\right)\epsilon .
\end{align*}
As $\epsilon\downarrow0$, we have $Z_\epsilon\uparrow U-H^2$. By
monotone convergence, $\langle U-H^2\rangle\leq\langle E\rangle$. Hence
\begin{align*}
    \langle B^2\rangle\leq60^2\langle U\rangle
     \leq60^2\big(\langle H^2\rangle+\langle E\rangle\big)
     \leq60^2(1+h+F+2J).
\end{align*}

By two-sidedness, we can choose a smooth unit normal $\nu$ on $M$.
Let's define $D:=B^2+d+a^2$. For $x\in M$ and
$0<t<D(x)^{-1/2}$, we consider the two points on the sphere defined by
\begin{align*}
    b=\sqrt{1-t^2},\qquad z_\pm(x,t)=bx\pm t\nu_x\in\mathbb S^{d+1}.
\end{align*}
By the choice of the upper limit on $t$, we have
$b^2-B(x)^2t^2=1-(1+B(x)^2)t^2\geq 1-D(x)t^2>0$.
For $y\in L\setminus\{x\}$, \textbf{Lemma~\ref{lem:4-1}} yields
\begin{align*}
    z_\pm\cdot x-z_\pm\cdot y
     =b(1-x\cdot y)\mp t\nu_x\cdot y
     \geq (b-B(x)t)(1-x\cdot y)>0 .
\end{align*}
We claim that both maps are one-to-one and their images are disjoint.
In fact, by the above strict inequality, if $z=z_\pm(x,t)$, then
$x$, $t$ and the choice of the normal are uniquely determined by
\begin{align*}
    x=\operatorname*{arg\,max}_{y\in L} z\cdot y,\qquad
     b=z\cdot x,\qquad t=\sqrt{1-b^2},\qquad \pm\nu_x=(z-bx)/t.
\end{align*}

We choose a principal frame $e_i$ with $D_{e_i}\nu=-\kappa_i e_i$.
The derivatives of $z_\pm$ in the $d+1$ coordinate directions are
mutually orthogonal and satisfy
\begin{align*}
    D_{e_i}z_\pm=(b\mp t\kappa_i)e_i,\qquad
     \partial_t z_\pm=-\frac tb x\pm\nu_x,\qquad
     |\partial_t z_\pm|^2=\frac{t^2}{b^2}+1=\frac1{b^2}.
\end{align*}
Since $t|\kappa_i|\leq tB/2<b$, all factors in the two Jacobians
$J_\pm=b^{-1}\prod_i(b\mp t\kappa_i)$ are positive.
By the arithmetic--geometric mean inequality, we have
\begin{align*}
    \frac{J_++J_-}{2}
     &\geq\sqrt{J_+J_-}=\frac1b\prod_{i=1}^d\sqrt{b^2-t^2\kappa_i^2}\\
     &=\frac1b\prod_{i=1}^d\sqrt{1-(1+\kappa_i^2)t^2}.
\end{align*}
For $s_i=(1+\kappa_i^2)t^2\in[0,1)$, we have $\sqrt{1-s_i}\geq1-s_i$
and
\begin{align*}
    1-\prod_i(1-s_i)=\sum_i s_i\prod_{j<i}(1-s_j)
     \leq\sum_i s_i=(d+a^2)t^2.
\end{align*}
Since $b\leq1$, we have $(J_++J_-)/2\geq 1-(d+a^2)t^2\geq 1-Dt^2$.
Applying the area formula to the two disjoint images, we obtain
\begin{align*}
    \frac{|\mathbb S^{d+1}|}{2}
     &\geq\int_M\int_0^{D(x)^{-1/2}}\frac{J_++J_-}{2}\,dt\,dS\\
     &\geq \int_M\left[t-\frac{Dt^3}{3}\right]_{0}^{D^{-1/2}}\,dS
     =\frac23|M|\langle D^{-1/2}\rangle
     \geq\frac{2|M|}{3\sqrt{\langle D\rangle}} .
\end{align*}
The last step is Jensen's inequality for the convex function $s^{-1/2}$.

For $d\geq6$, $h-d\geq1/4$, so
$J=(1+d/2)h(h-d)\geq h\geq d$. Using $d+h\leq 2J$ we obtain
\begin{align*}
    \langle D\rangle
     &=\langle B^2\rangle+d+\langle a^2\rangle\\
     &\leq 60^2(1+h+F+2J)+2J\\
     &\leq 60^2(1+h+F+3J)=450(K^2-1)<450K^2 .
\end{align*}
Substituting this bound into the area estimate, we obtain
\begin{align*}
    |M|\leq\frac34\sqrt{\langle D\rangle}\,|\mathbb S^{d+1}|
     <16K|\mathbb S^{d+1}|,\qquad
     \left(\frac34\sqrt{450}\right)^2=\frac{4050}{16}<16^2 .
\end{align*}
Since $16K\leq\frac7{16}(60K)\leq\frac7{16}\sqrt{1+T^2}$, we have
\begin{equation}\label{eqn:4-1}
 |M|\leq\frac7{16}|\mathbb S^{d+1}|\sqrt{1+T^2}.
\end{equation}
Since $\HH^d(S)=0$, we have $\HH^d(L)=|M|$. By \eqref{eqn:4-1},
\begin{align*}
 \int_L\theta\,d\HH^d
 =j|M|\leq \frac43 q_N\cdot\frac7{16}|\mathbb S^{d+1}|\sqrt{1+T^2}
 =\frac7{12}q_N|\mathbb S^{d+1}|\sqrt{1+T^2}.
\end{align*}
By \eqref{eqn:1-2}, we conclude that
\begin{align*}
    \ell=\frac{\sigma}{N-1}\int_M\theta\,dS
     \leq\frac{7\sigma q_N}{12(N-1)}|\mathbb S^{N-1}|\sqrt{1+T^2}.
\end{align*}
The bound for $E_u(B_R(x))$ follows from $R^{1-N}E_u(B_R(x))\leq\ell$.

To estimate $K$ in terms of $d$, we use $h=(d-1)^2/4$ to obtain
\begin{align*}
    F+3J&=h^2+\big[\frac d2+3(1+\frac d2)\big]h(h-d)
     =h^2+(2d+3)h(h-d)\leq(2d+4)h^2,\\
     K^2&=9+8h+8(F+3J)\\
     &\leq 9+2(d-1)^2+(d+2)(d-1)^4
     \leq 9+2d^2+d^3(d-1)^2\leq d^5 .
\end{align*}
The last two steps follow from
\begin{align*}
    (d+2)(d-1)^2=d^3-3d+2\leq d^3,\qquad
     d^5-d^3(d-1)^2=d^3(2d-1)\geq 9+2d^2
\end{align*}
for $d\geq6$. The definitions of $T$ and $q_N$ now imply
\begin{align*}
    \sqrt{1+T^2}\leq1+60K\leq61d^{5/2},\qquad
     q_N\leq\frac{1+\sqrt d}{2}\leq\frac34\sqrt d .
\end{align*}
Substituting these estimates into the energy bound, we obtain
\begin{align*}
    \frac{7q_N}{12(N-1)}\sqrt{1+T^2}
     \leq\frac7{12}\cdot\frac34\cdot61\,\frac{d^3}{d+1}
     \leq\frac{427}{16}d^2<60d^2.
\end{align*}

In particular, we can obtain an upper bound for $\ell/\sigma$ independent
of $N$. For this purpose, we use the sharper estimate
$|M|\leq16K|\mathbb S^{d+1}|$. Since $4^2\leq9\cdot48/16$, we have
$\theta\leq3\sqrt d/4$ even for $N=50$. Hence
\begin{align*}
    \frac{\ell}{\sigma}\leq\frac{16K}{d+1}\,\frac{3\sqrt d}{4}|\mathbb S^{d+1}|
     \leq12\frac{d^3}{d+1}|\mathbb S^{d+1}|\leq12 P_d,\qquad
     P_d:=d^2|\mathbb S^{d+1}|.
\end{align*}
By the recurrence $|\mathbb S^{n+1}|=(2\pi/n)|\mathbb S^{n-1}|$, we have
\begin{align*}
    \frac{P_{d+2}}{P_d}=\frac{(d+2)^2}{d^2}\frac{2\pi}{d+2}
     =2\pi\left(\frac1d+\frac2{d^2}\right).
\end{align*}
This ratio decreases with $d$. At $d=7$ and $d=8$ it satisfies
\begin{align*}
    \frac{P_9}{P_7}=\frac{18\pi}{49}>\frac{54}{49}>1,\qquad
     \frac{P_{10}}{P_8}=\frac{20\pi}{64}<\frac{440}{448}<1 .
\end{align*}
The maximum occurs at $8$ among even $d\geq6$ and at $9$ among odd
$d\geq7$. We apply the recurrence starting from $|\mathbb S^1|=2\pi$
and $|\mathbb S^2|=4\pi$. Since $\pi^5<(22/7)^5<307$, we have
\begin{align*}
    P_8&=64|\mathbb S^9|=\frac{64\pi^5}{12}
     <\frac{64\cdot307}{12}<1700,\\
     P_9&=81|\mathbb S^{10}|=\frac{81\cdot64\pi^5}{945}
     <\frac{81\cdot64\cdot307}{945}<1700 .
\end{align*}
With $\sigma_*=2\sqrt2/3$ and $\sqrt2<10/7$, it follows that
\begin{align*}
    \frac{\sigma_*}{\sigma}\ell\leq12\sigma_*P_d
     <12\cdot1700\cdot\frac{2\sqrt2}{3}
     =13600\sqrt2<\frac{136000}{7}<20000 .
\end{align*}

If $N=8$, then $d=6$ and $\theta=1$. Substituting $d=6$ into the
definitions of $h$, $F$, $J$ and $K$, we obtain
\begin{align*}
    \begin{gathered}
     h=\frac{25}{4},\qquad h-d=\frac14,\qquad
     F=\frac{625}{16}+\frac{75}{16}=\frac{175}{4},\qquad
     J=4\cdot\frac{25}{4}\cdot\frac14=\frac{25}{4},\\
     K^2=1+8\left(1+\frac{25+175+75}{4}\right)=559 .
     \end{gathered}
\end{align*}
Using $|\mathbb S^7|=\pi^4/3$, $\sigma_*<1$, $\sqrt{559}<24$
and $\pi^4<(22/7)^4<98$, we obtain
\[
 \frac{\sigma_*}{\sigma}\ell
 \leq\frac{16\sigma_*\sqrt{559}}7\,\frac{\pi^4}{3}
 <\frac{16\cdot24\cdot98}{21}=1792<3620 .\qedhere
\]
\end{proof}

\section{Proof of Theorem~\ref{thm:1-1}}\label{sec:5}

\begin{proof}
By \textbf{Lemma~\ref{lem:1-1}}, we know that $\ell$ is finite, that
$E_u(B_R(x))\leq\ell R^{N-1}$ for all $x\in\R^N$ and $R>0$,
and that \eqref{eqn:1-2} holds. Since $I<\infty$, $u$ is stable
outside a ball by \cite[p.~1, after~(1.2)]{Energy}. It remains to prove
parts (a)--(d) of \textbf{Theorem~\ref{thm:1-1}} for a nonconstant solution $u$.

\noindent (a) If $N=2$, then by \textbf{Proposition~\ref{prop:2-1}}, $u$ has
$2k$ ends and
\begin{align*}
 \ell=2k\sigma,\qquad 1\leq k\leq I+1.
\end{align*}

\noindent (b) If $N=3$, let $k$ be the number of ends of $u$.
By \textbf{Subsection~\ref{subsec:2-2}}, each exterior graph has
exactly one unbounded component outside every sufficiently large
ball. Hence $k$ is the number of these graphs, and
\begin{align*}
 \ell=k\pi\sigma,\qquad I=0\ \Longleftrightarrow\ k=1 .
\end{align*}
By \textbf{Lemma~\ref{lem:1-1}}, $k=\ell/(\pi\sigma)>0$.
Suppose that $I>0$. Since $k\neq1$, we have $k\geq2$.
By \textbf{Subsection~\ref{subsec:2-2}}, $u$ has no nonzero period.
In particular, $u$ is nonplanar, since $u(x)=v(e_0\cdot x)$ would
imply $u(x+e)=u(x)$ for every $e\perp e_0$.
By \textbf{Proposition~\ref{prop:2-6}}, we conclude that $2\leq k\leq2I$.

\noindent (c) If $4\leq N\leq7$, then by \textbf{Lemma~\ref{lem:3-3}}, $u$
is a one-dimensional transition. Its blowdown is a hyperplane of
multiplicity one. In particular,
\begin{align*}
 \ell=\sigma\|V\|(B_1)=\sigma\omega_{N-1}.
\end{align*}

\noindent (d) If $N\geq8$, then by \textbf{Theorem~\ref{thm:4-1}}, we have
\begin{align*}
 \ell=\lim_{R\longrightarrow\infty}R^{1-N}E_u(B_R(0))
 \leq60\sigma|\mathbb S^{N-1}|(N-2)^2.
\end{align*}
The estimates for $\sigma_*\ell/\sigma$ at the end of
\textbf{Section~\ref{sec:4}} imply the remaining two inequalities.
\end{proof}

\section*{Acknowledgments} 
C. Gui and M. Zhao were supported by the National Natural Science Foundation of China (Grant No. 12531010). C. Gui was also supported by University of Macau research grants CPG2024-00016-FST, CPG202500032-FST, CPSRG20263-0002711-FST, MYRG-GRG2023- 00139-FST-UMDF, UMDF Professorial Fellowship of Mathematics, Macao SAR FDCT0003/2023/RIA1 and Macao SAR FDCT0024/2023/RIB1. Yong Liu was supported by the National Key R\&D Program of China under grant 2022YFA1005400 and by the National Natural Science Foundation of China under grant 12471204. Kelei Wang was supported by the National Key R\&D Program of China under grant 2022YFA1005602 and by NSFC grants 12425108 and 12221001. The research of J.~Wei is partially supported by GRF of RGC of Hong Kong entitled ``On critical and supercritical Fujita equation''. M. Zhao was also supported by the Sichuan Province Science and Technology Program (Grant No. 2025ZYD0157).

\begin{samepage}
	\noindent\textbf{Declaration of AI usage}
	The authors used ChatGPT 6.2 to explore the proof.   The authors independently
	verified theorem statements and proofs and take full responsibility
	for the contents of the paper.
	\par
\end{samepage}

\end{document}